\documentclass[10pt,a4paper]{amsart}
\usepackage[margin=24mm,headsep=6mm]{geometry}
\usepackage[T1]{fontenc}
\usepackage[utf8]{inputenc}
\usepackage{lmodern,microtype}
\usepackage{amssymb,mathtools}
\usepackage{enumitem}
\usepackage{hyperref}
\hypersetup{hidelinks,pdfencoding=auto,pdftitle={Ricci Flow of Brinkmann Metrics: Global Existence, Gaussian Asymptotics and Mass-Dependent Null Focusing}}
\newtheorem{theorem}{Theorem}

\newtheorem{proposition}{Proposition}[section]
\newtheorem{corollary}[proposition]{Corollary}
\newtheorem{lemma}[proposition]{Lemma}
\theoremstyle{remark}
\newtheorem{remark}[proposition]{Remark}

\makeatletter
\renewcommand{\subsubsection}{\@startsection{subsubsection}{3}%
  \z@{.5\linespacing\@plus.7\linespacing}{-.5em}%
  {\normalfont\bfseries}}
\makeatother

\newcounter{Bpart}[subsection]
\renewcommand{\theBpart}{\thesubsection.\arabic{Bpart}}
\newcounter{Bparagraph}[Bpart]
\renewcommand{\theBparagraph}{\theBpart.\arabic{Bparagraph}}
\newcommand{\Bpart}[2]{%
  \refstepcounter{Bpart}%
  \subsubsection*{\theBpart. #2}%
  \label{#1}%
  \addcontentsline{toc}{subsubsection}{\protect\numberline{\theBpart}#2}}
\newcommand{\proofparagraph}[1]{\par\smallskip\noindent\textbf{#1}\enspace\ignorespaces}
\newcommand{\Bparagraph}[2]{%
  \refstepcounter{Bparagraph}%
  \par\smallskip\noindent\textit{\theBparagraph. #2}\enspace\ignorespaces%
  \label{#1}}

\newcommand{\R}{\mathbb R}
\newcommand{\dd}{\mathrm d}
\newcommand{\lap}{\Delta_0}
\newcommand{\HH}{\mathcal{H}}
\newcommand{\norm}[1]{\left\|#1\right\|}
\DeclareMathOperator{\Ric}{Ric}
\DeclareMathOperator{\Hess}{Hess}

\allowdisplaybreaks[1]
\title[Ricci flow of Brinkmann metrics]{Ricci Flow of Brinkmann Metrics: Global Existence, Gaussian Asymptotics and Mass-Dependent Null Focusing}
\author{Nathalie Tassotti}
\address{ Vienna, Austria}
\email{nathalie.tassotti@hpt.at}
\hypersetup{pdfauthor={Nathalie Tassotti}}
\date{}

\setlist{topsep=3pt plus 1pt minus 1pt,itemsep=2pt,parsep=0pt}
\begin{document}
\begin{abstract}
We study the unnormalised Ricci flow of four-dimensional Brinkmann metrics
whose transverse metric is conformally Euclidean and whose conformal factor is
independent of the null coordinates. The flow reduces to a nonlinear scalar
logarithmic diffusion equation coupled triangularly to a linear parabolic
profile equation. Under the stated initial H\"older and Sobolev hypotheses,
we establish global classical existence and uniqueness within the ansatz.
The scalar analysis combines local parabolic theory with the surface
Ricci-flow theorem of Giesen--Topping, while the profile analysis uses a
direct linear solvability argument, parabolic trace estimates and weighted
Sobolev propagation. For polynomially weighted perturbations of a constant
transverse background, we prove quantitative decay estimates and leading Gaussian
asymptotics, including differentiated and weighted convergence. The transverse
signed mass is conserved, whereas the evolving profile admits a limiting mass.
For a fixed trace-free quadratic plane-wave background, these estimates
give convergence of the metric and curvature and explicit leading curvature
profiles. A direct geodesic continuation argument establishes
geodesic completeness along the global flow for quadratic backgrounds.
We identify the first correction to the limiting profile mass and
a normalized tidal-curvature profile. With the null field and affine
normalization fixed, each reference null conjugate time, including a
double conjugacy, admits a leading displacement determined by the signed
transverse mass and the reference Jacobi dynamics.
\end{abstract}
\maketitle

\section{Introduction}

For general Lorentzian metrics, the indefinite signature obstructs a
direct application of the parabolic theory underlying Riemannian
Ricci flow \cite{Hamilton1982}. In a suitable class of Brinkmann
metrics, however, the parallel null direction permits a reduction to
parabolic equations on a positive-definite transverse space.
We exploit that reduction to establish global existence,
quantitative asymptotic stability and geodesic completeness, and to
relate the conserved mass of a transverse perturbation to the
displacement of null conjugate times.

Brinkmann spacetimes admit a parallel null vector field and include
pp-waves and plane waves; see Brinkmann~\cite{Brinkmann1925} and
\cite{RocheAazamiCederbaum2023}. In adapted coordinates a Brinkmann
metric has the local form
\[
 g=-2\,\dd U\,\dd V+H\,\dd U^2+2A_i\,\dd U\,\dd x^i
   +h_{ij}\,\dd x^i\,\dd x^j,
\]
where the coefficients are independent of $V$ and $h$ is positive
definite. We restrict attention to four dimensions, with $A_i=0$ and
$h_s=e^{2\phi(s,x)}\delta$, where $\phi$ is independent of the null
coordinates. Writing $s$ for flow time and $\Delta_0$ for the Euclidean
transverse Laplacian, the unnormalized Ricci flow
$\partial_sg=-2\Ric(g)$ becomes the triangular system
\[
 \partial_s\phi=e^{-2\phi}\Delta_0\phi,
 \qquad \partial_sH=e^{-2\phi}\Delta_0H.
\]
The conformal factor evolves autonomously and determines the diffusion
coefficient of the linear profile equation.

For comparison, an entropy-based approach to Lorentzian
Ricci--DeTurck flow has been proposed by Luo~\cite{Luo2026}.
A general difficulty in such approaches is that Lorentzian tensor
contractions need not be coercive. For example, the pointwise
inequality
$S_{\mu\nu}S^{\mu\nu}\geq\tfrac14(\operatorname{tr}_g S)^2$
fails even when the contraction on the left is positive:
in a Lorentz-orthonormal frame take $S=g$ except for the additional
entries $S_{01}=S_{10}=\varepsilon$, where $0<|\varepsilon|<1$.
Then $S_{\mu\nu}S^{\mu\nu}=4-2\varepsilon^2$ and
$\operatorname{tr}_g S=4$.
This pointwise obstruction does not rule out well-posedness under
additional global or gauge hypotheses. Our approach instead obtains
parabolicity directly from the transverse operator in the restricted
Brinkmann ansatz.

The transverse equation is the conformal Ricci-flow equation on the
plane. Its global theory and convergence to flat geometry have been
studied in, among other works,
\cite{GT,IsenbergJavaheri2009}. Theorem~\ref{thm:global-brinkmann}
combines this scalar theory with a direct linear parabolic
solvability argument and weighted Sobolev propagation for the
profile. It gives global classical existence and uniqueness within
the ansatz, with sufficient regularity to reconstruct a classical
Lorentzian Ricci flow.

To study stability, we write $H=H_{\mathrm{pw}}+u$, where
$H_{\mathrm{pw}}$ is a fixed harmonic transverse profile, and introduce
\[
 \rho=e^{2\phi},\qquad \rho_\infty=e^{2c},\qquad
 q=\rho-\rho_\infty,\qquad a=\rho^{-1},\qquad
 a_\infty=e^{-2c}.
\]
The reduced equations take the different forms
\[
 \partial_sq=\operatorname{div}_0(a\nabla_0q),
 \qquad \partial_su=a\Delta_0u.
\]
The first conserves the transverse signed mass
$M_q=\int_{\R^2}q(0,x)\,\dd x$, whereas the second is in
non-divergence form and its spatial mass need not be conserved.
This distinction is essential for the asymptotic analysis.

For polynomially weighted initial perturbations,
Theorem~\ref{thm:quantitative-stability} proves quantitative decay
and Gaussian convergence for both variables. With
$\Gamma(\xi)=(4\pi a_\infty)^{-1}
\exp(-|\xi|^2/(4a_\infty))$, their leading profiles are
\[
 s q(s,\sqrt{s}\xi)\longrightarrow M_q\Gamma(\xi),
 \qquad
 s u(s,U,\sqrt{s}\xi)\longrightarrow M_u^\infty(U)\Gamma(\xi),
\]
where $M_u^\infty$ is the limiting profile mass.
The convergence holds also for derivatives in the rescaled variable
through order two in the supremum and admissible weighted
$L^1$ norms, uniformly in $U$ for the profile.
The analysis uses classical diffusion and heat-kernel methods;
for related general asymptotic expansion theories see
\cite{IshigeKawakami2012,IshigeKawakamiKobayashi2014}.
The specific coupling here produces the refined mass law
\[
 s\left(M_u^\infty(U)-\int_{\R^2}u(s,U,x)\,\dd x\right)
 \longrightarrow \frac{M_q M_u^\infty(U)}{16\pi},
\]
proved in Proposition~\ref{prop:mass-defect}.

For the geometric asymptotic results we specialize to the trace-free
homogeneous quadratic plane-wave background
\[
 H_{\mathrm{pw}}(U,x)
 =A(U)((x^1)^2-(x^2)^2)+2B(U)x^1x^2.
\]
The reference metric with $\phi=c$ and $H=H_{\mathrm{pw}}$ is
Ricci-flat. Theorem~\ref{thm:quantitative-stability} gives explicit
metric and curvature decay to this reference metric in fixed
Brinkmann coordinates. Stability here means convergence towards the
prescribed stationary background in the stated norms, not continuous
dependence between arbitrary pairs of solutions.
Proposition~\ref{prop:adapted-curv} further identifies the leading
curvature correction in a normalized adapted null frame.
Separately, Theorem~\ref{thm:3-3-completeness} and its corollary show that the
completeness conditions for quadratic backgrounds are preserved
along the global flow, without requiring the asymptotic theorem; see
\cite{CandelaFloresSanchez2003,SaemannSteinbauerSvarc2016} for
related completeness criteria.

The central geometric consequence is
Theorem~\ref{thm:null-focusing}. Null geodesics of the evolving and
reference metrics are compared with fixed transverse initial data
and the normalization $\dot U=1$. The Jacobi equation and
plane-wave conjugacy criteria are classical
\cite{FloresSanchez2003,HarteDrivas2012}, but the diffusion estimates
identify a particular first-order perturbation of the tidal matrix.
For a simple reference conjugate time $T>U_0$, the corresponding
conjugate time $T_s$ satisfies
\[
 \lim_{s\to\infty}s(T_s-T)
 =\frac{M_q}{4\pi}
  \frac{\int_{U_0}^{T}|w'(U)|^2\,\dd U}{|w'(T)|^2},
\]
where $w$ is a nontrivial reference Jacobi solution in the transverse
screen with $w(U_0)=w(T)=0$.
A corresponding symmetric-matrix formula describes the two
conjugate times, counted with multiplicity, near a double reference
conjugacy. Positive transverse mass therefore delays the nearby
conjugate times, while negative mass advances them. Flow time and
affine geodesic time remain distinct throughout.

The main contribution is thus the quantitative link from a
conserved Ricci-flow mass, through differentiated Gaussian
asymptotics and normalized tidal curvature, to null-geodesic
focusing. The results are restricted to the stated Brinkmann class
and do not assert general well-posedness for Lorentzian Ricci flow.

\section{Global existence in the Brinkmann ansatz}\label{sec:global-existence}

Let $(U,V,x^1,x^2)$ be coordinates on $\R^4$, and let $s\geq0$ denote flow time.
We consider the unnormalized Ricci flow $\partial_s g=-2\Ric(g)$ in the class
\begin{equation}\label{step6:eq:metric}
  g(s)=-2\,\dd U\,\dd V+e^{2\phi(s,x)}\delta_{ij}\,\dd x^i\dd x^j
       +\bigl(H_{\mathrm{pw}}(U,x)+u(s,U,x)\bigr)\,\dd U^2,
\end{equation}
where $\phi$ is independent of $U,V$, and $H_{\mathrm{pw}}$ is a fixed smooth real-valued
function satisfying $\lap H_{\mathrm{pw}}=0$, with $\lap=\partial_1^2+\partial_2^2$.
In particular, $H_{\mathrm{pw}}$ may be a trace-free quadratic plane-wave profile.
For integers $r,k\geq0$, write
\[
  \HH^{r,k}=H^r(\R_U;H^k(\R_x^2)),\qquad Q_T=[0,T]\times\R^2.
\]
We write $\partial_i=\partial_{x^i}$ and $\partial_{ij}=\partial_i\partial_j$.
For a spatial multi-index $\beta$, $\partial_x^\beta$ denotes the corresponding
partial derivative; for an integer $j\ge0$, $\partial_x^j f$ denotes the full
array of order-$j$ spatial partial derivatives (and $f$ when $j=0$).
We use the same convention in rescaled spatial variables; $\partial_e$
denotes differentiation in the direction~$e$.
Spatial H\"older spaces are denoted by $C^{m+\alpha}$, $0<\alpha<1$,
whereas parabolic H\"older spaces retain the time and space exponents,
as in $C^{1+\alpha/2,2+\alpha}$.
All H\"older spaces with subscript $b$ below carry the global bounded norms.

We denote by $\nabla_0$, $\operatorname{div}_0$,
$\Delta_0$ and $|\cdot|_0$ the gradient, divergence,
Laplacian and pointwise norm, respectively, with
respect to the standard Euclidean metric $\delta$
on $\mathbb R^2$.

\begin{theorem}[Global classical Brinkmann--Ricci flow]\label{thm:global-brinkmann}
  Let $0<\alpha<1$,  $\phi_0\in C_b^{k-2+\alpha}(\R^2)$ , and $u_0\in\HH^{r,k}$,
  where $r\geq3$ and   $k\geq4$  are integers. The data are real-valued.
   Then the initial metric
  \[
    g_0=-2\,\dd U\,\dd V+e^{2\phi_0}\delta_{ij}\,\dd x^i\dd x^j
        +(H_{\mathrm{pw}}+u_0)\,\dd U^2
  \]
  admits a global classical Ricci flow of the form \eqref{step6:eq:metric}.
  On each finite slab $Q_T$ its regularity is
  \begin{align*}
    \phi&\in C_b^{1+\alpha/2,2+\alpha}(Q_T),\\
    u&\in C([0,T];\HH^{r,k})\cap C^1([0,T];\HH^{r,k-2})\\
     &\quad\cap L^2(0,T;\HH^{r,k+1})\cap H^1(0,T;\HH^{r,k-1}).
  \end{align*}
  Each $g(s)$ is Lorentzian and $\partial_V$ is parallel and null. The flow is unique
  within the ansatz among solutions with the stated continuous H\"older and Sobolev regularity
  (without requiring the time-integrated Sobolev conditions for a competitor).
\end{theorem}

\begin{remark}
The endpoint Sobolev embedding $H^k(\R^2)\hookrightarrow W^{k-1,\infty}(\R^2)$ fails, whereas $H^k(\R^2)\hookrightarrow C_b^{k-2+\alpha}$ for $0<\alpha<1$. Lemma~\ref{lem:coeffregularity} obtains the required top coefficient derivatives in an integrated time norm from the stated H\"older hypothesis.
\end{remark}

\subsection{Geometric reduction}

\begin{proposition}[Reduction]\label{prop:reduction}
  Within the classical ansatz \eqref{step6:eq:metric}, the Ricci-flow equation is equivalent to
  \begin{equation}\label{eq:coordinates}
    \partial_s\phi=e^{-2\phi}\lap\phi,\qquad \partial_s u=e^{-2\phi}\lap u,
    \qquad (\phi,u)|_{s=0}=(\phi_0,u_0).
  \end{equation}
\end{proposition}
\begin{proof}
  Put $h=e^{2\phi}\delta$ and $H=H_{\mathrm{pw}}+u$. The null block and its inverse are
  \[
    \begin{pmatrix}H&-1\\-1&0\end{pmatrix},\qquad
    \begin{pmatrix}0&-1\\-1&-H\end{pmatrix}.
  \]
  Since $g_{V\mu}$ is constant and $\partial_Vg=0$, one has
  $\Gamma^\mu_{\nu V}=\Gamma^U_{\mu\nu}=0$. Thus $\partial_V$ is parallel and all
  lowered curvature components involving $V$ vanish. The transverse connection is
  \[
    \Gamma^k_{ij}=\delta^k_j\partial_i\phi+\delta^k_i\partial_j\phi-\delta_{ij}\delta^{k\ell}\partial_\ell\phi.
  \]
  With $R(X,Y)Z=\nabla_X\nabla_YZ-\nabla_Y\nabla_XZ-\nabla_{[X,Y]}Z$, the transverse
  Gaussian curvature is $K_h=-e^{-2\phi}\lap\phi$. The remaining connection terms give
  $\Gamma^V_{Ui}=-\tfrac12\partial_iH$, $\Gamma^k_{UU}=-\tfrac12 h^{ki}\partial_iH$,
  $\Gamma^V_{UU}=-\tfrac12\partial_UH$ and $\Gamma^k_{Ui}=\Gamma^V_{ij}=0$.
  This yields $R_{UiUj}=-\tfrac12(\Hess_h H)_{ij}$ and $R_{Uijk}=0$ in the convention
  $R_{\mu\nu\rho\sigma}=g_{\mu\lambda}R^\lambda{}_{\nu\rho\sigma}$.
  Therefore the only possibly nonzero Ricci components are
  \[
    \Ric_{ij}=K_hh_{ij}=-(\lap\phi)\delta_{ij},\qquad
    \Ric_{UU}=-\tfrac12\Delta_h H.
  \]
  These are also the curvature formulas of Flores--S\'anchez~\cite[Sec.~2.2, Eq.~(2.2)
  and the following Ricci formula]{FS}, upon replacing their $v$ by $-V$.
  In transverse dimension two, $\sqrt{\det h}\,h^{ij}=\delta^{ij}$, whence
  $\Delta_h H=e^{-2\phi}\lap H$. Comparing the $ij$ and $UU$ components gives
  $\partial_s\phi=e^{-2\phi}\lap\phi$ and $\partial_s H=e^{-2\phi}\lap H$.
  The assumptions on $H_{\mathrm{pw}}$ yield \eqref{eq:coordinates}; all other
  flow equations are identically satisfied. The converse follows from the same formulas.
\end{proof}

\subsection{The transverse conformal factor}

\begin{proposition}[Scalar global existence]\label{prop:global-phi}
  For $\phi_0\in C_b^{2+\alpha}(\R^2)$ the first equation of \eqref{eq:coordinates}
  has a unique global solution $\phi\in C_b^{1+\alpha/2,2+\alpha}(Q_T)$ for each finite $T$.
  Uniqueness holds among bounded classical solutions on each slab. The solution is also continuous at $s=0$.

\noindent Set $m_0=\inf\phi_0$, $M_0=\sup\phi_0$. Then for all $s\geq0$,
  \begin{equation}\label{eq:lam-Lam}
    m_0\leq\phi(s,x)\leq M_0,\qquad
    0<\lambda_0:=e^{-2M_0}\leq a(s,x)\leq e^{-2m_0}=: \Lambda_0.
  \end{equation}
  Moreover, $\phi$ is smooth for $s>0$ and for all $\tau>0$ and integers $\ell\geq0$,
  \begin{equation}\label{eq:positive-time}
    \sup_{s\geq\tau}\bigl(\norm{\partial_x^\ell\phi(s)}_\infty
                         +\norm{\partial_x^\ell a(s)}_\infty\bigr)<\infty.
  \end{equation}
\end{proposition}

\begin{proof}
\textbf{Local existence.} We construct a solution by prescribing the conformal factor in the diffusion coefficient and solving the resulting linear equation. The fixed point is sought in the stronger space $E_T$, whereas differences of coefficients are estimated in the weaker space $H_T$. The common initial trace yields a small factor as $T\downarrow0$, which is the key to both the self-mapping and contraction estimates.

For $T\le1$ let $H_T=C_b^{\alpha/2,\alpha}(Q_T)$, $E_T=C_b^{1+\alpha/2,2+\alpha}(Q_T)$ and
\[
 B_{T,R}=\{v\in E_T:v(0)=\phi_0,\ \|v-\phi_0\|_{E_T}\le R\}.
\]
This is a nonempty complete metric space in $E_T$. Integrating the time derivative of $z$ with $z(0)=0$, we obtain the following bounds for its supremum norm, temporal H\"older seminorm and spatial H\"older seminorm, respectively: $T\|\partial_s z\|_\infty$, $T^{1-\alpha/2}\|\partial_s z\|_\infty$ and $T[\partial_s z]_{x;\alpha}$. Thus
\[
 \|z\|_{H_T}\le C T^{1-\alpha/2}\|z\|_{E_T}.
\]
We put $a_v=e^{-2v}$ and $a_0=e^{-2\phi_0}$. On $B_{T,R}$ the coefficients are uniformly elliptic with bounds $e^{\pm2(\|\phi_0\|_\infty+R)}$. Since $H_T$ is a Banach algebra, the integral mean-value formula for the exponential implies
\[
 \|a_{v_1}-a_{v_2}\|_{H_T}\le C_R\|v_1-v_2\|_{H_T},\qquad
 \|a_v-a_0\|_{H_T}\le C_RT^{1-\alpha/2}.
\]
We use the whole-space linear parabolic Schauder Cauchy theorem
\cite[Theorem~2.8, Remark~2.9 and Lemma~3.5]{KrylovPriola2008} (cf.~\cite{Krylov1996}): for uniformly elliptic $b\in H_T$,
$f\in H_T$ and $p_0\in C_b^{2+\alpha}(\R^2)$, the problem
\[
 \partial_s p-b\Delta_0p=f,\qquad p(0)=p_0,
\]
has a unique solution $p\in E_T$ and
\[
 \|p\|_{E_T}\le C_T\bigl(\|f\|_{H_T}+\|p_0\|_{C_b^{2+\alpha}}\bigr),
\]
where $C_T$ depends on $T$, $\alpha$, the ellipticity bounds and the
coefficient H\"older norm.
To apply the cited terminal-value theorem with a strictly negative
zeroth-order coefficient, set $\widehat p=e^{-s}p$ and
$v(t,x)=\widehat p(-t,x)$ on $[-T,0]$. Then
\[
 \partial_t v+b(-t,x)\Delta_0v-v=-e^tf(-t,x),
 \qquad v(0,x)=p_0(x).
\]
Theorem~2.8 gives the uniform spatial $C_b^{2+\alpha}$ estimate.
Multiplication by $e^{\pm s}$ preserves the stated spatial and
parabolic H\"older spaces on the finite slab. Returning to $p$, its
integral equation and the spatial product estimate give
\[
 \operatorname*{ess\,sup}_{0<s<T}
 \|\partial_s p(s)\|_{C_b^\alpha}
 \le C\left(\sup_{0\le s\le T}\|p(s)\|_{C_b^{2+\alpha}}
             +\sup_{0\le s\le T}\|f(s)\|_{C_b^\alpha}\right),
\]
where $C$ depends on the uniform spatial $C_b^\alpha$ bound for $b$.
Here the time derivative is initially understood almost everywhere
through the integral formulation. Lemma~3.5 of \cite{KrylovPriola2008}
(or its time-reversed version) gives the temporal H\"older bounds for
$\partial_xp$ and $\partial_x^2p$ with exponents $(1+\alpha)/2$
and $\alpha/2$, respectively. Consequently $b\Delta_0p+f$ has a
continuous $C_b^{\alpha/2,\alpha}$ representative by the parabolic
H\"older regularity of $b$ and $f$. The integral equation identifies
this representative with the classical time derivative on the closed
slab (one-sided at the endpoints). This yields the full parabolic
Schauder estimate in $E_T$.\newline
For each $v\in B_{T,R}$ we consider the linear problem $\partial_s p=a_v\Delta_0p$, $p(0)=\phi_0$. Since $a_v\in H_T$ and satisfies the uniform ellipticity condition, the linear parabolic Schauder theorem applies and yields a unique solution $p\in E_T$.\newline
 We define $\mathcal T(v)=p$. For the fixed operator $L_0=\partial_s-a_0\Delta_0$, the zero-trace estimate is
\begin{equation}\label{eq:phi-reference-schauder}
 \|z\|_{E_T}\le C_0\|L_0z\|_{H_T},\qquad z(0)=0 ,
\end{equation}
with $C_0$ independent of $T\le1$. To obtain a constant $C_0$ independent of $T\leq1$, extend $F=L_0z$ constantly in time from $T$ to $1$. This extension preserves the parabolic H\"older norm, since the spatial H\"older seminorm remains unchanged and the temporal H\"older seminorm does not increase.

We solve the zero-trace problem for $L_0$ on the fixed slab $Q_1$ by
the whole-space Schauder theorem, apply its estimate there, and restrict the solution to $Q_T$.
Since the solution is unique, the restriction is identified with $z$, hence we obtain the asserted
uniform constant.

\noindent For $z=p-\phi_0$,
\[
 L_0z=(a_v-a_0)\Delta_0z+(a_v-a_0)\Delta_0\phi_0+a_0\Delta_0\phi_0.
\]
Consequently $\|z\|_{E_T}\le C_RT^{1-\alpha/2}(\|z\|_{E_T}+P)+K_0$, where $P=\|\phi_0\|_{C_b^{2+\alpha}}$ and $K_0=C_0\|a_0\Delta_0\phi_0\|_{H_T}$ is independent of $T$. We first choose $R=4(K_0+1)$ and then $T$ so that $C_RT^{1-\alpha/2}\le1/2$ and $C_RT^{1-\alpha/2}P\le1$. We absorb the first term on the right hand side and get $\|z\|_{E_T}\le 2(K_0+1)=R/2$, hence $\|\mathcal{T}(v)-\phi_0\|_{E_T}\le R$. Since $\mathcal{T}(v)(0,\cdot)=\phi_0$, we conclude $\mathcal{T}(B_{T,R})\subseteq B_{T,R}$.
\par

\noindent For $d=\mathcal T(v_1)-\mathcal T(v_2)$ we get
$L_0d=(a_{v_1}-a_0)\Delta_0d+(a_{v_1}-a_{v_2})\Delta_0\mathcal T(v_2)$ and $d(0)=0$. The preceding bounds and the self-mapping estimate imply, after absorbing the first term into the left hand side,
\[
 \|\mathcal T(v_1)-\mathcal T(v_2)\|_{E_T}
 \le C_RT^{1-\alpha/2}\|v_1-v_2\|_{E_T}.
\]
We choose $T$ sufficiently small such that $C_RT^{1-\alpha/2}<1$. The map $\mathcal{T}$ is then a strict contraction on the complete metric space $B_{T,R}$. By Banach's theorem we get a unique $\phi\in B_{T,R}$ satisfying $\mathcal{T}(\phi)=\phi$, i.e., the local solution.
\newline
To show uniqueness, we compare a bounded classical solution $\phi_1$ with the constructed solution $\phi_2$. The difference $d=\phi_1-\phi_2$ satisfies $\partial_s d-e^{-2\phi_1}\Delta_0d-bd=0$ with
\[
 b=-2\Delta_0\phi_2\int_0^1e^{-2(\phi_2+\theta d)}\,d\theta .
\]
Here $b$ is bounded, so the maximum principle for $e^{-Ms}d$ with $M>\|b\|_\infty$ gives $d=0$ on each finite slab on which the constructed solution exists. The whole-space maximum principle follows if we subtract from $e^{-Ms}d$ the strict barrier $\varepsilon e^{Ks}(1+|x|^2)$ where $K>4\|e^{-2\phi_1}\|_\infty$, and pass to the limit $\varepsilon\to 0$ for fixed $(s,x)$. In particular, a comparison with constants gives $m_0\le\phi\le M_0$ locally.
\newline

\textbf{Global extension.} Since $a=e^{-2\phi}$ depends smoothly on $\phi$, we can apply the interior parabolic Schauder estimates  iteratively to the differentiated equation, yielding $\phi\in C^\infty((0,T)\times\mathbb R^2)$.

\emph{Restart at positive time.} Choose $0<s_*<T$ and let $h_*=e^{2\phi(s_*)}\delta$. By local comparison,
\[
 e^{2m_0}\delta\leq h_*\leq e^{2M_0}\delta.
\]
Thus $h_*$ is uniformly equivalent to the Euclidean metric, implying completeness and infinite area. Restarting at $s_*>0$ ensures that $h_*$ is smooth, as required by the Giesen--Topping theorem.

\emph{Global surface Ricci flow.} By Giesen--Topping~\cite[Theorem~1.3]{GT}, the instantaneously complete maximally stretched surface Ricci flow starting at $h_*$ exists for all positive times, since $\operatorname{Vol}_{h_*}(\mathbb R^2)=\infty$. Writing the resulting surface Ricci flow as $h(s)=e^{2\phi(s,x)}\delta$, its conformal factor satisfies the scalar evolution equation
\[
 \partial_s\phi=e^{-2\phi}\Delta_0\phi
\]
derived in Proposition~\ref{prop:reduction}.

\emph{Identification with the local solution.} Since $(\mathbb R^2,h_*)$ is conformally equivalent to $\mathbb C$, it is not conformally equivalent to a hyperbolic surface. Theorem~1.6 of \cite{GT} therefore implies that the Giesen--Topping flow and our locally constructed complete Ricci flow coincide on their common time interval. The former thus provides a global extension of the latter.

\emph{Global comparison bounds.} The two comparison metrics $e^{2m_0}\delta$ and $e^{2M_0}\delta$ are complete and flat, and hence stationary under Ricci flow. Since both are conformally equivalent to $\mathbb C$, Theorem~1.6 of \cite{GT} identifies their stationary flows with the corresponding maximally stretched flows. The maximal stretching property of the flow starting at $h_*$ gives the lower bound, while that of the stationary flow starting at $e^{2M_0}\delta$ gives the upper bound. Consequently,
\[
 e^{2m_0}\delta\leq h(s)\leq e^{2M_0}\delta\qquad\text{for all }s\geq s_*.
\]
Combining these inequalities with the local comparison principle on $[0,s_*]$ yields \eqref{eq:lam-Lam} on the entire half-line.

\textbf{Uniform regularity.} For $s_0\ge\tau>0$ we take backward cylinders of fixed radius $R=\min\{1,\sqrt\tau/8\}$ centred at $(s_0,x_0)$. By uniform ellipticity and the bound on $\phi$ we obtain uniform interior H\"older estimates by Krylov--Safonov~\cite{KrylovSafonov1981} for $\phi$. Since $a=e^{-2\phi}$, these estimates are transferred to $a$. Via interior Schauder estimates we first obtain a uniform $C^{1+\beta/2,2+\beta}$ bound on a further nested cylinder, for some $\beta>0$, then, using the resulting bounds on $\partial_s \phi$ and $\nabla\phi$, a second interior Schauder estimate leads to a bound with the prescribed exponent $\alpha$. 
\newline
Applying the spatial derivative $\partial_x^\gamma$ to the scalar equation $\partial_s\phi=a\Delta_0\phi$ and using the Leibniz rule yields
\[
 (\partial_s-a\Delta_0)\partial_x^\gamma\phi
 =\sum_{0<\eta\le\gamma}\binom\gamma\eta \partial_x^\eta a\,\Delta_0\partial_x^{\gamma-\eta}\phi .
\]
The induction can be justified by spatial difference quotients, which allow us to obtain estimates for higher derivatives without assuming their existence beforehand. For each fixed derivative order, we apply the interior Schauder estimates successively on finitely many nested backward cylinders. Since the ellipticity constants, coefficient bounds and cylinder radii are independent of the spatial centre $x_0$ and the terminal time $s_0\geq\tau$, the resulting spatial derivative bounds are uniform in both variables. Bounds for the time derivatives then follow by differentiating the evolution equation $\partial_s\phi=a\Delta_0\phi$. This proves \eqref{eq:positive-time}. Combining the positive-time regularity with the local closed-slab Schauder regularity yields $\phi\in C_b^{1+\alpha/2,2+\alpha}(Q_T)$ for every finite $T>0$. Since the comparison proof is valid for arbitrary finite time slabs, the constant $M$ can be chosen separately for each finite $T$, therefore this gives uniqueness for every $s\geq0$ for which both solutions exist.
\end{proof}

Uniform ellipticity suffices for the principal coercive term in the basic linear estimate, but propagation of higher-order Sobolev regularity requires control of spatial derivatives of the coefficient. In particular, the highest required derivative need not be bounded at the initial time: square integrability in flow time is sufficient for the multiplier estimates used below.

\begin{lemma}[Coefficient regularity from initial data]\label{lem:coeffregularity}
Let $k\ge4$, $0<\alpha<1$ and $\phi_0\in C_b^{k-2+\alpha}$. The scalar solution of Proposition~\ref{prop:global-phi} satisfies, for every finite $T$,
\begin{equation}\label{step6:eq:coeffhigher}
 a\in L^2(0,T;W^{k-1,\infty})\cap C([0,T];W^{k-2,\infty}).
\end{equation}
In fact $\|\partial_x^{k-1}a(s)\|_\infty\le C_T(1+s^{-(1-\alpha)/2})$ for $0<s\le T$.
\end{lemma}

\noindent\emph{Proof strategy.}
With $m=k-2$, the closed-slab Schauder induction controls spatial derivatives
through order $m$. The backward-cylinder estimate yields one additional spatial derivative for $s>0$, satisfying the bound \[ \|\partial_x^{k-1}a(s)\|_\infty \leq C_T\bigl(1+s^{-(1-\alpha)/2}\bigr). \]
The square of this singular factor is integrable near $s=0$, since \[ \int_0^T \left(s^{-(1-\alpha)/2}\right)^2\,\mathrm ds =\int_0^T s^{\alpha-1}\,\mathrm ds =\frac{T^\alpha}{\alpha}<\infty \] for every $\alpha>0$. Since $s\mapsto a(s)$ is continuous with respect to the $W^{k-1,\infty}$ norm on every interval $[\varepsilon,T]$, $\varepsilon>0$, it is strongly measurable on $(0,T)$. The complete proof,
including all endpoint and time-integrability estimates, is given in
Appendix~\ref{app:coefficient}.

\subsection{The linear profile equation}\label{sec:linear-profile}

Let $Y=H^r(\R_U)$, $X_j=H^j(\R_x^2;Y)=\HH^{r,j}$ for $j\geq0$, and also let
$X_{-1}=H^{-1}(\R_x^2;Y)$. We use the Fourier norms (transform only in $x$)
\[
  \norm z_{X_j}^2=\int_{\R^2}\mu(\xi)^j\norm{\widehat z(\xi)}_Y^2\,\dd\xi,
  \qquad \mu(\xi)=1+|\xi|^2,
\]
including $j=-1$. The pairing relative to $X_j$ identifies $X_{j-1}$ with the dual of $X_{j+1}$.
For a Hilbert space $X$, we use the Bochner space $L^2(0,T;X)$
of strongly measurable functions with finite norm
\[
  \norm{z}_{L^2(0,T;X)}^2=\int_0^T\norm{z(s)}_X^2\,\dd s.
\]
The space $H^1(0,T;X)$ consists of $z\in L^2(0,T;X)$
with weak time derivative $\partial_s z\in L^2(0,T;X)$ and norm
\[
  \norm{z}_{H^1(0,T;X)}^2
  =\norm{z}_{L^2(0,T;X)}^2
   +\norm{\partial_s z}_{L^2(0,T;X)}^2.
\]
We write $C([0,T];X)$ for the space of norm-continuous functions,
with norm
\[
 \norm{z}_{C([0,T];X)}=\sup_{0\leq s\leq T}\norm{z(s)}_X.
\]
In particular, $X_0=L^2(\R_x^2;Y)$, and the Bochner space $L^2(0,T;X_0)$ incorporates integration over both flow time and the transverse spatial variables: \[ \|z\|_{L^2(0,T;X_0)}^2 =\int_0^T\int_{\R^2}\|z(s,x)\|_Y^2\,\mathrm dx\,\mathrm ds. \]
We first work with a general coefficient independent of $U$, satisfying on every finite slab
\begin{equation}\label{step6:eq:a}
  0<\lambda_0\leq a\leq\Lambda_0,\qquad a\in C([0,T];L^\infty_x),\qquad
  K_T:=\operatorname*{ess\,sup}_{0<s<T}\norm{\nabla_x a(s)}_\infty<\infty,
\end{equation}
where spatial derivatives are weak derivatives. By Proposition~\ref{prop:global-phi} these conditions are satisfied for $a=e^{-2\phi}$.

\begin{proposition}[Profile solvability and energy]\label{step6:prop:basic}
  Suppose that \eqref{step6:eq:a} holds. Then for $u_0\in X_2$ there is a unique global solution of
  \begin{equation}\label{step6:eq:cauchy}
    \partial_s u=a\lap u,\qquad u(0)=u_0,
  \end{equation}
  with $u\in C([0,\infty);X_2)\cap C^1([0,\infty);X_0)$ and, for each finite $T$,
  \begin{equation}\label{step6:eq:basicest}
    \sup_{s\leq T}\norm{u(s)}_{X_2}^2+
    \int_0^T(\norm u_{X_3}^2+\norm{\partial_s u}_{X_1}^2)\,\dd s
    \leq C_T\norm{u_0}_{X_2}^2.
  \end{equation}
  The exact gradient-energy identity is
  \begin{equation}\label{step6:eq:H1}
    \norm{\nabla_xu(s)}_{X_0}^2+
    2\int_0^s\!\int_{\R^2}a\norm{\lap u}_Y^2\,\dd x\,\dd t
    =\norm{\nabla_xu_0}_{X_0}^2.
  \end{equation}
  It also holds with $Y$ replaced by $L^2(\R_U)$.
\end{proposition}

\begin{lemma}[Parabolic trace and energy identity]\label{lem:parabolic-trace}
Let $T>0$, $j\geq0$ be an integer and let $Y$ be a Hilbert space, with
$X_i=H^i(\R_x^2;Y)$ as above. Then
\begin{equation}\label{step6:eq:trace}
  L^2(0,T;X_{j+1})\cap H^1(0,T;X_{j-1})
  \hookrightarrow C([0,T];X_j).
\end{equation}
More precisely, every $z$ in the space on the left has a unique
continuous representative in $X_j$, and
\[
  \sup_{s\in[0,T]}\norm{z(s)}_{X_j}^2
  \leq T^{-1}\norm z_{L^2(0,T;X_j)}^2+
       2\norm{\partial_s z}_{L^2(0,T;X_{j-1})}\norm z_{L^2(0,T;X_{j+1})}.
\]
In particular, evaluation at $s=0$ defines a bounded linear trace
operator into $X_j$.

Moreover, $s\mapsto\norm{z(s)}_{X_j}^2$ is absolutely continuous and
satisfies, for almost every $s\in(0,T)$,
\[
  \frac{\dd}{\dd s}\norm{z(s)}_{X_j}^2
    =2\operatorname{Re}\langle\partial_s z(s),z(s)\rangle_{X_j},
\]
where the pairing between $X_{j-1}$ and $X_{j+1}$ relative to $X_j$
is defined by
\[
  \langle f,g\rangle_{X_j}
    :=\int_{\R^2}\mu(\xi)^j(\widehat f(\xi),\widehat g(\xi))_Y\,\dd\xi.
\]
Here $\mu(\xi)=1+|\xi|^2$, and the pairing agrees with the $X_j$ inner
product whenever both factors belong to $X_j$.
\end{lemma}

\noindent\emph{Proof.}
The direct Fourier-truncation proof is given in Appendix~\ref{app:trace}.

\begin{lemma}[Higher-order linear solvability]\label{lem:linear-profile}
  On a finite slab, let $k\geq2$, assume \eqref{step6:eq:a} and \eqref{step6:eq:coeffhigher},
  and let $B,c$ be $U$-independent real coefficients satisfying \eqref{step6:eq:coeffhigher}
  componentwise. For $P=\partial_s-a\lap-B\cdot\nabla_x-c$ and $u_0\in X_k$, the equation
  $Pu=0$, $u(0)=u_0$, has a unique solution in
  \[
    C([0,T];X_k)\cap C^1([0,T];X_{k-2})
    \cap L^2(0,T;X_{k+1})\cap H^1(0,T;X_{k-1}),
  \]
  with the estimate \eqref{step6:eq:basicest} with indices $2,3,1$ replaced by $k,k+1,k-1$,
  respectively. The constant depends only on the slab, ellipticity and indicated coefficient bounds
  and $k$, not on $u_0$. In the special case $k=2$, $B=c=0$, the conclusion
holds under \eqref{step6:eq:a} alone, without the Bochner-space
assumption \eqref{step6:eq:coeffhigher}.
\end{lemma}

\noindent\emph{Proof strategy.}
Set
\[
  \mathbb E(T)=H^1(0,T;X_0)\cap L^2(0,T;X_2),\qquad
  \mathbb E_0(T)=\{v\in\mathbb E(T):v(0)=0\text{ in }X_1\}.
\]
The trace is well-defined by Lemma~\ref{lem:parabolic-trace} with $j=1$.
In Appendix~\ref{app:linear-estimate}, we first derive the zero-trace a priori estimate \eqref{step6:eq:direct}. In Appendix~\ref{app:linear-continuity}, we then establish the bounded isomorphism $P:\mathbb E_0(T)\to L^2(0,T;X_0)$ by the method of continuity.
The nonzero initial datum is lifted by the heat semigroup; difference
quotients give the higher-order spatial estimates, and the trace lemma
gives time continuity. The full proof, including the $L^2$-in-time
highest-coefficient estimates and the special case $k=2$, appears in
Sections~\ref{app:linear-estimate}--\ref{app:linear-time}.

\begin{proof}[Proof of Proposition~\ref{step6:prop:basic}]
  We apply the special case $k=2$, $B=c=0$ of Lemma~\ref{lem:linear-profile}.
  In Sections~\ref{app:linear-lift} and \ref{app:linear-quotients}(a), the highest coefficient terms are
  controlled by the bounded weak gradient of $a$ in \eqref{step6:eq:a};
  no strong Bochner measurability into $W^{1,\infty}$ is required.
  Since the solution exists on every finite slab and uniqueness ensures that the solutions agree on overlapping slabs, they define a global solution satisfying \eqref{step6:eq:basicest} for every finite $T>0$.

  For the energy estimates put $z=\lap u$ and
  \begin{align*}
    E_2&=\norm u_{X_2}^2=\norm u_{X_0}^2+2\norm{\nabla_xu}_{X_0}^2+\norm z_{X_0}^2,\\
    D_2&=\norm{\nabla_xu}_{X_2}^2=\norm{\nabla_xu}_{X_0}^2+2\norm z_{X_0}^2+\norm{\nabla_xz}_{X_0}^2.
  \end{align*}
  Integrating by parts over $\R^2$, we obtain the following identities for almost every $s\in(0,T)$:
  \begin{align*}
    \tfrac12\tfrac{\dd}{\dd s}\norm u_{X_0}^2
      &=-\int a\norm{\nabla_xu}_Y^2\dd x-\int\sum_i(\partial_i a)\operatorname{Re}(\partial_i u,u)_Y\dd x,\\
    \tfrac12\tfrac{\dd}{\dd s}\norm{\nabla_xu}_{X_0}^2
      &=-\int a\norm z_Y^2\dd x,\\
    \tfrac12\tfrac{\dd}{\dd s}\norm z_{X_0}^2
      &=-\int a\norm{\nabla_xz}_Y^2\dd x-\int\sum_i(\partial_i a)\operatorname{Re}(z,\partial_i z)_Y\dd x.
  \end{align*}
  The regularity established in \eqref{step6:eq:basicest} gives $z\in L^2(0,T;X_1)$. Since $a$ and its weak spatial gradient are uniformly bounded, we also have $az\in L^2(0,T;X_1)$, and hence $\partial_s z=\Delta_0(az)\in L^2(0,T;X_{-1})$. Thus Lemma~\ref{lem:parabolic-trace}, applied with $j=0$, justifies the differentiation of $\norm{z}_{X_0}^2$ through the duality pairing between $X_{-1}$ and $X_1$ relative to $X_0$.
  Integration by parts with cutoffs $\chi(x/R)$ introduces only errors bounded by
  $CR^{-1}$ times products of the relevant $L^2$ norms, which tend to zero.
  All remaining products are integrable by the Cauchy--Schwarz inequality, so no additional boundary conditions at infinity are required.
  Applying Young's inequality and recalling that $K_T$ bounds the Euclidean norm of $\nabla_x a$, we obtain
  \begin{equation}\label{step6:eq:energy}
    E_2'+\lambda_0 D_2\leq c_T E_2,\qquad c_T=K_T^2/\lambda_0.
  \end{equation}
  In particular,
  $e^{-c_Ts}E_2(s)+\lambda_0\int_0^s e^{-c_Tt}D_2(t)\dd t\leq E_2(0)$.
  If we integrate the middle identity separately we obtain \eqref{step6:eq:H1} at every time,
  since the energies are absolutely continuous. The same calculation with $Y=L^2(\R_U)$
  is justified by $H^r(\R_U)\hookrightarrow L^2(\R_U)$. In both norms the gradient energy
  is nonincreasing, and $2\lambda_0\int_0^s\norm{\lap u}_{X_0}^2\dd t$ is bounded by the initial energy.
\end{proof}

\subsection{Higher-order and weighted propagation}

\begin{proposition}[Higher-order and weighted propagation]\label{step6:prop:higher}
  Suppose \eqref{step6:eq:a} and \eqref{step6:eq:coeffhigher} hold for $k\geq2$ and every finite $T$.
  If $u_0\in X_k$, then the solution of \eqref{step6:eq:cauchy} satisfies
  $u\in C([0,\infty);X_k)\cap C^1([0,\infty);X_{k-2})$ and
  \begin{equation}\label{step6:eq:higher}
    \sup_{s\leq T}\norm{u(s)}_{X_k}^2+
    \int_0^T(\norm u_{X_{k+1}}^2+\norm{\partial_s u}_{X_{k-1}}^2)\dd s
     \leq C_{T,k}\norm{u_0}_{X_k}^2.
  \end{equation}
  For $\sigma\geq0$ define $w_\sigma=\langle x\rangle^\sigma=(1+|x|^2)^{\sigma/2}$ and
  $\HH_\sigma^{r,k}=\{f:w_\sigma f\in X_k\}$. If $w_\sigma u_0\in X_k$, then
  $w_\sigma u\in C([0,T];X_k)\cap C^1([0,T];X_{k-2})$ and
  \begin{equation}\label{step6:eq:weightedestimate}
    \begin{split}
      \sup_{s\leq T}\norm{w_\sigma u(s)}_{X_k}^2+\int_0^T\bigl(
       \norm{w_\sigma u}_{X_{k+1}}^2+\norm{w_\sigma\partial_s u}_{X_{k-1}}^2\bigr)\dd s
       \leq C_{T,k,\sigma}\norm{w_\sigma u_0}_{X_k}^2.
    \end{split}
  \end{equation}
  Constants depend on the indicated indices, $T$, ellipticity and coefficient bounds, not on $u_0$.
\end{proposition}
\begin{proof}
 The unweighted assertion follows from Lemma~\ref{lem:linear-profile} with $B=c=0$, since uniqueness ensures that the solutions on overlapping time slabs agree and thus define a global solution. For the weighted assertion put $b_\sigma=\nabla_x\log w_\sigma=\sigma x/(1+|x|^2)$. Formally setting $v=w_\sigma u$ gives the following equation. We will solve it independently for $v$ and then identify $w_\sigma^{-1}v$ with the original solution; this avoids assuming weighted regularity in advance.
  The conjugated equation is
  \begin{equation}\label{step6:eq:weighted}
    \partial_s v=a\lap v-2ab_\sigma\cdot\nabla_xv
              +a(|b_\sigma|^2-\operatorname{div}b_\sigma)v.
  \end{equation}
  Since $b_\sigma$ and all its derivatives are bounded, the induced lower-order coefficients
  satisfy \eqref{step6:eq:coeffhigher} by the product rule. Applying Lemma~\ref{lem:linear-profile}, we solve the conjugated equation \eqref{step6:eq:weighted} with initial datum $v(0)=w_\sigma u_0$, without assuming any weighted regularity of the original solution $u$.
  The inverse weight and its derivatives are bounded, hence $w_\sigma^{-1}v$ lies in the
  unweighted solution class and solves \eqref{step6:eq:cauchy}. By uniqueness we can identify it with $u$.
  The estimate for $v=w_\sigma u$ gives \eqref{step6:eq:weightedestimate} without presupposing
  weighted integrability of the unknown solution.
\end{proof}

\begin{remark}\label{step6:rem:gap}
  In the scalar construction $a=e^{-2\phi}$ is continuous into
  $W^{1,\infty}$ by the closed-slab Schauder regularity and the chain rule,
  so \eqref{step6:eq:coeffhigher} holds for $k=2$ there. For $k\geq4$
  it follows from Lemma~\ref{lem:coeffregularity} under its initial
  H\"older hypothesis. The general-coefficient case of
  Proposition~\ref{step6:prop:basic} does not require the stronger
  Bochner-space assumption. On time strips separated from $s=0$, the uniform bounds on all spatial derivatives of $a$ established in \eqref{eq:positive-time}, together with time cutoffs and the higher-order regularity argument of Lemma~\ref{lem:linear-profile}, yield higher spatial regularity of $u$. There is no parabolic smoothing in $U$. The weighted estimates above
  concern a fixed polynomial weight and are finite-time, not uniform-in-time, estimates.
\end{remark}

\begin{corollary}[Pointwise bounds]\label{cor:profile-max}
  Under Proposition~\ref{step6:prop:higher}, with $r\geq1$ and $k\geq4$,
  \[
    \inf_x u_0(U,x)\leq u(s,U,x)\leq\sup_x u_0(U,x),\qquad
    \norm{u(s)}_{L^\infty_{U,x}}\leq\norm{u_0}_{L^\infty_{U,x}}.
  \]
\end{corollary}
\begin{proof}
  The vector-valued spatial Sobolev embedding $H^k_x(H^r_U)\hookrightarrow C_b^2(\R^2_x;H^r_U)$
  for $k>3$, followed by $H^r_U\hookrightarrow C_b(\R_U)$ for $r>1/2$, gives a bounded
  continuous representative with two continuous spatial derivatives. Since $k-2>1$, the
  same embeddings give joint continuity of $\partial_s u$ on each finite slab. The equation thus holds
  pointwise for each $U$. The whole-space barrier argument in Proposition~\ref{prop:global-phi},
  applied to the operator $\partial_s-a\Delta_0$ and the constant sub- and supersolutions
  $\inf_x u_0(U,x),\sup_x u_0(U,x)$, proves the bounds.
\end{proof}

\subsection{Completion of the proof of Theorem~\ref{thm:global-brinkmann}}

\begin{proof}[Proof of Theorem~\ref{thm:global-brinkmann}]
  Proposition~\ref{prop:global-phi} supplies $\phi$ and global uniform ellipticity.
   Lemma~\ref{lem:coeffregularity} supplies the coefficient bounds.
   Proposition~\ref{step6:prop:higher} supplies $u$ with the asserted time and space regularity.
  For $i+|\beta|\leq2$, one has
  \[\partial_U^i\partial_x^\beta u\in C([0,T];H^{r-i}(\R_U;H^{k-|\beta|}(\R_x^2))).\]
  Since $r-i>1/2$ and $k-|\beta|>1$, iterated Sobolev embeddings give joint continuity
  and boundedness of these derivatives. Likewise $X_{k-2}\hookrightarrow C_b(\R_U\times\R^2)$
  gives continuity of $\partial_s u$. Together with the scalar regularity and smoothness of
  $H_{\mathrm{pw}}$, this makes the metric $C^2$ in spacetime variables and $C^1$ in flow time,
  with the relevant derivatives jointly continuous. No boundedness of $H_{\mathrm{pw}}$ is needed.
  Proposition~\ref{prop:reduction} therefore gives the classical Ricci-flow equation.
  The null block has determinant $-1$ and the transverse block is positive definite,
  so the metric is Lorentzian; parallelism of $\partial_V$ follows from the reduction.
  Scalar comparison gives uniqueness of $\phi$, hence of $a$.
  If two competing profiles have the stated continuous regularity,
  their difference $v$ satisfies $Pv=0$ with $P=\partial_s-a\lap$ and
  $v(0)=0$. Since $k\ge4$, the embeddings $X_k\hookrightarrow X_2$
  and $X_{k-2}\hookrightarrow X_0$ give
  $v\in C([0,T];X_2)$ and $\partial_s v\in C([0,T];X_0)$.
  On the finite slab this implies $v\in\mathbb E_0(T)$, even
  without assuming the two higher time-integrated regularity
  conditions for the competitors. Equation~\eqref{step6:eq:direct}
  gives $\|v\|_{\mathbb E(T)}=0$, proving uniqueness within the
  stated ansatz.
\end{proof}

\begin{remark}
  For classical metric reconstruction, $r\geq3$ and $k\geq4$ already suffice, under the
    initial Hölder hypothesis of Theorem~\ref{thm:global-brinkmann} . We retain $k\geq6$ for   Theorem B .
  The scalar derivative bounds away from $s=0$ and the finite-time weighted estimates do not by themselves imply quantitative asymptotic decay, uniform-in-time weighted stability or Lorentzian geodesic completeness.
\end{remark}

\section{Quantitative stability and Gaussian asymptotics}\label{sec:quantitative-stability}
\begin{theorem}[Quantitative stability and Gaussian asymptotics]\label{thm:quantitative-stability}
Assume  $k\geq6$ and  the hypotheses of Theorem~\ref{thm:global-brinkmann} and, for $c\in\R$ and $\sigma>1$,
\[
 \phi_0-c\in H^k_\sigma(\R^2),\qquad u_0\in\HH^{r,k}_\sigma,
\]
where the polynomially weighted spaces are defined in Section~\ref{step32:step1}. Put
$\rho_\infty=e^{2c}$, $q=e^{2\phi}-\rho_\infty$, $a=e^{-2\phi}$ and
$a_\infty=e^{-2c}$. Let $G_s(x)=(4\pi a_\infty s)^{-1}\exp(-|x|^2/(4a_\infty s))$ and $\Gamma=G_1$.
Then the following assertions hold.
\begin{enumerate}[label=\textup{(\roman*)},leftmargin=*]
\item The transverse signed mass $M_q=\int_{\R^2}q_0\,\dd x$ is conserved, and $\|q(s)\|_1\leq\|q_0\|_1$. The profile has uniformly bounded $L^1_x$ norm and a bounded limiting mass
\[
 M_u^\infty(U)=\int u_0(U,x)\,\dd x+
 \int_0^\infty\!\int u(s,U,x)\lap a(s,x)\,\dd x\,\dd s,
\]
with $\sup_U|\int u(s,U,x)\,\dd x-M_u^\infty(U)|\leq C(1+s)^{-1}$. The leading asymptotic coefficient of the mass defect is identified in Proposition~\ref{prop:mass-defect}.
\item For $1\leq p\leq\infty$ and $s\geq0$,
\[
 \|q(s)\|_p+\|\phi(s)-c\|_p+\sup_U\|u(s,U)\|_p
 \leq C_p(1+s)^{-(1-1/p)}.
\]
For every fixed integer $j\geq0$ and $s\geq1$,
\[
 \|\partial_x^j q(s)\|_\infty+\sup_U\|\partial_x^j u(s,U)\|_\infty
 \leq C_j(1+s)^{-1-j/2}.
\]
Also $\|a-a_\infty\|_\infty\leq C(1+s)^{-1}$, and $\sup_x\langle x\rangle|\nabla_0q(s,x)|\leq C(1+s)^{-1}$ for $s\geq1$.
\item Write $\mathcal Q(s,\xi)=s q(s,\sqrt{s}\xi)$ and $\mathcal U(s,U,\xi)=s u(s,U,\sqrt{s}\xi)$. For $j=0,1,2$,
\[
 \partial_\xi^j(\mathcal Q-M_q\Gamma)\to0,\qquad
 \partial_\xi^j(\mathcal U-M_u^\infty\Gamma)\to0
\]
in $L^\infty_\xi$ and in $L^1_p(\R^2_\xi)$ for every $0\leq p<\sigma-1$, uniformly in $U$ for the second limit. Here $\|f\|_{L^1_p}=\int\langle\xi\rangle^p|f|\,\dd\xi$.
Moreover, for $0<\nu\leq1$, $\nu<\sigma-1$,
$\|q(s)-M_qG_s\|_\infty\leq C_\nu s^{-1-\nu/2}$ for $s\geq2$.
\item For the geometric conclusions, assume that the fixed background is the homogeneous trace-free quadratic profile \[ H_{\mathrm{pw}}(U,x) =A(U)((x^1)^2-(x^2)^2)+2B(U)x^1x^2, \qquad A,B\in C^\infty(\R). \] The metric $g(s)$ converges to the stationary plane-wave metric \[ g_\infty=-2\,\dd U\,\dd V +e^{2c}\delta_{ij}\,\dd x^i\dd x^j +H_{\mathrm{pw}}\,\dd U^2. \] In the fixed Brinkmann coordinates, the metric difference and its transverse spatial derivatives satisfy \[ \|\partial_x^j(g(s)-g_\infty)\|_\infty \leq C_j(1+s)^{-1-j/2}, \qquad j=0,1,2. \] The Ricci tensor, scalar curvature and transverse Riemann curvature components decay at rate $O((1+s)^{-2})$. The fully covariant Riemann curvature tensor converges to that of $g_\infty$ at rate $O((1+s)^{-1})$ uniformly in the transverse and $V$-coordinates and on compact $U$-intervals. On bounded transverse regions, the convergence rate improves to $O((1+s)^{-3/2})$. The leading asymptotic profiles of the Gaussian curvature and the wave-curvature correction are given by \eqref{eq:step12-K-limit} and \eqref{eq:step12-wave-limit}, respectively. The corresponding Ricci and transverse Riemann curvature profiles are given in paragraph~\ref{b:paragraph:12.3}. The weighted curvature convergence established in paragraph~\ref{b:paragraph:12.6} holds in $L^1_p$ for $0\leq p<\sigma-1$ for the transverse and Ricci curvature profiles, and for $0\leq p<\sigma-2$ for the leading wave-curvature correction. If $A$ and $B$ are bounded, all wave-curvature estimates hold uniformly on the entire $U$-axis. 
\end{enumerate}
The analytic assertions do not require the quadratic specialization of $H_{\mathrm{pw}}$.
\end{theorem}
\begin{remark}[Curvature norms] All tensor-component norms in Theorem~\ref{thm:quantitative-stability} are Euclidean norms of the component arrays in the fixed Brinkmann coordinates. The corresponding estimates are therefore coordinate-dependent and do not constitute invariant Lorentzian norm estimates or estimates in an adapted frame. \end{remark}
\subsection{Proof of Theorem~\ref{thm:quantitative-stability}}
\pushQED{\qed}

The proof is organized into twelve steps. We begin by establishing global integrability, signed mass conservation, and decay and derivative estimates for the transverse perturbation. The resulting quantitative control of the diffusion coefficient provides the basis for the analysis of the profile equation and its mass evolution. We then derive Gaussian asymptotics, polynomial moment bounds and weighted spatial localization. Finally, we translate these analytic estimates into metric and curvature asymptotics, including differentiated and weighted convergence.

\Bpart{step32:step1}{Initial integrability and logarithmic diffusion}
Write $m=\inf\phi_0$, $M=\sup\phi_0$, $\lambda=e^{-2M}$ and $\Lambda=e^{-2m}$. By Theorem~\ref{thm:global-brinkmann}, we know that $m\le\phi\le M$ and $0<\lambda\le a\le\Lambda$ globally. Since $\phi_0-c\in L^2(\R^2)$ and $\R^2$ has infinite Lebesgue measure, we necessarily have $m\leq c\leq M$. Indeed, otherwise $|\phi_0-c|$ would be bounded below by a strictly positive constant on $\R^2$, contradicting square integrability. We use the weighted norms
\[
 \|f\|_{H_\sigma^k}^2=\sum_{|\beta|\le k}\|\langle x\rangle^\sigma \partial_x^\beta f\|_2^2,\qquad
 \mathcal H_\sigma^{r,k}=H^r(\R_U;H_\sigma^k(\R_x^2)).
\]
The weighted norms are equivalent to the corresponding product-weight Sobolev norms, since, for every multi-index $\gamma$, \[ \langle x\rangle^{\mp\sigma} \partial_x^\gamma\langle x\rangle^{\pm\sigma} \] is bounded. Applying the Cauchy--Schwarz inequality with the weight $\langle x\rangle^\sigma$ and evaluating the resulting integral in polar coordinates, we obtain
\begin{equation}\label{eq:weighted-L1-estimate}
 \|f\|_1\le (\pi/(\sigma-1))^{1/2}\|\langle x\rangle^\sigma f\|_2 .
\end{equation}
The integral mean-value formula for the exponential implies
\[
 2e^{2m}|\phi-c|\le|q|\le2e^{2M}|\phi-c|,
 \qquad \|\langle x\rangle^\sigma q_0\|_2\le C\|\phi_0-c\|_{H_\sigma^k}.
\]
In particular $q_0\in L^1\cap L^2\cap L^\infty$. The Sobolev embedding (cf.~\cite[Sec.~5.6.3]{Evans2010}) and the Hilbert-valued embedding $H^1(\R_U;H_\sigma^k)\hookrightarrow C_b(\R_U;H_\sigma^k)$ imply
\begin{equation}\label{eq:uniform-U-initial}
 \sup_U\|u_0(U)\|_{H_\sigma^k}\le C\|u_0\|_{\mathcal H_\sigma^{r,k}}.
\end{equation}
Thus the initial $L^1,L^2,L^\infty$ and Dirichlet norms are uniform in $U$. The initial perturbations $\phi_0-c$ and $u_0$ can be approximated in their respective weighted Sobolev spaces by first applying spatial cutoffs and then mollifying. Convergence of the cutoff approximations follows from the Leibniz rule, the bounds $|\partial_x^\gamma\chi_R|\leq C_\gamma R^{-|\gamma|}$ and the dominated convergence theorem. The Sobolev embeddings and weighted Cauchy--Schwarz estimate established above ensure that the approximations also converge in the required transverse norms.

By differentiating $\rho=e^{2\phi}$ we obtain $\partial_s \rho=\Delta_0\log\rho$ and
\begin{equation}\label{eq:q-divergence}
 \partial_s q=\operatorname{div}_0(a\nabla_0q)=a\Delta_0q-a^2|\nabla_0q|^2,\qquad a=(\rho_\infty+q)^{-1}.
\end{equation}
We use $w=\log(\rho_\infty+q)-\log\rho_\infty=2(\phi-c)$, and arrive at
\begin{equation}\label{eq:q-logarithmic-flux}
 \partial_s q=\Delta_0w,\qquad \operatorname{sgn}w=\operatorname{sgn}q,\qquad |w|\le\Lambda|q|.
\end{equation}
This contrasts with $\partial_s u=a\Delta_0u$. The general connection to logarithmic diffusion and surface Ricci flow is discussed in \cite{Vazquez2006,ToppingYin2017}; related two-dimensional Riemannian stability results are \cite{SchnurerSchulzeSimon2008,IsenbergJavaheri2009}. These references provide the analytical background, but the convergence of the Brinkmann metric is established independently below.

\Bpart{step32:step2}{\texorpdfstring{Global $L^1$ bound and conservation of signed mass}{Global L1 bound and conservation of signed mass}}
\textit{Nonincrease of the absolute mass.} \\We first control $\int|q|$ without presupposing global integrability of the evolving solution.
For $\beta_\varepsilon(z)=\sqrt{z^2+\varepsilon^2}$, convexity gives $\Delta_0\beta_\varepsilon(w)\ge\beta_\varepsilon'(w)\Delta_0w$. On the other hand, $\partial_s\beta_\varepsilon(q) =\beta_\varepsilon'(q)\partial_s q$. Since $\partial_s q=\Delta_0 w$ and $\operatorname{sgn}q=\operatorname{sgn}w$, we may pass to the limit $\varepsilon\downarrow0$ on compact subsets at positive times. Classical regularity and dominated convergence then yield Kato's inequality \cite{Kato1972}:
\begin{equation}\label{eq:stability-kato}
 \partial_s|q|\le\Delta_0|w|\quad\text{in\ }\mathcal{D}'.
\end{equation}
No global integrability of $q(s)$ has yet been used. Let $\psi_R=\exp[-(\langle x\rangle-1)/R]$, so that $\psi_R\uparrow1$, $\psi_R\in L^1$,
$|\nabla\psi_R|\le R^{-1}\psi_R$ and $|\Delta_0\psi_R|\le (2R^{-1}+R^{-2})\psi_R$. Let $\zeta\in C_c^\infty((0,\infty))$ be nonnegative and let $\chi_L=\chi(x/L)$ be a smooth cutoff satisfying $0\leq\chi_L\leq1$, equal to one on $B_L$ and supported in $B_{2L}$. We test \eqref{eq:stability-kato} with $\zeta(s)\psi_R(x)\chi_L(x)$. At fixed $R$, the annular product errors from differentiating $\chi_L$ tend to zero: $q,w$ are bounded and the exponential factor on $L\le|x|\le2L$ dominates the powers of $L$ from area and cutoff derivatives. Thus $F_R(s)=\int_{\R^2}\psi_R|q(s)|\,\dd x$ satisfies the distributional differential inequality \[ F_R'\leq\Lambda(2R^{-1}+R^{-2})F_R. \]

Since $\psi_R\in L^1$ and $q$ is uniformly bounded, $C\psi_R$ is an integrable dominating function independent of time. Pointwise continuity of $q$ and dominated convergence imply continuity of $F_R$, including at zero, so that the distributional differential inequality can be integrated with initial value $F_R(0)$. At fixed $R$ the compact cutoff has already been removed using the exponential weight. Applying Gr\"onwall's inequality on $[s,t]$ and then removing the exponential weight by monotone convergence as $R\to\infty$ gives

\begin{equation}\label{eq:stability-L1-contraction}
 \|q(t)\|_1\le\|q(s)\|_1\le\|q_0\|_1\quad(0\le s\le t).
\end{equation}

\textit{Conservation of signed mass.} Now test the signed equation with $\chi_R$. The flux error on $[0,t]$ is bounded by $C\Lambda tR^{-2}\|q_0\|_1$. Removing the cutoff proves $\int q(t)=M_q=\int q_0$. In contrast to the absolute-mass estimate, this identity determines the amplitude of the limiting Gaussian. It does not require the strong $L^1$ continuity proved next.

\textit{Strong $L^1$ continuity.} To obtain the strong trace needed in the subsequent heat-kernel arguments, test Kato with $(1-\chi_R)\chi_L$, $L>2R$, then remove $L$ first. The same flux estimate gives

\[
 \sup_{0\le t\le T}\int_{|x|>2R}|q(t,x)|dx
 \le\int_{|x|>R}|q_0|dx+C\Lambda TR^{-2}\|q_0\|_1\to0.
\]
Local classical continuity plus uniform tightness yields $q\in C([0,T];L^1)$. In particular, $q(s)\to q_0$ strongly in $L^1(\R^2)$ as $s\downarrow0$. This initial trace property is a consequence of the cutoff argument rather than an additional assumption.

\Bpart{step32:step3}{Transverse energy, Nash inequality and decay}

The $L^1$ bound alone does not give quantitative decay. We relate the evolution of the $L^2$ norm to spatial gradient dissipation, so that Nash's inequality yields a closed differential inequality for the squared $L^2$ norm.

Since $q$ is uniformly bounded in $L^\infty$ and continuous in $L^1$, the interpolation inequality \[ \|q(s)-q(t)\|_2^2 \leq \|q(s)-q(t)\|_\infty \|q(s)-q(t)\|_1 \] implies that $q\in C([0,T];L^2(\R^2))$. We multiply \eqref{eq:q-divergence} by $q\chi_R^2$ and integrate, hence we obtain a localized gradient dissipation estimate, in which the error arising from the spatial cutoff is bounded, by Young's inequality, by \[ CR^{-2}\int_0^T\|q(s)\|_2^2\,\dd s. \] Applying Fatou's lemma as $R\to\infty$ yields $\nabla_0 q\in L^2(0,T;L^2(\R^2))$. With this global integrability established, the mixed term arising from the spatial cutoff tends to zero by the Cauchy--Schwarz inequality. Consequently,
\begin{equation}\label{eq:stability-transverse-energy}
 \tfrac12\|q(s)\|_2^2+\int_0^s\!\int a|\nabla q|^2=\tfrac12\|q_0\|_2^2 .
\end{equation}

The energy identity \eqref{eq:stability-transverse-energy} and the established $L^2$ continuity yield \[ q\in C([0,T];L^2(\R^2)) \cap L^2(0,T;H^1(\R^2)). \] Moreover, since $a$ is uniformly bounded, the equation $\partial_s q=\operatorname{div}_0(a\nabla_0 q)$ implies \[ \partial_s q\in L^2(0,T;H^{-1}(\R^2)). \] Thus $q$ belongs to the natural energy class of the linear divergence-form equation with prescribed coefficient $a$.

By ellipticity, the time integral of the Dirichlet energy is bounded independently of the final time. Monotone convergence as $s\to\infty$ gives
\[
 \int_0^\infty\|\nabla_0 q(t)\|_2^2\,\dd t
 \leq \frac{\|q_0\|_2^2}{2\lambda}.
\]

Equivalently the squared norm is absolutely continuous, with derivative $-2\int a|\nabla q|^2$. For $M_1=\|q_0\|_1>0$, Nash's two-dimensional inequality \cite[p.~936]{Nash1958}, $\|q\|_2^4\le C_N\|q\|_1^2\|\nabla q\|_2^2$, gives $Y'\le-2\lambda Y^2/(C_NM_1^2)$ for $Y=\|q\|_2^2$. Integrating the inequality for $1/Y$ on intervals where $Y>0$ gives
\[
 Y(s)\le(Y(0)^{-1}+2\lambda s/(C_N M_1^2))^{-1}.
\]

If $Y(0)=0$ the energy identity gives $q=0$; if $Y$ reaches zero later, its nonincrease implies that it remains zero. Thus $\|q(s)\|_2\le C(1+s)^{-1/2}$. Having obtained the $L^2$ decay rate in two transverse dimensions, we now convert this integral estimate into a pointwise estimate by local parabolic boundedness. The realized coefficient is uniformly elliptic in the linear divergence equation. Its energy solution satisfies the local boundedness estimate \cite[Theorem~B, p.~616]{Aronson1968}.

For $0<R<\sqrt{s}$, we map the backward parabolic cylinder $(s-R^2,s]\times B_R(x)$ onto the fixed cylinder $(-1,0]\times B_1(0)$ by introducing the rescaled coordinates \[ \tau=\frac{t-s}{R^2},\qquad y=\frac{z-x}{R}. \] The inverse transformation is given by \[ (\tau,y)\mapsto(s+R^2\tau,x+Ry). \]
The ellipticity bounds are unchanged there. In Aronson's notation the cylinder $Q(\varrho)$ has spatial
radius $\varrho/2$ and backward time length $\varrho^2$.
We apply Theorem~B with $\varrho=1/3$ in the rescaled
variables: its outer cylinder $Q(3\varrho)$ is
$(-1,0]\times B_{1/2}$, contained in the rescaled cylinder.
The inner estimate therefore controls the value at $(0,0)$
by the $L^2$ norm on $(-1,0]\times B_1$.
There are no lower-order or inhomogeneous terms, so the
additive term in that theorem vanishes. By continuity, the estimate extends to the terminal point $(0,0)$ of the rescaled cylinder. Since $\dd t\,\dd z=R^4\,\dd\tau\,\dd y$, the rescaled space-time $L^2$ norm contributes the factor $R^{-2}$. Returning to the original variables, we obtain

\[
 |q(s,x)|\le C R^{-2}\left(\int_{s-R^2}^s\int_{B_R(x)}|q|^2\right)^{1/2}.
\]
Taking $R=\sqrt{s/2}$ gives $|q(s,x)|\le Cs^{-1}$, since $\int_{s/2}^s(1+\tau)^{-1}d\tau\le\log 2$. Combining the large-time decay estimate with the uniform $L^\infty$ bound near $s=0$, and interpolating between $L^1$ and $L^\infty$, we obtain
\begin{equation}\label{eq:stability-transverse-decay}
 \|q(s)\|_p+\|\phi(s)-c\|_p\le C_p(1+s)^{-(1-1/p)},\qquad 1\le p\le\infty .
\end{equation}
It also holds that $|a-a_\infty|=|q|/(\rho_\infty\rho)\le C|q|$.

\Bpart{step32:step4}{Uniform rescaled Schauder estimates}

The purpose of the following rescaling is to transform the large-time problem into a problem on a fixed parabolic cylinder. The factor $T$ compensates for the established decay of $q$, while the spatial scale $\sqrt T$ corresponds to the natural diffusion scale. Uniform derivative estimates in the rescaled variables will therefore yield quantitative derivative decay in the original variables.

\noindent For $s_0\ge1$, $T=s_0/2$, $R=\sqrt T$, we set
\[
 Q(\tau,y)=Tq(s_0+T\tau,x_0+Ry),\qquad b=A_T(Q),\quad
 A_T(z)=(\rho_\infty+T^{-1}z)^{-1}.
\]
On the fixed parabolic cylinder $\mathcal C_0=(-1,0]\times B_3$, the decay estimate for $q$ yields $\|Q\|_\infty\leq C$, and the rescaled equation takes the form \[ \partial_\tau Q=\operatorname{div}_y(b\nabla_y Q). \] Since $b=A_T(Q)=a(s_0+T\tau,x_0+Ry)$, the uniform ellipticity bounds are preserved under rescaling: \[ \lambda\leq A_T(z)\leq\Lambda \] for all $z$ in the range of $Q$. Differentiating $A_T$ with respect to its scalar argument $z$, we obtain \[ A_T^{(\ell)}(z) =(-1)^\ell\ell!T^{-\ell} (\rho_\infty+T^{-1}z)^{-\ell-1}. \] Since $T=s_0/2\geq1/2$, it follows that \[ |A_T^{(\ell)}(z)| \leq 2^\ell\ell!\Lambda^{\ell+1}. \] Thus, for each fixed $\ell$, the derivatives of $A_T$ are bounded uniformly in the rescaling parameter $T$.

\noindent The rescaled backward cylinders have fixed radii and time lengths, independent of $T$ and the spatial centre $x_0$. If necessary, global existence allows us to extend the rescaled time interval beyond $\tau=0$ by a fixed amount. Uniform ellipticity and boundedness of the realized coefficient suffice for the divergence-form H\"older estimate \cite[Theorem~C]{Aronson1968} (see also \cite[Ch.~III, Sec.~10]{LSU1968} and \cite{Moser1964}). It bounds $Q$ in $C^{\theta/2,\theta}$ on a smaller cylinder, hence also $b=A_T(Q)$. The resulting coefficient H\"older bound is subsequently used for the non-divergence Schauder estimate.

To obtain second-order regularity without differentiating the coefficient at this stage, and to retain linear dependence on the local supremum of $Q$, we use a logarithmic transformation. Define

\[
 P=T\bigl(\log(\rho_\infty+T^{-1}Q)-\log\rho_\infty\bigr).
\]
Since $\nabla_y P=b\nabla_y Q$ and
$\partial_\tau P=b\partial_\tau Q$, the divergence-form equation gives
\[
 \partial_\tau P=b\Delta_y P.
\]
The mean value theorem and the positive lower bound for
$\rho_\infty+T^{-1}Q$ imply
$\|P\|_{L^\infty(\mathcal C)}\le C\|Q\|_{L^\infty(\mathcal C)}$
on any of the cylinders under consideration.
The uniform parabolic H\"older bound for $b$ and the interior
non-divergence Schauder estimate
\cite[Theorem~4.9]{Lieberman1996} give, on nested cylinders
$\mathcal C',\mathcal C$ with fixed spatial and past-time margins,
\[
 \|P\|_{C^{1+\eta/2,2+\eta}(\mathcal C')}
 \le C\|Q\|_{L^\infty(\mathcal C)},\qquad 0<\eta<\theta.
\]
The inverse relation $Q=T\rho_\infty(e^{P/T}-1)$ has uniformly
bounded composition derivatives on bounded sets, since $T\ge1/2$.
It follows that $Q$ is uniformly bounded in
$C^{1+\eta/2,2+\eta}(\mathcal C')$ and, more particularly,
\[
 |\nabla_y Q(0,0)|\le C\|Q\|_{L^\infty(\mathcal C)},
\]
where the constant is independent of $T$ and $x_0$.
For the subsequent differentiation, the equation for $Q$ in
non-divergence form is
\[
 \partial_\tau Q-b\Delta_yQ=A_T'(Q)|\nabla_yQ|^2.
\]

\Bparagraph{b:paragraph:4.9}{Higher spatial derivatives.}
In particular $W_i=\partial_{y_i}Q$ satisfies
\[
 \partial_\tau W_i=b\Delta W_i+2A_T'(Q)\nabla Q\cdot\nabla W_i+
 (A_T'(Q)\Delta Q+A_T''(Q)|\nabla Q|^2)W_i.
\]
The differentiation is justified by applying spatial difference quotients to the preceding equation and using the integral representation of difference quotients and their product rule.
 The uniform H\"older bounds and the bounds on $A_T^{(\ell)}$ supply the coefficients and lower-order forcing for each successive derivative. Iterated interior Schauder on finitely many nested cylinders for each order proves $|\partial_y^jQ(0,0)|\le C_j$ with constants independent of the spatial centre $x_0$ and the rescaling parameter $T$.

\Bparagraph{b:paragraph:4.10}{Return to the physical variables.}
Since $\partial_y^jQ=T^{1+j/2}\partial_x^jq$, we obtain
\begin{equation}\label{eq:stability-q-derivative-decay}
 \|\partial_x^j q(s)\|_\infty\le C_j(1+s)^{-1-j/2},\qquad s\ge1.
\end{equation}
The chain rule gives the same estimate for $\partial_x^ja$ when $j\ge1$ and for $\partial_x^j(\phi-c)$ when $j\ge0$. Specifically
\[
 \nabla\phi=\tfrac12a\nabla q,\quad \nabla a=-a^2\nabla q,\quad
 \Delta a=2a^3|\nabla q|^2-a^2\Delta q .
\]
The equation gives $\|\partial_x^j \partial_s a\|_\infty\le C_j(1+s)^{-2-j/2}$ for $s\ge1$. The closed-slab Schauder regularity of $\phi$, together with $a=e^{-2\phi}$, ensures that $\nabla_0 a$, $\Delta_0 a$ and $\partial_s a$ remain uniformly bounded on the initial time interval $[0,1]$. In particular
\begin{equation}\label{eq:stability-integrable-coefficients}
 B_\Delta=\int_0^\infty\|\Delta a\|_\infty ds<\infty,
 \qquad B_\nabla=\lambda^{-1}\int_0^\infty\|\nabla a\|_\infty^2ds<\infty .
\end{equation}
The integrable quantities decay as $(1+s)^{-2}$ and $(1+s)^{-3}$, respectively, whereas the zeroth-order coefficient error need not be time integrable.

The two time-integrability properties in \eqref{eq:stability-integrable-coefficients} are central to the profile analysis: the first controls possible growth of the profile's $L^1$ norm and its mass drift, while the second controls the additional term in its $L^2$ energy inequality.
\Bpart{step32:step5}{Profile estimates and limiting mass}
Fix $U\in\R$ and omit its explicit dependence in the spatial norms. Throughout the argument, we use the initial bounds from \eqref{eq:uniform-U-initial}, which are uniform in $U$. The maximum principle (cf.~\cite[Ch.~2]{Lieberman1996}) gives $\|u(s)\|_\infty\le\|u_0\|_\infty$. Applying the chain rule to a smooth convex approximation of the absolute value function and passing to the limit, we obtain \[ \partial_s|u|\leq a\Delta_0|u| \] in the distributional sense. Testing with $\psi_R\chi_L$, as in Section~\ref{step32:step2}, moves the Laplacian onto $a\psi_R\chi_L$. At fixed $R$, annular errors tend to zero since $u$ and the relevant coefficients are bounded and since the exponential decay of $\psi_R$ dominates the polynomial growth of the annular area. The remaining estimate uses
\[
 \Delta(a\psi_R)=\psi_R\Delta a+2\nabla a\cdot\nabla\psi_R+a\Delta\psi_R .
\]

Set $F_R(s)=\int_{\R^2}\psi_R|u(s)|\,\dd x$. The bounds on $\psi_R$ and its derivatives from Section~\ref{step32:step2} imply
\[
 F_R'(s)\leq \bigl(\|\Delta_0a(s)\|_\infty+\varepsilon_R(s)\bigr)F_R(s),
 \qquad \varepsilon_R(s)=\frac{2}{R}\|\nabla_0a(s)\|_\infty
                  +\Lambda\left(\frac{2}{R}+\frac{1}{R^2}\right),
\]
in the distributional sense. At fixed $R$, continuity of $F_R$ follows from pointwise continuity of $u$ and dominated convergence, using the bound $\|u_0\|_\infty\psi_R$. For any fixed $0\leq t\leq s$, Gr\"onwall's inequality gives
\[
 F_R(s)\leq F_R(t)\exp\left(\int_t^s\bigl(\|\Delta_0a(\tau)\|_\infty+\varepsilon_R(\tau)\bigr)\,\dd\tau\right).
\]
Since $\int_t^s\varepsilon_R(\tau)\,\dd\tau\to0$ as $R\to\infty$ on every fixed finite interval, monotone convergence and \eqref{eq:stability-integrable-coefficients} yield $\|u(s,U)\|_1\leq e^{B_\Delta}\|u(t,U)\|_1$ whenever the latter norm is finite. Taking $t=0$, we obtain

\begin{equation}\label{eq:stability-profile-L1}
 \|u(s,U)\|_1\le e^{B_\Delta}\|u_0(U)\|_1.
\end{equation}

This argument restarts at any time. All constants are uniform in $U$. By the scalar-$Y$ version of Lemma~\ref{lem:parabolic-trace}, the energy identity is justified for the profile in $H^1(0,T;L^2)\cap L^2(0,T;H^2)$. Setting $Y_u(s)=\|u(s)\|_2^2$, we integrate by parts using spatial cutoffs and subsequently pass to the limit as the cutoff radius tends to infinity. This yields
\[
 Y_u'=-2\int a|\nabla u|^2-2\int u\nabla a\cdot\nabla u
 \le-\lambda\|\nabla u\|_2^2+b_u(s)Y_u,
 \qquad b_u=\lambda^{-1}\|\nabla a\|_\infty^2 .
\]
Combining Nash's inequality with the uniform $L^1$ bound \eqref{eq:stability-profile-L1}, we obtain $Y_u'\le-\kappa_uY_u^2+b_uY_u$ with $\kappa_u>0$ uniform in $U$. Set $B(s)=\int_0^s b_u$ and $Z=e^{-B}Y_u$. Then $Z'\le-\kappa_u e^B Z^2$ and we integrate the inequality for $1/Z$ on intervals where $Z>0$. If $Z$ reaches zero, uniqueness for the profile equation gives $u=0$ thereafter. Thus, for $Y_u(0)>0$,
\[
 Y_u(s)\le \frac{e^{B(s)}}{Y_u(0)^{-1}+\kappa_u\int_0^s e^{B(t)}dt}
 \le C(1+s)^{-1}.
\]
If $u_0(U,\cdot)\equiv0$, uniqueness implies $u(s,U,\cdot)\equiv0$ for all $s\geq0$, so the asserted estimate holds trivially.
\\

\Bparagraph{b:paragraph:5.extra}{Evolution family and ultracontractivity.} Since the coefficient $a(s,x)$ depends on time, the solution operator is naturally described by a two-parameter evolution family rather than a time-independent semigroup. The operator $\mathcal E(s,t)$ maps an initial datum at time $t$ to the corresponding solution at time $s$. We now establish a smoothing estimate for this evolution family with a constant independent of the initial and terminal times. This general estimate depends only on the elapsed time $s-t$, so it applies to solutions started at arbitrary times, not just to the prescribed profile.
On $H^1(\R^2)$ consider the non-autonomous form
\[
 \mathfrak a_s(v,w)=\int a\nabla v\cdot\nabla w+\int w\nabla a\cdot\nabla v .
\]
The family of bilinear forms $\mathfrak a_s$ is measurable in $s$ and uniformly bounded on each finite time interval. Applying Young's inequality, we obtain
$\mathfrak a_s(v,v)\ge(\lambda/2)\|\nabla v\|_2^2-(b_u(s)/2)\|v\|_2^2$. Adding a sufficiently large multiple of $\|v\|_2^2$ yields uniform coercivity there. Lions' non-autonomous variational theorem \cite{Lions1961} gives the unique energy solution with continuous $L^2$ trace (Lemma~\ref{lem:parabolic-trace}, $j=0$), defining $\mathcal E(s,t)$ on $L^2$ with the composition law by uniqueness. By uniqueness in the energy class, the solution defined by the evolution family coincides with the profile solution. Testing the variational equation with the negative part of the solution (cf.~\cite[Ch.~III, Secs.~2--3]{LSU1968}) and applying Gr\"onwall's inequality shows that nonnegative initial data remain nonnegative. Thus the evolution family is positivity-preserving. For nonnegative initial data $f\in L^1\cap L^2$,
let $v(s)=\mathcal E(s,t)f\geq0$. Since
$\psi_R\in H^1(\R^2)$, it is an admissible test
function in the variational formulation. Testing the equation with $\psi_R$, which is independent of time, yields, for almost every $s>t$,
\[
 \frac{d}{ds}\int v\psi_R
 =-\int\nabla v\cdot\nabla(a\psi_R)
 =\int v\Delta_0(a\psi_R).
\]
The last integration by parts is justified by approximating the functions in the relevant Sobolev spaces by smooth, compactly supported functions and passing to the limit, since $a$ and its first
two spatial derivatives are bounded on finite slabs and $\psi_R$ and
its derivatives are square-integrable. The weighted estimate and cutoff
limit leading to \eqref{eq:stability-profile-L1} therefore apply also to
the energy solution, giving the same restarted $L^1$ bound.
Positivity extends it to signed data.

For smooth nonnegative compactly supported $f$, let $v(\tau)=\mathcal E(\tau,t)f$. Interior regularity for smooth positive-time coefficients \cite[Ch.~III, Sec.~12]{LSU1968} permits the non-divergence parabolic Harnack inequality \cite{KrylovSafonov1981}. Choosing $R=\frac12\sqrt{s-t}$, we have $s-2R^2=(s+t)/2>t$. Hence the entire parabolic cylinder \[ (s-2R^2,s+2R^2)\times B_{2R}(x_0) \] lies strictly after the initial time $t$.
Since the solution exists globally in flow time, the cylinder may extend beyond the evaluation time $s$. After parabolic
rescaling the Harnack constant depends only on dimension and ellipticity.

Apply Harnack first to the positive solution $v+\varepsilon$,
$\varepsilon>0$, comparing the earlier point $(s,x_0)$ to the later
ball $B_{R/2}(x_0)$ at time $s+R^2$, strictly inside the rescaled
cylinder. Its constant is independent of $\varepsilon$. Letting
$\varepsilon\downarrow0$, then bounding the infimum by the ball average
and using the restarted $L^1$ bound gives
\[
 v(s,x_0)\le C\inf_{B_{R/2}(x_0)}v(s+R^2,\cdot)
 \le C R^{-2}\|v(s+R^2)\|_1\le C(s-t)^{-1}\|f\|_1 .
\]

For general nonnegative data $f\in L^1\cap L^2$, we choose smooth nonnegative approximations converging to $f$ in both norms. The boundedness of the evolution operators on $L^2$ implies convergence of the corresponding solutions in $L^2$, and hence almost everywhere along a subsequence. Passing to the limit then extends the estimate to all nonnegative data in $L^1\cap L^2$. Positivity gives $|\mathcal E(s,t)f|\le\mathcal E(s,t)|f|$. Finally density and the $L^1$ bound extend the evolution to all $L^1$ data, with simultaneous $L^\infty$ convergence for fixed $s>t$. Hence
\[
 \|\mathcal E(s,t)\|_{1\to\infty}\le C(s-t)^{-1},\qquad s>t\ge0.
\]
Applying this with $t=0$, combining with the initial maximum bound, and interpolating with \eqref{eq:stability-profile-L1} yields
$\sup_U\|u(s,U)\|_p\le C_p(1+s)^{-(1-1/p)}$.

\Bparagraph{b:paragraph:5.6}{Spatial smoothing.} Before invoking Schauder estimates, note that evaluation in $U$
in Theorem~\ref{thm:global-brinkmann} gives
\[
 u(\cdot,U)\in C([0,T'];H^k)\cap C^1([0,T'];H^{k-2})
\]
on any finite slab, with norms uniform in $U$.
Since $k\geq6$, $H^{k-2}(\R^2)\hookrightarrow C_b^{2+\alpha}(\R^2)$
for $0<\alpha<1$. Thus $u$ is Lipschitz in time with values in
$C_b^{2+\alpha}$, and $\partial_su=a\Delta_0u$ is parabolically
$\alpha$-H\"older by the coefficient regularity. This supplies the
initial $C_b^{1+\alpha/2,2+\alpha}$ class on finite slabs. However, uniform bounds at large flow times are obtained only by applying the rescaled interior Schauder estimates described below. 

\noindent Use the same rescaling as in Section~\ref{step32:step4}: $V(\tau,y)=T u(s_0+T\tau,U,x_0+\sqrt T y)$ and $A(\tau,y)=a(s_0+T\tau,x_0+\sqrt T y)$. Then $\partial_\tau V=A\Delta_yV$ with bounded $V$ and uniform ellipticity. By the coefficient derivative and time derivative bounds, $\partial_y^\beta A$ are uniformly bounded in parabolic H\"older norms on the fixed cylinders for $s_0\ge2$. The interior Schauder estimates and difference quotient induction yield $|\partial_y^jV(0,0)|\le C_j$. For $1\le s_0\le2$, the cylinders stay in a compact positive-time strip, and Proposition~\ref{prop:global-phi} supplies uniform bounds. Thus
\begin{equation}\label{eq:stability-profile-derivative-decay}
 \sup_U\|\partial_x^ju(s,U)\|_\infty\le C_j(1+s)^{-1-j/2},\qquad s\ge1.
\end{equation}
\begin{remark}
The restriction $s_0\ge2$ in the large-time rescaling ensures that all original flow times in the backward cylinder satisfy $s\geq1$. The remaining interval $[1,2]$ is covered by the positive-time regularity estimates.
\end{remark}
The exact Dirichlet identity (Proposition~\ref{step6:prop:basic}, or its scalar fixed-$U$ proof) is
\[
 D_u(s,U)+2\int_0^s\!\int a(\Delta u)^2=D_u(0,U),
 \qquad D_u=\|\nabla u\|_2^2 .
\]

Unlike the $L^2$ energy, which can gain a term from the spatial variation of $a$, the Dirichlet energy is exactly nonincreasing. This permits us to turn a time-averaged gradient estimate into a pointwise-in-time estimate. In particular, $D_u(s,U)$ is nonincreasing in $s$. Integrating the $L^2$ differential inequality over $[s/2,s]$ and using $Y_u(s,U)\geq0$, we obtain \[ \lambda\int_{s/2}^s D_u(\tau,U)\,\dd\tau \leq Y_u(s/2,U)+\int_{s/2}^s b_u(\tau)Y_u(\tau,U)\,\dd\tau \leq Cs^{-1} \] for $s\geq2$, where we have used the decay estimates $Y_u(s,U)=O((1+s)^{-1})$ and $b_u(s)=O((1+s)^{-3})$. Since $D_u$ is nonincreasing, we have \[ \frac{s}{2}D_u(s,U) \leq\int_{s/2}^s D_u(\tau,U)\,\dd\tau \leq Cs^{-1}, \] and hence $D_u(s,U)\leq Cs^{-2}$ for $s\geq2$. On the initial interval $[0,2]$, the Dirichlet energy identity gives $D_u(s,U)\leq D_u(0,U)$. Combining these estimates yields \[ D_u(s,U)\leq C(1+s)^{-2},\qquad s\geq0, \] with $C$ independent of $U$.

If we integrate the equation against $\chi_R$, we get a mass drift $\int u\Delta(a\chi_R)$. The differentiated-cutoff terms vanish by the uniform $L^1$ estimate and the finite-slab coefficient bounds. After removing $R$ we arrive at
\begin{equation}\label{eq:stability-profile-mass-integrated}
 M_u(s,U)=M_u(0,U)+\int_0^s\!\int u(t,U,x)\Delta_0a(t,x)\,dx\,dt .
\end{equation}
By the uniform $L^1$ bound for $u$ and the coefficient estimate \eqref{eq:stability-integrable-coefficients}, we have \[ \left|\int_{\R^2}u(s,U,x)\Delta_0 a(s,x)\,\dd x\right| \leq \|u(s,U)\|_1\|\Delta_0 a(s)\|_\infty \leq C(1+s)^{-2}. \] Thus the mass derivative is absolutely integrable in time, uniformly in $U$, and the limiting mass $M_u^\infty(U)$ is well-defined. Moreover, \[ |M_u^\infty(U)-M_u(s,U)| \leq C\int_s^\infty(1+t)^{-2}\,\dd t =C(1+s)^{-1}. \] This proves the limiting mass assertion and the convergence rate stated in Theorem~\ref{thm:quantitative-stability}(i).

\Bpart{step32:step6}{Integral estimate for the spatial Hessian}

To compare the profile with a constant-coefficient heat evolution, we use the forcing $F_u=(a-a_\infty)\Delta_0u$. The pointwise Hessian bound alone does not control its spatial $L^1$ norm on the infinite plane. We therefore first establish a spatially integrated Hessian estimate, which, combined with $\|a-a_\infty\|_\infty=O(s^{-1})$, gives an integrable $L^1$ forcing at infinity.

Let $v$ be a classical solution of $\partial_t v=b\Delta_0 v$ on a neighborhood of the closed backward parabolic cylinder $\overline{Q_{4R}(t_0,x_0)}$, contained in positive time. We rescale this cylinder to $Q_4=(-16,0]\times B_4(0)$ by introducing \[ \theta=\frac{t-t_0}{R^2},\qquad y=\frac{x-x_0}{R}. \]
Setting
\[
 \widetilde v(\theta,y)
 =v(t_0+R^2\theta,x_0+Ry),\qquad
 \widetilde b(\theta,y)
 =b(t_0+R^2\theta,x_0+Ry),
\]
we obtain $\partial_\theta\widetilde v
=\widetilde b\Delta_y\widetilde v$.
We assume uniform ellipticity and a uniform H\"older norm and spatial gradient bound for the rescaled coefficient $\widetilde b$. Here $W^{2,1}_3(Q)$ denotes the parabolic Sobolev space of functions whose weak time derivative $\partial_t v$ and weak spatial derivatives $\partial_x^\beta v$, $|\beta|\leq2$, belong to $L^3(Q)$. Since $v$ is classical on a neighborhood of the closed cylinder, the corresponding derivatives of $\widetilde v$ are continuous and bounded there. As $Q_4$ has finite measure, it follows that $\widetilde v\in W^{2,1}_3(Q_4)$ (all indicated continuous derivatives are in $L^3$ on the finite cylinder). For the operator
$L=-\partial_\theta+\widetilde b\Delta_y$, the coefficient matrix
$\widetilde b I$ satisfies the eigenvalue and ellipticity-ratio bounds
of \cite[(7.48a)]{Lieberman1996}. The drift and zeroth-order coefficient
are both zero, so (7.48b) also holds. Both $\widetilde v$ and
$-\widetilde v$ satisfy $L(\pm\widetilde v)=0$. Applying
Lieberman's local maximum principle
\cite[Theorem~7.36, (7.49), p.~186]{Lieberman1996} with $p=1$,
outer radius $4$ and inner-radius ratio $1/2$, gives the supremum
bound on $Q_2$ in terms of the $L^1$ norm on $Q_4$.
All the cylinders are contained in a positive-time neighborhood,
and the constants depend only on the rescaled coefficient bounds
and fixed radii. Combining this with interior Schauder
\cite[Theorem~4.9]{Lieberman1996} gives
\[
 |\partial_y^2\widetilde v(0,0)|\le C\|\widetilde v\|_{L^\infty(Q_2)}
 \le C\|\widetilde v\|_{L^1(Q_4)}.
\]
If we return to the original space-time variables, a factor $R^{-2}$ from the second spatial derivatives and a factor $R^{-4}$ from the space-time Jacobian in dimension two are introduced. Combining these factors yields $R^{-6}$, and hence
\[
 |\partial_x^2v(t_0,x_0)|\le CR^{-6}\int_{t_0-16R^2}^{t_0}\!\int_{B_{4R}(x_0)}|v(t,x)|dx\,dt.
\]
For $s\ge2$, we take $R=\sqrt{s}/8$. The cylinder lies in $[3s/4,s]$. Section~\ref{step32:step4} supplies the uniform rescaled coefficient norms. Thus
\begin{equation}\label{eq:stability-profile-local-Hessian}
 |\partial_x^2u(s,U,x_0)|\le Cs^{-3}\int_{3s/4}^s\int_{B_{\sqrt s/2}(x_0)}|u(t,U,y)|dy\,dt .
\end{equation}
Integrating with respect to $x_0$ and applying Tonelli's theorem, we obtain the factor \[ |B_{\sqrt{s}/2}(y)|=\frac{\pi s}{4}, \] which is the area of the transverse ball of radius $\sqrt{s}/2$. The uniform $L^1$ bound and length of the time interval, $s/4$,  yield
$\sup_U\|\partial_x^2u(s,U)\|_1\le Cs^{-1}$. Together with \eqref{eq:stability-profile-derivative-decay}, this gives the interpolated bound $C_p s^{-2+1/p}$.

Set $F_u=(a-a_\infty)\Delta_0u$, so $\partial_s u-a_\infty\Delta_0u=F_u$. Since $|\Delta u|\le\sqrt2|\partial_x^2u|$, we obtain
\begin{equation}\label{eq:stability-profile-source-decay}
 \sup_U\|F_u(s,U)\|_1\le Cs^{-2},\qquad
 \sup_U\|F_u(s,U)\|_\infty\le Cs^{-3},\quad s\ge2.
\end{equation}
On the initial interval $[0,2]$, we use the pointwise bound $|a-a_\infty|\leq C|q|$ and the transverse energy estimate. Applying the Cauchy--Schwarz inequality first in space and then in time, we get
\[
 \int_0^2\!\|F_u(s,U)\|_1ds\le C\|q_0\|_2
 \left(\int_0^2\!\|\Delta u(s,U)\|_2^2ds\right)^{1/2}
 \le C\|q_0\|_2\|\nabla u_0(U)\|_2.
\]
The Dirichlet identity gives the last bound. Hence $\sup_U\int_0^\infty\|F_u\|_1ds<\infty$ and the tail from $S\ge2$ is bounded by $CS^{-1}$. No near-zero $L^1$ estimate for the Hessian is needed.

\Bpart{step32:step7}{Gaussian asymptotics for \texorpdfstring{$q$}{q}} 

\noindent Define $\mathcal N(z)=\log(\rho_\infty+z)-\log\rho_\infty-a_\infty z$. Then
$\partial_s q=a_\infty\Delta_0 q+\Delta_0\mathcal N(q)$. The uniform positive bounds for $\rho$ imply $|\mathcal N(z)|\le Cz^2$, $|\mathcal N'(z)|\le C|z|$ and $|\mathcal N''(z)|\le C$ for all $z\in[e^{2m}-\rho_\infty,e^{2M}-\rho_\infty]$. It follows that
\[
 \|\mathcal N(q(s))\|_1\le C(1+s)^{-1},\quad
 \|\mathcal N(q(s))\|_\infty\le C(1+s)^{-2},\quad
 \|\Delta \mathcal N(q(s))\|_\infty\le C(1+s)^{-3}\quad(s\ge1),
\]
where the final estimate follows from Section~\ref{step32:step4} and the chain rule.

\noindent For the constant-coefficient heat kernel $G_t$ (cf.~\cite[Sec.~2.3.1]{Evans2010} and \cite[Secs.~2, 4]{VazquezHeat2017}),
\[
 \|G_t\|_1=1,\quad \|G_t\|_\infty\le Ct^{-1},\quad
 \|\nabla G_t\|_\infty\le Ct^{-3/2},\quad
 \|\Delta G_t\|_\infty\le Ct^{-2},\quad \|\Delta G_t\|_1\le Ct^{-1}.
\]
For $f\in L^1$, $s\|G_s*f-(\int f)G_s\|_\infty\to0$ by dominated convergence applied to $s\|G_s(\cdot-y)-G_s\|_\infty\le C\min\{1,|y|/\sqrt{s}\}$. If $\int|y|^\nu|f(y)|dy<\infty$ for $0<\nu\le1$, the bound improves to $Cs^{-\nu/2}\int|y|^\nu|f|$ for the scaled error.

\noindent For fixed $s>0$, we differentiate $G_{s-t}*q(t)$ with respect to $t$ on the truncated time interval $[\delta,s-\varepsilon]$ and integrate the resulting identity over this interval. The spatial integration by parts is justified by the boundedness of the classical derivatives of $q$ and the Gaussian decay of the heat kernel and its derivatives. Alternatively, one may introduce spatial cutoffs and pass to the limit as the cutoff radius tends to infinity. The derivative equals $\Delta G_{s-t}*\mathcal N(q(t))$. The initial endpoint follows from the strong $L^1$ trace; the final endpoint from bounded uniform continuity at positive time and the transfer $\Delta G*\mathcal N(q)=G*\Delta \mathcal N(q)$. Thus
\[
 q(s)=G_s*q_0+R_q(s),\qquad R_q(s)=\int_0^s\Delta G_{s-t}*\mathcal N(q(t))dt .
\]
For $s\geq2$, we decompose the time integral into three parts corresponding to the intervals $[0,s/2]$, $[s/2,s-1]$ and $[s-1,s]$. The first interval exploits the long diffusion time and the $L^1$ norm of the nonlinear remainder; the middle interval uses its improved $L^\infty$ decay at large times; the last avoids the terminal singularity by transferring the Laplacian to the nonlinear remainder. Applying Young's inequality together with the preceding estimates for $\mathcal N(q)$ and the heat kernel, we obtain, respectively,
\[
 Cs^{-2}\int_0^{s/2}(1+t)^{-1}dt,\qquad
 Cs^{-2}\int_{s/2}^{s-1}(s-t)^{-1}dt,\qquad Cs^{-3}.
\]
For the last time interval, we transfer the Laplacian from the heat kernel to the nonlinear term $\mathcal N(q)$, using the convolution identity \[ \Delta_0 G_{s-t}*\mathcal N(q(t)) =G_{s-t}*\Delta_0 \mathcal N(q(t)). \]
 Hence $\|R_q(s)\|_\infty\le Cs^{-2}\log(2+s)$ and
\[
 s\|q(s)-M_qG_s\|_\infty\longrightarrow0.
\]
For $0<\nu\leq1$ with $\nu<\sigma-1$, the weighted Cauchy--Schwarz inequality ensures that the initial datum has a finite moment of order $\nu$, i.e., \[ \int_{\R^2}|x|^\nu|q_0(x)|\,\dd x<\infty. \] Combining the Gaussian approximation estimate for the linear heat evolution with the bound for the nonlinear remainder $R_q(s)$, we obtain $\|q(s)-M_qG_s\|_\infty\le C_\nu s^{-1-\nu/2}$. The logarithmic Taylor formula $\phi-c=\frac12\log(1+a_\infty q)$ gives $s\|\phi-c-\frac12a_\infty M_qG_s\|_\infty\to0$. No optimality of the logarithmic remainder is asserted.

\Bpart{step32:step8}{Gaussian asymptotics for \texorpdfstring{$u$}{u}}
\noindent The forcing $F_u$ is time integrable in $L^1$, uniformly in $U$ (Section~\ref{step32:step6}). On each finite $[0,A]$, its spatial tails also tend to zero uniformly in $U$, since
\[
 \int_0^A\!\int_{|x|>R}|F_u|\le
 C\left(\int_0^A\!\int_{|x|>R}|q|^2\right)^{1/2}
 \left(\int_0^A\|\Delta u\|_2^2dt\right)^{1/2}\to0
\]
uniformly in $U$ by dominated convergence for the first factor and the Dirichlet identity for the second. The profile belongs to the weighted finite-slab solution class from Proposition~\ref{step6:prop:higher}. Consequently, $u(s,U,\cdot)$ converges strongly to $u_0(U,\cdot)$ in $L^1(\R^2)$ as $s\downarrow0$, uniformly in $U$ by \eqref{eq:weighted-L1-estimate}. Differentiating $G_{s-t}*u(t)$ on a truncated interval as before, and passing to endpoints using these traces, the integrable forcing near the initial time and bounded forcing near the final positive time, yields
\[
 u(s,U)=G_s*u_0(U)+I(s,U),\qquad
 I(s,U)=\int_0^s G_{s-t}*F_u(t,U)dt .
\]
Integrating the Duhamel representation over $\R^2$, using $\int_{\R^2}G_s(x)\,\dd x=1$ and Fubini's theorem, and passing to the limit $s\to\infty$, we obtain \[ m_F(U):=\int_0^\infty\int_{\R^2}F_u(t,U,y)\,\dd y\,\dd t =M_u^\infty(U)-M_u(0,U). \] The same identity follows from \eqref{eq:stability-profile-mass-integrated} by spatial integration by parts.
Thus the limiting Gaussian mass consists of two contributions: the initial profile mass and the accumulated effect of the variable diffusion coefficient. Unlike the transverse equation for $q$, the profile equation is not in divergence form, so its spatial mass need not be conserved. Therefore the history of the variable diffusion coefficient is retained in the amplitude of the leading Gaussian, despite convergence of the coefficient itself to $a_\infty$.
 Weighted initial moments uniformly in $U$ give the uniform linear Gaussian approximation for $G_s*u_0(U)$.

\noindent To establish the Gaussian asymptotics of the inhomogeneous contribution $I(s,U)$, when $0\le t\le s/2$ the kernel difference satisfies
\[
 s\|G_{s-t}(\cdot-y)-G_s\|_\infty\le C\min\{1,|y|/\sqrt{s}+t/s\}.
\]
This follows from the spatial gradient and time derivative bounds of $G$. On each fixed compact region $[0,A]\times B_R$, the kernel difference factor converges uniformly to zero as $s\to\infty$. The contribution from its complement is controlled by the uniform spatial tightness of $F_u$ on $[0,A]$ and the temporal tail estimate $\sup_U\int_A^\infty\|F_u\|_1\le C/A$ (for $A\ge2$). First let $s\to\infty$, then $R,A\to\infty$. Together with the missing mass for $t>s/2$, this proves $s\sup_U\|I_1(s,U)-m_F(U)G_s\|_\infty\to0$, where $I_1$ is the integral up to $s/2$. On the remaining time intervals $[s/2,s-1]$ and $[s-1,s]$, we apply Young's convolution inequality together with the decay estimates for $F_u$ established in \eqref{eq:stability-profile-source-decay}. The first contribution is bounded by $Cs^{-2}\int_1^{s/2}r^{-1}dr$, the second by $Cs^{-3}$. Thus
\[
 s\sup_U\|u(s,U)-M_u^\infty(U)G_s\|_\infty\to0 .
\]
These forced heat-kernel arguments are consistent with the moment-based asymptotic methods of \cite{IshigeKawakami2012}. The Gaussian asymptotics are established directly from the heat-kernel representation and the estimates for the forcing term, without invoking a general nonlinear convergence theorem.

\Bpart{step32:step9}{Polynomial moments and weighted Gaussian convergence}
\noindent Let $w_p=\langle x\rangle^p$, $M_p^q=\int w_p|q|$, $M_p^u=\int w_p|u|$. Applying the weighted Cauchy--Schwarz inequality to the initial data, we obtain \[ M_p^q(0)+\sup_U M_p^u(0,U)<\infty, \qquad 0\leq p<\sigma-1. \] Indeed, by the Cauchy--Schwarz inequality,
\[
 \int\langle x\rangle^p |q_0(x)|\,\dd x
 \leq \|\langle x\rangle^\sigma q_0\|_2
       \left(\int_{\R^2}\langle x\rangle^{2(p-\sigma)}\,\dd x\right)^{1/2}.
\]
In dimension two the last integral is finite precisely when $p<\sigma-1$; the same estimate for $u_0(U)$ is uniform in $U$. This explains the strict range of admissible moment orders. For $p>0$, direct differentiation of the weight $w_p(x)=\langle x\rangle^p$ yields \[ |\nabla_0 w_p|\leq p w_p \] and \[ 0\leq\Delta_0 w_p =p\langle x\rangle^{p-4}(2+p|x|^2) \leq C_p w_{p-2}. \] For $0<p\le2$ and $f=q$ or $f=u$, we split the integral of $w_{p-2}|f|$ at radius $\sqrt{1+s}$. Inside, we use $\|f\|_\infty\le C(1+s)^{-1}$ and $\int_{B_{\sqrt{1+s}}}w_{p-2}\le C_p(1+s)^{p/2}$; outside we use the $L^1$ bound and $w_{p-2}\le(1+s)^{p/2-1}$. Therefore
\[
 \int w_{p-2}|f(s)|\le C_p(1+s)^{p/2-1}.
\]
To avoid presupposing moments, we choose a smooth
nonnegative, nondecreasing concave function
$\Theta$ equal to the identity on $[0,1]$ and
constant on $[3,\infty)$, and set $w_{p,N}=N\Theta(w_p/N)\uparrow w_p$. By concavity we get $|\nabla w_{p,N}|\le pw_{p,N}$ (using
$z\Theta'(z)\le\Theta(z)$) and
\[
 \Delta w_{p,N}=\Theta'(w_p/N)\Delta w_p+
 N^{-1}\Theta''(w_p/N)|\nabla w_p|^2
 \le C_pw_{p-2}.
\]
Only this upper bound is needed, since the Laplacian of the test
weight is multiplied by a nonnegative integrand in the Kato
and profile inequalities. We first use the compactly supported weight $w_{p,N}\chi_R$ as a spatial test function. For fixed $N$, we pass to the limit $R\to\infty$, using the uniform $L^1$ bounds and the boundedness of $w_{p,N}$ and its derivatives. Applying Kato's inequality together with \eqref{eq:q-logarithmic-flux} to $q$, and the distributional inequality $\partial_s|u|\leq a\Delta_0|u|$ to the profile $u$, we obtain, respectively,
\begin{align*}
 M_{p,N}^q(s)&\le M_p^q(0)+C_p\int_0^s\int w_{p-2}|q|\,dx\,dt,\\
 M_{p,N}^u(s,U)&\le M_p^u(0,U)+C_p\int_0^s\int w_{p-2}|u|\,dx\,dt
     +\int_0^s b_p(t) M_{p,N}^u(t,U)dt ,
\end{align*}
where $b_p=2p\|\nabla a\|_\infty+\|\Delta a\|_\infty$ is integrable since $\|\nabla a\|_\infty=O((1+s)^{-3/2})$ and $\|\Delta a\|_\infty=O((1+s)^{-2})$ at large times, with both bounded on the initial slab, by Section~\ref{step32:step4}. For $0<p\leq2$ with $p<\sigma-1$, the splitting
estimate, integration and Gr\"onwall's inequality
give bounds $C_p(1+s)^{p/2}$ independent of $N$.
Passing to the limit $N\to\infty$ by monotone
convergence gives the desired moment estimates.
For $2<p<\sigma-1$, we proceed inductively in
increments of two, using the previously established
moment estimate of order $p-2$. Therefore
\begin{equation}\label{eq:stability-polynomial-moments}
 M_p^q(s)+\sup_U M_p^u(s,U)\le C_p(1+s)^{p/2},\qquad 0\le p<\sigma-1.
\end{equation}

The Hessian estimate \eqref{eq:stability-profile-local-Hessian}, multiplied by $w_p(x_0)$, uses $w_p(x_0)\le C_p(w_p(y)+s^{p/2})$ on the ball of integration. Tonelli's theorem and \eqref{eq:stability-polynomial-moments} give
\[
 \sup_U\int w_p|\partial_x^2u|\le C_ps^{p/2-1},\qquad
 \sup_U\|F_u(s,U)\|_{L^1_p}\le C_ps^{p/2-2}\quad(s\ge2).
\]
For $0<\nu<\min\{2,\sigma-1\}$, the latter is time integrable at infinity. On the initial interval $[0,2]$, for fixed $N$ we first test the
equation for $q$ with $w_{2\nu,N}q\chi_R^2$.
The weight and its gradient are bounded for fixed $N$, and the
energy identity gives $q\in C([0,2];L^2)$ and
$\nabla_0q\in L^2(0,2;L^2)$. The terms containing
$\nabla\chi_R$ tend to zero in the time-integrated identity by
Cauchy--Schwarz, using $|\nabla\chi_R|\le C/R$.
Dominated convergence applies to the remaining terms, so we
may let $R\to\infty$. Using
$|\nabla w_{2\nu,N}|\le C_\nu w_{2\nu,N}$, uniform ellipticity and
Young's inequality to absorb the gradient term, we obtain \[ \frac{\dd}{\dd s} \int_{\R^2}w_{2\nu,N}q^2\,\dd x \leq C\int_{\R^2}w_{2\nu,N}q^2\,\dd x, \] with $C$ independent of $N$. Applying Gr\"onwall's inequality and subsequently passing to the limit $N\to\infty$ by monotone convergence yields \[ \sup_{0\leq s\leq2}\|w_\nu q(s)\|_2<\infty. \] Since $|F_u|\leq C|q||\Delta_0u|$, the Cauchy--Schwarz inequality in space and time, together with the Dirichlet energy identity, gives \[ \sup_U\int_0^2\|F_u(s,U)\|_{L^1_\nu}\,\dd s \leq C\sup_{0\leq s\leq2}\|w_\nu q(s)\|_2 \sup_U\|\nabla_0u_0(U)\|_2 <\infty. \] Thus the forcing is globally tight with a polynomial tail, without exchanging the supremum in $U$ and time integration.

\noindent Let $0\le p<p'<\sigma-1$. In self-similar variables, since $w_{p'}(x/\sqrt s)\le C_{p'}(1+s^{-p'/2}w_{p'}(x))$ for $s\ge1$, the moment bound gives
\[
 \sup_{s\ge1}(\|\mathcal Q(s)\|_{L^1_{p'}}+\sup_U\|\mathcal U(s,U)\|_{L^1_{p'}})<\infty.
\]
Consequently the $L^1_p$ tails beyond $R\ge1$ are at most $CR^{-(p'-p)}$, uniformly in time and $U$. On $B_R$ the Gaussian convergence of Sections~\ref{step32:step7}--\ref{step32:step8} gives weighted convergence by the uniform error bound. On the complement of $B_R$, we use the uniform weighted tail bounds for the rescaled solutions together with the rapid decay of the Gaussian profiles. Letting first $s\to\infty$ for fixed $R$ and subsequently $R\to\infty$, we obtain
\[
 \|\mathcal Q(s)-M_q\Gamma\|_{L^1_p}
 +\sup_U\|\mathcal U(s,U)-M_u^\infty(U)\Gamma\|_{L^1_p}\longrightarrow0.
\]
For broader moment methods see \cite{DuoandikoetxeaZuazua1992} and \cite[Secs.~4--5]{VazquezHeat2017}. The higher moment $p'$ is available precisely for the asserted strict range of $p$.

\Bpart{step32:step10}{Weighted spatial gradient decay}

\noindent The unweighted gradient decay established above is sufficient for curvature convergence on bounded transverse regions. However, the gradient of the quadratic plane-wave background grows linearly in $|x|$. To control the corresponding Christoffel correction uniformly on the entire transverse plane, we therefore require a spatially weighted gradient estimate.

The natural energy-class regularity of $q$ for the linear divergence-form equation with prescribed coefficient $a$ was established in Section~\ref{step32:step3}.
Fix $0<\varepsilon<s$.
By Proposition~\ref{prop:global-phi}, $a$ is smooth on
$[\varepsilon,s]$. The divergence-form Gaussian kernel bound
\cite[Theorem~7]{Aronson1968}, applied on this slab after rescaling
to unit time, gives
\[
 |q(s,x)|\le \frac{C}{s-\varepsilon}
 \int e^{-|x-y|^2/(C(s-\varepsilon))}|q(\varepsilon,y)|\,dy.
\]
Uniqueness in the energy class identifies $q$ with the solution represented by the fundamental solution. Since the fundamental solution is nonnegative, the representation also yields a pointwise upper bound for $|q|$ when the initial datum changes sign. The constant $C$ is independent of $\varepsilon$ by
uniform ellipticity and parabolic scaling. Section~\ref{step32:step2}
gives $q(\varepsilon)\to q_0$ strongly in $L^1(\R^2)$. For
$\varepsilon<s/2$ the Gaussian upper bounds with their prefactors
are uniformly bounded by $2C/s$. Strong $L^1$ convergence and
dominated convergence against $|q_0|$ therefore yield
\[
 |q(s,x)|\le Cs^{-1}\int e^{-|x-y|^2/(Cs)}|q_0(y)|\,dy.
\]

This estimate transfers the spatial localization of the initial datum to the evolving solution. The Gaussian factor controls the contribution from points far from $x$, while the polynomial weight of $q_0$ controls the contribution from large initial spatial positions.

Put $\omega_\sigma(s,x)=(1+|x|/\sqrt{s})^\sigma$. For $|x|\le\sqrt{s}$ we use the initial $L^1$ norm, otherwise we split $|y|\le|x|/2$ and its complement. The first contribution to the integral is bounded by $Ce^{-|x|^2/(4Cs)}$. The second is bounded by weighted Cauchy--Schwarz inequality by
\[
\begin{aligned}
 C\|\langle y\rangle^\sigma q_0\|_2 |x|^{-\sigma}\sqrt{s}
 &=C\|\langle y\rangle^\sigma q_0\|_2
 s^{(1-\sigma)/2}(|x|/\sqrt{s})^{-\sigma}\\
 &\le C\omega_\sigma(s,x)^{-1}\quad(s\ge1),
\end{aligned}
\]
using $s^{(1-\sigma)/2}\le1$ for $\sigma>1$ and
$1+|x|/\sqrt{s}\le2|x|/\sqrt{s}$ when $|x|>\sqrt{s}$. Thus $|q(s,x)|\le Cs^{-1}\omega_\sigma(s,x)^{-1}$. Note that no initial $L^1$ moment of order $\sigma$ is required.

For $s_0\ge2$ by the backward rescaling in Section~\ref{step32:step4} we have $s\in[s_0/2,s_0]$ and $|x-x_0|\le3\sqrt{s_0/2}$. Hence $\omega_\sigma(s,x)^{-1}\le C\omega_\sigma(s_0,x_0)^{-1}$. Consequently, the local supremum of the rescaled solution $Q$ satisfies the same weighted decay bound. The linear local gradient estimate obtained by the logarithmic transformation in Section~\ref{step32:step4} retains its dependence on that supremum, with uniform coefficient H\"older norm. A bound independent of the local supremum would lose the spatial localization supplied by the kernel. Its linear dependence on that supremum is what preserves the polynomial decay in the gradient estimate. Scaling back gives
\begin{equation}\label{eq:stability-weighted-q-gradient-diffusive}
 |\nabla_0q(s,x)|\le Cs^{-3/2}\omega_\sigma(s,x)^{-1},\qquad s\ge2.
\end{equation}
Since $\langle x\rangle\le\sqrt s(1+|x|/\sqrt s)$ this proves the required weighted gradient bound. The same argument for $1\le s\le2$ uses the uniform factor $s^{(1-\sigma)/2}$ on the corresponding physical interval $[1/2,2]$. Transferring by $\nabla\phi=\frac12a\nabla q$ yields
\begin{equation}\label{eq:stability-weighted-phi-gradient}
 \sup_x\langle x\rangle|\nabla_0\phi(s,x)|\le C(1+s)^{-1},\qquad s\ge1.
\end{equation}

For completeness, the weighted gradient is bounded also on the
initial interval $[0,1]$. Indeed, the weighted initial Sobolev
hypothesis and Sobolev embedding give
$|\partial_i\phi_0(x)|\leq C\langle x\rangle^{-\sigma}$.
For $v_i=\partial_i\phi$, differentiation gives
\[
 (\partial_s-a\Delta_0)v_i=bv_i,\qquad b=-2a\Delta_0\phi.
\]
The coefficient $b$ is bounded on $[0,1]$. Set
$F(x)=\langle x\rangle^{-\sigma}$. Its second derivatives
satisfy $|\Delta_0 F|\leq C_\sigma F$. Choose
$L>\|b\|_\infty+\Lambda C_\sigma$.
Then $Ce^{Ls}F$ is a supersolution of
$\partial_s-a\Delta_0-b$, dominating both signs of the initial
$v_i$ for sufficiently large $C$. The bounded-solution
whole-space comparison principle, applied to both signs
(and justified by the same quadratic barrier as in
Proposition~\ref{prop:global-phi}), implies
$|v_i(s,x)|\leq Ce^{Ls}F(x)$.
The argument applies up to $s=0$ by the closed-slab
continuity of $v_i$. Since $\sigma>1$, this supplies the
finite weighted gradient bound on the initial slab without
assuming weighted regularity at positive times.
Thus the constants in the ensuing curvature estimates can,
if desired, be chosen to cover all $s\geq0$.

\Bpart{step32:step11}{Curvature convergence to the fixed plane wave}
We now use the preceding decay estimates for $q$ and $u$, together with their spatial derivatives, to establish quantitative convergence of the evolving Brinkmann metric and its curvature to the stationary plane-wave background.
\Bparagraph{b:paragraph:11.1}{Metric convergence.}
Define the limiting metric
\begin{equation}\label{eq:stability-curvature-limit-metric}
    g_\infty=e^{2c}\delta_{ij}\,\dd x^i\dd x^j-2\,\dd U\dd V
              +H_{\mathrm{pw}}\,\dd U^2.
\end{equation}
Since $q=e^{2\phi}-e^{2c}$ and $H=H_{\mathrm{pw}}+u$, we have \(g(s)-g_\infty=q\delta_{ij}\,\dd x^i\dd x^j+u\,\dd U^2.\)
The decay and spatial derivative estimates of Sections~\ref{step32:step3}--\ref{step32:step5} therefore give,
for $s\geq1$ and $j=0,1,2$,
\begin{equation}\label{eq:stability-curvature-metric-decay}
\sup_{U,V,x}
\left|\partial_x^j(g(s)-g_\infty)\right|_{\mathrm E}
\leq C_j(1+s)^{-1-j/2}.
\end{equation}
Here $|\cdot|_{\mathrm E}$ denotes the Euclidean norm of the tensor component array, including its spatial derivative indices, in the fixed Brinkmann coordinates $(U,V,x^1,x^2)$. Although $H_{\mathrm{pw}}$ may be unbounded, it cancels in the metric difference $g(s)-g_\infty$. The estimate controls transverse spatial derivatives only; no convergence of derivatives with respect to $U$ is asserted here.

\Bparagraph{b:paragraph:11.2}{Transverse curvature decay.}
We retain the curvature and index conventions of Theorem~\ref{thm:global-brinkmann}. The independent curvature families are
$R_{ijkl}(g)$ and $R_{UiUj}(g)$; all components containing a $V$-index
and all components of the form $R_{Uijk}$ vanish.

For the transverse components, the identities
\[
    R_{ijkl}(g)=K_h(h_{ik}h_{jl}-h_{il}h_{jk}),
    \qquad K_h=-e^{-2\phi}\Delta_0\phi
\]
yield, using uniform boundedness of $e^{\pm2\phi}$ from Theorem~\ref{thm:global-brinkmann}
and the second derivative estimate for $\phi$ from Sections~\ref{step32:step1} and~\ref{step32:step4},
\begin{equation}\label{eq:stability-curvature-transverse-decay}
    \norm{K_h(s)}_\infty+\max_{i,j,k,l}\sup_x|R_{ijkl}(g(s))|
    \leq C(1+s)^{-2}.
\end{equation}
Thus the transverse curvature converges to zero uniformly on $\R_x^2$.

\Bparagraph{b:paragraph:11.3}{Curvature of the limiting plane wave.}
Since the transverse metric of $g_\infty$ is constant, its transverse
connection and curvature vanish. Applying the previously established
wave curvature identity $R_{UiUj}(g)=-\frac{1}{2}(\nabla_h^2 H)_{ij}$ to
$g_\infty$ gives
\begin{equation}\label{eq:stability-curvature-fixed-wave}
    R^{\mathrm{pw}}_{UiUj}:=R_{UiUj}(g_\infty)
       =-\tfrac12\partial_{ij}H_{\mathrm{pw}},\qquad
    (R^{\mathrm{pw}}_{UiUj})_{ij}=-\begin{pmatrix}A&B\\ B&-A\end{pmatrix}.
\end{equation}
Here $A=A(U)$ and $B=B(U)$ are the coefficients of the fixed harmonic
quadratic profile introduced earlier. The Ricci identities from
Theorem~\ref{thm:global-brinkmann} show that $\operatorname{Ric}(g_\infty)=0$, since
$\phi=c$ and $\Delta_0 H_{\mathrm{pw}}=0$. Nevertheless, the matrix
in \eqref{eq:stability-curvature-fixed-wave} is nonzero wherever
$(A(U),B(U))\neq(0,0)$. Hence the limiting metric is a Ricci-flat plane
wave, generally not flat (for the standard quadratic plane-wave profile, cf.~\cite[Sec.~1]{CandelaFloresSanchez2003} and \cite[Secs.~2--3]{RocheAazamiCederbaum2023}). In particular, it is stationary under the
Ricci flow.

\Bparagraph{b:paragraph:11.4}{Quantitative convergence of the wave curvature.}
Applying the covariant Hessian formula established
in Proposition~\ref{prop:reduction} to
$H=H_{\mathrm{pw}}+u$ yields the exact curvature
difference
\begin{equation}\label{eq:stability-curvature-wave-difference}
    \begin{aligned}
        R_{UiUj}(g(s))-R^{\mathrm{pw}}_{UiUj}
        ={}&-\tfrac12\partial_{ij}u
            +\tfrac12\Gamma^k_{ij}(h)\partial_k H_{\mathrm{pw}}\\
           &+\tfrac12\Gamma^k_{ij}(h)\partial_k u.
    \end{aligned}
\end{equation}
Using the conformal connection formula from Theorem~\ref{thm:global-brinkmann}, in particular
$|\Gamma^k_{ij}(h)|\leq C|\nabla_0\phi|$, we obtain
\begin{equation}\label{eq:stability-curvature-wave-pointwise}
    \begin{aligned}
        |R_{UiUj}(g(s))-R^{\mathrm{pw}}_{UiUj}|
        \leq C\big(&|\partial_x^2u|+|\nabla_0\phi|\,|\nabla_0 H_{\mathrm{pw}}|\\
                  &+|\nabla_0\phi|\,|\nabla_0u|\big).
    \end{aligned}
\end{equation}
Fix a compact interval $J\Subset\R_U$ and $R>0$. By the quadratic
form of $H_{\mathrm{pw}}$ and smoothness of its coefficients,
\[
    |\nabla_0 H_{\mathrm{pw}}(U,x)|\leq C_J|x|,
    \qquad C_J=2\sup_{U\in J}\sqrt{A(U)^2+B(U)^2}<\infty.
\]
On $J\times\overline B_R$, where $\overline B_R=\{x:|x|\leq R\}$,
the gradient of the background is therefore bounded by $C_J R$.
The spatial derivative bounds from Sections~\ref{step32:step4} and~\ref{step32:step5} now yield
\begin{align*}
    \sup_{U,x}|\partial_x^2u|&\leq C(1+s)^{-2},\\
    \sup_{U\in J,\,|x|\leq R}|\nabla_0\phi|\,|\nabla_0H_{\mathrm{pw}}|
        &\leq C_J'R(1+s)^{-3/2},\\
    \sup_{U,x}|\nabla_0\phi|\,|\nabla_0u|&\leq C(1+s)^{-3}.
\end{align*}
Consequently, by \eqref{eq:stability-curvature-wave-pointwise},
\begin{equation}\label{eq:stability-curvature-wave-local-decay}
    \sup_{U\in J,\,|x|\leq R}
    \left|R_{UiUj}(g(s))+\tfrac12\partial_{ij}H_{\mathrm{pw}}\right|
    \leq C_{J,R}(1+s)^{-3/2}.
\end{equation}
Combining this estimate with \eqref{eq:stability-curvature-transverse-decay}
and the vanishing of the remaining independent curvature components gives
\begin{equation}\label{eq:stability-curvature-full-local-decay}
    \sup_{J\times\R_V\times\overline B_R}
    |\operatorname{Riem}(g(s))-\operatorname{Riem}(g_\infty)|_{\mathrm{E}}
    \leq C_{J,R}(1+s)^{-3/2}.
\end{equation}
Here $\operatorname{Riem}$ denotes the fully covariant curvature tensor.
The constants are independent of $s$ for fixed $J,R$, and no restriction
on $V$ is needed because the curvature is independent of $V$.

\Bparagraph{b:paragraph:11.5}{Global Ricci and scalar curvature decay.}
The Ricci and scalar curvature formulas of Theorem~\ref{thm:global-brinkmann}, specialized to
$H=H_{\mathrm{pw}}+u$, are
\[
    \operatorname{Ric}_{ij}=-(\Delta_0\phi)\delta_{ij},\qquad
    \operatorname{Ric}_{UU}=-\tfrac12 a\Delta_0u,\qquad
    \operatorname{Scal}_g=-2a\Delta_0\phi,
\]
with all remaining Ricci components zero. The fixed background does
not enter these formulas because it is harmonic. By uniform boundedness
of $a$ and the second derivative estimates of Sections~\ref{step32:step4} and~\ref{step32:step5},
\begin{equation}\label{eq:stability-curvature-ricci-decay}
    \sup_{U,V,x}|\operatorname{Ric}(g(s))|_{\mathrm{E}}
    +\sup_{U,V,x}|\operatorname{Scal}_{g(s)}|
    \leq C(1+s)^{-2}.
\end{equation}
Unlike the full wave curvature estimate, this estimate is global in
both $U$ and $x$ and does not require boundedness of $A$ and $B$.

\Bparagraph{b:paragraph:11.6}{Curvature convergence uniformly on the transverse plane.}
The term involving the fixed quadratic profile in
\eqref{eq:stability-curvature-wave-pointwise} is controlled on the entire
transverse plane by the weighted gradient estimate
\eqref{eq:stability-weighted-phi-gradient} of Section~\ref{step32:step10}. In fact,
$|x|\leq\langle x\rangle$ and $|\nabla_0H_{\mathrm{pw}}|\leq C_J|x|$ give
\begin{align*}
    \sup_{U\in J,\,x\in\R^2}
    |\nabla_0\phi|\,|\nabla_0H_{\mathrm{pw}}|
    &\leq C_J\sup_x\langle x\rangle|\nabla_0\phi(s,x)|\\
    &\leq C_J'(1+s)^{-1}.
\end{align*}
The first and third terms of \eqref{eq:stability-curvature-wave-pointwise}
are already uniformly controlled by Sections~\ref{step32:step4} and~\ref{step32:step5}. Hence, for $s\geq1$,
\begin{align*}
    \sup_{U\in J,\,x\in\R^2}|R_{UiUj}(g(s))-R^{\mathrm{pw}}_{UiUj}|
    &\leq C(1+s)^{-2}+C_J'(1+s)^{-1}+C(1+s)^{-3}\\
    &\leq C_J''(1+s)^{-1}.
\end{align*}
Combining this estimate with \eqref{eq:stability-curvature-transverse-decay}
and the vanishing of the remaining independent curvature components yields
\begin{equation}\label{eq:stability-curvature-full-global-transverse-decay}
    \sup_{J\times\R_V\times\R_x^2}
    |\operatorname{Riem}(g(s))-\operatorname{Riem}(g_\infty)|_{\mathrm E}
    \leq C_J(1+s)^{-1},\qquad s\geq1.
\end{equation}
No additional weighted gradient assumption is imposed. If $A,B$ are
bounded on all of $\R_U$, the same estimate holds uniformly in $U$ as well.
The faster local rate in \eqref{eq:stability-curvature-full-local-decay}
is retained on each fixed bounded transverse region.

Alternatively, without using the weighted gradient estimate
\eqref{eq:stability-weighted-phi-gradient}, the pointwise argument gives
convergence on expanding regions $|x|\leq R(s)$ whenever
$R(s)=o((1+s)^{3/2})$, because
\[
    \sup_{U\in J,\,|x|\leq R(s)}|R_{UiUj}(g(s))-R^{\mathrm{pw}}_{UiUj}|
    \leq C(1+s)^{-2}+C_J'R(s)(1+s)^{-3/2}+C(1+s)^{-3}.
\]
In particular, on the diffusive scale $R(s)=O(\sqrt{1+s})$, the
coordinate wave curvature difference is $O((1+s)^{-1})$.

\begin{remark}
All curvature identities hold pointwise for the classical solution of Theorem~\ref{thm:global-brinkmann}. The local curvature convergence follows from the decay and regularity estimates of Sections~\ref{step32:step3}--\ref{step32:step5}, while the global convergence at rate $O((1+s)^{-1})$ additionally uses the weighted gradient estimate of Section~\ref{step32:step10}. Neither argument requires Gaussian convergence. This establishes the geometric convergence of Theorem~\ref{thm:quantitative-stability}, which is refined in Section~\ref{step32:step12} by identifying the leading curvature profiles.
\end{remark}

\Bpart{step32:step12}{Quantitative Gaussian asymptotics of curvature}

The preceding estimates determine the rates at which the curvature components approach those of the limiting plane wave. We now refine these estimates by identifying their leading spatial profiles on the diffusive scale. In this way, the Gaussian asymptotics of the scalar variables are translated into explicit curvature asymptotics.

\Bparagraph{b:paragraph:12.1}{Differentiated Gaussian convergence.}
Retain the self-similar profiles
\[
 \mathcal Q(s,\xi)=s q(s,\sqrt{s}\xi),\qquad
 \mathcal U(s,U,\xi)=s u(s,U,\sqrt{s}\xi),
 \qquad \Gamma=G_1.
\]
By Sections~\ref{step32:step7} and~\ref{step32:step8}, the errors
\[
 E_q=\mathcal Q-M_q\Gamma,\qquad
 E_u=\mathcal U-M_u^\infty(U)\Gamma
\]
converge to zero uniformly, with the latter convergence uniform in $U$.
The derivative bounds needed to differentiate these limits have already been established in paragraphs~\ref{b:paragraph:4.9}--\ref{b:paragraph:4.10} and~\ref{b:paragraph:5.6}. In particular, by
\eqref{eq:stability-q-derivative-decay} and
\eqref{eq:stability-profile-derivative-decay}, for $m=1,2,3$ and $s\geq1$,
\[
 \|\partial_x^m q(s)\|_\infty+\sup_U\|\partial_x^m u(s,U)\|_\infty
 \leq C_m(1+s)^{-1-m/2}.
\]

The scaling identity $\partial_\xi^m\mathcal Q(s,\xi)=s^{1+m/2}\partial_x^m q(s,\sqrt s\xi)$, and its analogue for $\mathcal U$, therefore give
\[
 \|\partial_\xi^3\mathcal Q(s)\|_\infty+
 \sup_U\|\partial_\xi^3\mathcal U(s,U)\|_\infty\leq C,
 \qquad s\geq2.
\]
The separate rescaled space-time coefficient estimates required for the weighted local smoothing argument will be established in paragraph~\ref{b:paragraph:12.5}.

The limiting masses are bounded, so the third derivatives of both
errors are uniformly bounded as well. For $j=1,2$, the standard
interpolation inequality on $\mathbb R^2$ reads
\[
 \|\partial_x^j f\|_\infty\leq C\|f\|_\infty^{1-j/3}
 \|\partial_x^3 f\|_\infty^{j/3}.
\]

Indeed, write $M=\|f\|_\infty$ and $N=\|\partial_x^3f\|_\infty$.
Taylor's formula along any unit direction $e$ gives
\[
 f(x\pm he)=f(x)\pm h\partial_e f(x)+\tfrac12h^2\partial_e^2f(x)+R_\pm,
 \qquad |R_\pm|\leq Ch^3N.
\]
Subtracting the two identities and then adding them yields,
respectively,
\begin{align*}
 \|\partial_ef\|_\infty&\leq M/h+Ch^2N,\\
 \|\partial_e^2f\|_\infty&\leq 4M/h^2+ChN.
\end{align*}
If $M,N>0$, choose $h=(M/N)^{1/3}$ to obtain the displayed
interpolation inequality for $j=1,2$. The mixed second derivatives
are controlled by polarization. If $M=0$, then $f=0$; if $N=0$,
letting $h\to\infty$ gives the same conclusion for the derivatives.
Thus the claimed interpolation estimate is valid on the entire
transverse plane. Since the errors converge uniformly and their
third derivatives remain uniformly bounded, their first and second
spatial derivatives converge uniformly to zero as well.

Applying it to the errors proves, for $j=0,1,2$,
\begin{align}
 \|\partial_\xi^j E_q(s)\|_\infty&\longrightarrow0,\label{eq:step12-q-derivative-limit}\\
 \sup_U\|\partial_\xi^j E_u(s,U)\|_\infty&\longrightarrow0.\label{eq:step12-u-derivative-limit}
\end{align}
Here $\partial_\xi^j\mathcal Q=s^{1+j/2}\partial_x^j q(s,\sqrt s\xi)$,
and analogously for $\mathcal U$.

\Bparagraph{b:paragraph:12.2}{Gaussian and scalar curvature profiles.}
In the following formulas all unscaled coefficients on the right-hand
side are evaluated at $(s,\sqrt s\xi)$, and profile quantities also at $U$.
The identity for Gaussian curvature gives
\[
 s^2 K_h=-\frac{a^2}{2}\Delta_\xi\mathcal Q
 +\frac{a^3}{2s}|\nabla_\xi\mathcal Q|^2.
\]
Since $a\to a_\infty$ uniformly and the rescaled gradients are uniformly
bounded, the second term tends uniformly to zero. Thus
\begin{equation}\label{eq:step12-K-limit}
 s^2 K_h(s,\sqrt s\xi)\longrightarrow
 -\frac{a_\infty^2 M_q}{2}\Delta_\xi\Gamma(\xi)
\end{equation}
uniformly on $\mathbb R^2$. As $\operatorname{Scal}_g=2K_h$, the scalar
curvature has twice this limiting profile. Explicitly,
\[
 -\frac{a_\infty^2 M_q}{2}\Delta_\xi\Gamma
 =M_q\left(\frac{a_\infty}{2}-\frac{|\xi|^2}{8}\right)\Gamma:=K_*(\xi).
\]

If $M_q=0$, then $\|K_h(s)\|_\infty=o(s^{-2})$.

\Bparagraph{b:paragraph:12.3}{Ricci and transverse Riemann curvature profiles.}
Using the identities of Theorem~\ref{thm:global-brinkmann} and Section~\ref{step32:step11},
$\operatorname{Ric}_{ij}=\rho K_h\delta_{ij}$ and
$\operatorname{Ric}_{UU}=-a\Delta_0u/2$, we obtain
\begin{align*}
 s^2\operatorname{Ric}_{ij}(s,\sqrt s\xi)&\longrightarrow
 -\frac{a_\infty M_q}{2}\Delta_\xi\Gamma\,\delta_{ij},\\
 s^2\operatorname{Ric}_{UU}(s,U,\sqrt s\xi)&\longrightarrow
 -\frac{a_\infty M_u^\infty(U)}{2}\Delta_\xi\Gamma.
\end{align*}
All remaining Ricci components vanish. Moreover, with the curvature
convention of Section~\ref{step32:step11},
\[
 s^2 R_{ijkl}(s,\sqrt s\xi)\longrightarrow
 -\frac{M_q}{2}\Delta_\xi\Gamma
 (\delta_{ik}\delta_{jl}-\delta_{il}\delta_{jk}).
\]
Indeed, $R_{ijkl}=\rho^2 K_h(\delta_{ik}\delta_{jl}-\delta_{il}\delta_{jk})$
and $\rho\to a_\infty^{-1}$. These limits are uniform in the indicated
coordinates, including $U$ for the profile component. Thus all Ricci components and the transverse Riemann components have explicit asymptotic profiles at the scale $s^{-2}$.

\Bparagraph{b:paragraph:12.4}{Global leading wave-curvature correction.}
To distinguish the Hessian matrix from the scalar coefficient $B(U)$,
write
\[
 \mathsf B(U):=\partial_x^2H_{\mathrm{pw}}(U)
 =2\begin{pmatrix}A(U)&B(U)\\ B(U)&-A(U)\end{pmatrix}.
\]
Thus $\nabla_0H_{\mathrm{pw}}=\mathsf B(U)x$ and
$R^{\mathrm{pw}}_{UiUj}=-\tfrac12\mathsf B_{ij}(U)$, as in
\eqref{eq:stability-curvature-fixed-wave}.
Throughout the wave-curvature assertions below, let $J\Subset\R_U$ be
any compact interval, or take $J=\R_U$ when $A,B$ are bounded.
Then $\sup_{U\in J}|\mathsf B(U)|<\infty$.
For a vector $v\in\mathbb R^2$, put \(\mathcal C^k_{ij}(v)=\delta_i^k v_j+\delta_j^k v_i-\delta_{ij}v_k.\)
The Christoffel symbols of the transverse metric are
$\Gamma^k_{ij}=\tfrac12a \mathcal C^k_{ij}(\nabla_0q)$.
By \eqref{eq:stability-weighted-q-gradient-diffusive} in Section~\ref{step32:step10},
with $x=\sqrt{s}\xi$ and
$\nabla_\xi\mathcal Q=s^{3/2}\nabla_0q(s,\sqrt{s}\xi)$,
\[
 |\nabla_\xi\mathcal Q(s,\xi)|\leq C(1+|\xi|)^{-\sigma},\qquad s\geq2.
\]
Together with \eqref{eq:step12-q-derivative-limit} and the rapid decay
of $\nabla_\xi\Gamma$, this implies
\begin{equation}\label{eq:step12-weighted-gradient-limit}
 \sup_\xi |\xi|\,|\nabla_\xi E_q(s,\xi)|\longrightarrow0.
\end{equation}
Indeed, on $|\xi|\leq R$ the expression is bounded by
$R\|\nabla_\xi E_q(s)\|_\infty$, and on $|\xi|>R$, for $R\geq1$,
by $C(1+R)^{1-\sigma}$. First let $s\to\infty$ and then $R\to\infty$.
This uses precisely the original assumption $\sigma>1$.

The two curvature scales arise because on $x=\sqrt{s}\xi$ the profile Hessian is $O(s^{-2})$, whereas the conformal gradient is $O(s^{-3/2})$ and the quadratic background gradient is $O(\sqrt{s})$ for bounded $\xi$. Thus their connection correction is of order $s^{-1}$ on the diffusive scale. The weighted gradient limit above is what permits this observation to be made uniform on the entire transverse plane.

The wave-curvature identity of Section~\ref{step32:step11}, together
with the rescaling identities
\[
\nabla_x q=s^{-3/2}\nabla_\xi\mathcal Q,\qquad
\nabla_x u=s^{-3/2}\nabla_\xi\mathcal U,
\]
\[
\partial_{ij}u
=s^{-2}\partial_{\xi_i\xi_j}\mathcal U,
\qquad \mathsf Bx=\sqrt{s}\,\mathsf B\xi,
\]
yields
\[
\begin{aligned}
s(R_{UiUj}-R^{\mathrm{pw}}_{UiUj})
={}&-\frac{1}{2s}
\partial_{\xi_i\xi_j}\mathcal U\\
&+\frac{a}{4s^2}
\mathcal C^k_{ij}(\nabla_\xi\mathcal Q)
\partial_{\xi_k}\mathcal U\\
&+\frac{a}{4}
\mathcal C^k_{ij}(\nabla_\xi\mathcal Q)(\mathsf B\xi)_k.
\end{aligned}
\]
Here and below, the curvature components and $a$
are evaluated at the corresponding point
$(s,U,\sqrt{s}\,\xi)$ and $(s,\sqrt{s}\,\xi)$,
respectively.

By the uniform derivative bounds, the first two
terms are of order $O(s^{-1})$ and $O(s^{-2})$,
respectively, and hence tend uniformly to zero.
For the remaining term, the weighted gradient
convergence \eqref{eq:step12-weighted-gradient-limit}, together with the uniform
convergence $a\to a_\infty$, gives
\begin{equation}\label{eq:step12-wave-limit}
\sup_{U\in J,\xi}
\left|
s(R_{UiUj}-R^{\mathrm{pw}}_{UiUj})
-\mathcal P_{ij}(U,\xi)
\right|\longrightarrow0,
\end{equation}
where
\[
\mathcal P_{ij}(U,\xi)
:=\frac{a_\infty M_q}{4}
\mathcal C^k_{ij}(\nabla_\xi\Gamma)(\mathsf B\xi)_k.
\]
Using
\[
\nabla_\xi\Gamma
=-\frac{\xi}{2a_\infty}\Gamma
\]
and the definition of $\mathcal C^k_{ij}$, we obtain
\[
\begin{aligned}
\mathcal P_{ij}(U,\xi)
=-\frac{M_q}{8}\Gamma(\xi)
\bigl(
&(\mathsf B\xi)_i\xi_j+(\mathsf B\xi)_j\xi_i\\
&-\delta_{ij}\xi^T\mathsf B\xi
\bigr).
\end{aligned}
\]
Since the transverse dimension is two,
\[
\delta^{ij}\mathcal P_{ij}
=-\frac{M_q}{8}\Gamma(\xi)
\left(2\xi^T\mathsf B\xi-2\xi^T\mathsf B\xi\right)=0.
\]
Thus the leading wave-curvature correction is
trace-free and does not contribute to the Ricci
curvature at order $s^{-1}$.

If $\mathsf B\equiv0$ and the background is homogeneous quadratic,
then $R^{\mathrm{pw}}_{UiUj}=0$ and the plane-wave
Christoffel correction vanishes identically.
The same curvature identity, now multiplied by
$s^2$, gives
\[
\begin{aligned}
s^2R_{UiUj}
={}&-\frac{1}{2}
\partial_{\xi_i\xi_j}\mathcal U\\
&+\frac{a}{4s}
\mathcal C^k_{ij}(\nabla_\xi\mathcal Q)
\partial_{\xi_k}\mathcal U.
\end{aligned}
\]
The second term tends uniformly to zero by the
uniform derivative bounds. Hence, by \eqref{eq:step12-u-derivative-limit},
\[
s^2R_{UiUj}(s,U,\sqrt{s}\,\xi)
\longrightarrow
-\frac{M_u^\infty(U)}{2}
\partial_{\xi_i\xi_j}\Gamma
\]
uniformly in $U\in J$ and $\xi$.

For nonzero $\mathsf B$, this is not in general a second-order expansion of the full wave-curvature error.

 The leading profiles need not be nonzero for every datum. If $M_q\ne0$, the Gaussian curvature has a nonzero $s^{-2}$ profile since $\Delta_\xi\Gamma$ is not identically zero. If also $\mathsf B(U)\ne0$ at some fixed $U$, choose a nonzero eigenvector $\xi$ with nonzero eigenvalue $\lambda$. The tensor in the displayed formula for $\mathcal P$ then equals $\lambda(2\xi_i\xi_j-\delta_{ij}|\xi|^2)$, which is nonzero. Hence the $s^{-1}$ uniform wave-curvature rate cannot be improved for these data. Vanishing masses or background may allow faster decay.

 \Bparagraph{b:paragraph:12.5}{Weighted differentiated Gaussian convergence.}
Let $w_p(y)=\langle y\rangle^p$ and $0\leq p<\sigma-1$.

We first establish the uniform rescaled parabolic coefficient regularity needed for local smoothing. For $S\geq2$, set
\[
 Q_S(\tau,y)=S q(S\tau,\sqrt S y),\quad
 U_S(\tau,U,y)=S u(S\tau,U,\sqrt S y),\quad
 A_S(\tau,y)=a(S\tau,\sqrt S y).
\]
On $1/4\leq\tau\leq1$ these functions satisfy
\[
 \partial_\tau Q_S=A_S\Delta_y Q_S+
 \nabla_y A_S\cdot\nabla_y Q_S,
 \qquad \partial_\tau U_S=A_S\Delta_y U_S.
\]

By Sections~\ref{step32:step3}--\ref{step32:step5}, the rescaled functions $Q_S$ and $U_S$
are uniformly bounded, and \(A_S=(e^{2c}+S^{-1}Q_S)^{-1}\)
satisfies uniform ellipticity bounds independent of $S$.
As in Section~\ref{step32:step4}, interior parabolic H\"older estimates for
the divergence-form equation for $Q_S$ first yield
uniform $C^{\vartheta/2,\vartheta}$ bounds for $Q_S$ and hence
also for $A_S$ on $[3/8,1]\times\mathbb R^2$ for a fixed
$0<\vartheta\le\alpha$ chosen for these local estimates only. The larger time interval $[1/4,1]$
provides a fixed positive time margin for these estimates.

To apply the interior Schauder estimates, set \(B_S:=S\bigl(\log(e^{2c}+S^{-1}Q_S)-2c\bigr).\)

By the chain rule,
\[
\nabla_y B_S=A_S\nabla_y Q_S,
\qquad
\partial_\tau B_S=A_S\partial_\tau Q_S.
\]
Consequently, the divergence-form equation for $Q_S$
gives
\[
\partial_\tau Q_S
=\operatorname{div}_y(A_S\nabla_y Q_S)
=\Delta_y B_S,
\]
and hence
\[
\partial_\tau B_S=A_S\Delta_y B_S.
\]

By the mean value theorem for the logarithm,
\[
B_S
=S\frac{S^{-1}Q_S}{\zeta_*}
=\frac{Q_S}{\zeta_*},
\]
where $\zeta_*$ lies between $e^{2c}$ and
$e^{2c}+S^{-1}Q_S=A_S^{-1}$.
By uniform ellipticity, \(\zeta_*\geq\min\{e^{2c},\Lambda^{-1}\}>0.\)
Consequently, \(|B_S|\leq C|Q_S|,\)
with $C$ independent of $S$. Thus the uniform
boundedness of $Q_S$ implies that of $B_S$.

Since $A_S$ is uniformly
elliptic and uniformly bounded in
$C^{\vartheta/2,\vartheta}$, interior Schauder estimates on nested backward cylinders
of fixed radii contained in $[3/8,1]\times\mathbb R^2$
therefore give uniform $C^{1+\vartheta/2,2+\vartheta}$ bounds
for $B_S$ on $[1/2,1]\times\mathbb R^2$.
The identity
\[
Q_S=Se^{2c}(e^{B_S/S}-1)
\]
then yields the same regularity bounds for $Q_S$ and,
by composition, for $A_S$.
Indeed, the composition functions
\[
F_S(z):=Se^{2c}(e^{z/S}-1)
\]
and their derivatives are uniformly bounded on bounded
sets for $S\geq1$. Thus the composition
$Q_S=F_S(B_S)$ preserves the uniform
$C^{1+\vartheta/2,2+\vartheta}$ bounds.

Finally, applying the interior Schauder estimates to
$\partial_\tau U_S=A_S\Delta_y U_S$ on cylinders contained in
$[3/8,1]\times\mathbb R^2$ gives corresponding
uniform $C^{1+\vartheta/2,2+\vartheta}$ bounds for $U_S$ on
$[1/2,1]\times\mathbb R^2$.
All constants are independent of $S$, the spatial
centre of the cylinders, and the Brinkmann parameter $U$.

The rescaled equations therefore both have the form
\[
 \partial_\tau v=A_S\Delta_yv+b_S\cdot\nabla_yv,
\]
where $b_S=\nabla_yA_S$ for $v=Q_S$ and $b_S=0$ for $v=U_S$. The preceding $C^{1+\vartheta/2,2+\vartheta}$ bounds for $A_S$ imply uniform $C^{\vartheta/2,\vartheta}$ bounds for both $A_S$ and $b_S$, with uniform ellipticity of $A_S$.

For a fixed $y\in\mathbb R^2$, write
\[
\mathcal C_r=\mathcal C_r(1,y)
:=(1-r^2,1]\times B_r(y).
\]
As in Section~\ref{step32:step6}, use the operator
$L=-\partial_\tau+A_S\Delta_y+b_S\cdot\nabla_y$.
The principal matrix $A_S I$ is uniformly elliptic with eigenvalue
ratio one. The drift is uniformly bounded and the zeroth-order
coefficient vanishes, so the hypotheses (7.48a)--(7.48b) of
\cite{Lieberman1996} hold uniformly. The solutions are classical
on positive-time neighborhoods of these closed cylinders and
belong to $W^{2,1}_3$ there. Applying Theorem~7.36 with $p=1$,
outer radius $1/2$ and inner-radius ratio $1/2$ to $v$ and $-v$,
which satisfy $L(\pm v)=0$, gives
\[
\|v\|_{L^\infty(\mathcal C_{1/4})}
\leq C\|v\|_{L^1(\mathcal C_{1/2})}.
\]

Interior Schauder estimates on the smaller cylinder
$\mathcal C_{1/8}$ then give
\[
\begin{aligned}
\|v\|_{C^{1+\vartheta/2,2+\vartheta}
(\mathcal C_{1/8})}
&\leq C\|v\|_{L^\infty(\mathcal C_{1/4})}\\
&\leq C\|v\|_{L^1(\mathcal C_{1/2})}.
\end{aligned}
\]
In particular, for $j=0,1,2$ and $v=Q_S,U_S$,
\begin{equation}\label{eq:step12-local-smoothing}
\begin{aligned}
|\partial_y^jv(1,y)|
&\leq C\|v\|_{L^1(\mathcal C_{1/2})}\\
&\leq C\int_{1/2}^{1}\int_{B_1(y)}
|v(\tau,z)|\,dz\,d\tau.
\end{aligned}
\end{equation}
All constants are independent of $S$, the spatial
centre $y$, and the Brinkmann parameter $U$, since
the cylinder radii are fixed and all coefficient
bounds are uniform.

\noindent The coefficient norms required here are uniform by
the coefficient estimates just established.

Since $w_p(y)\leq C_p w_p(z)$ for $z\in B_1(y)$, multiplying
\eqref{eq:step12-local-smoothing} by $w_p(y)$ and applying Tonelli's
theorem gives
\[
 \|\partial_y^jv(1)\|_{L^1_p}\leq C_p\int_{1/2}^1\|v(\tau)\|_{L^1_p}\,d\tau.
\]
For example, the change of variables $x=\sqrt S z$ and Section~\ref{step32:step9} imply
\begin{align*}
 \|Q_S(\tau)\|_{L^1_p}
 &=\int_{\mathbb R^2}\langle x/\sqrt S\rangle^p|q(S\tau,x)|\,dx\\
 &\leq C_p\big(\|q(S\tau)\|_1+S^{-p/2}M_p^q(S\tau)\big)\leq C_p.
\end{align*}
The same bound holds for $U_S$ uniformly in $U$. Thus the rescaled
derivatives through order two are uniformly bounded in $L^1_p$.
Choose $p<p'<\sigma-1$. The preceding bounds at exponent $p'$
and the uniform derivative convergence give, for $E=E_q,E_u$,
\[
 \|\partial_\xi^j E\|_{L^1_p}\leq
 \|\partial_\xi^j E\|_\infty\int_{|\xi|\leq R}w_p(\xi)\,d\xi
 +C\langle R\rangle^{p-p'}.
\]
Taking $s\to\infty$ first and then $R\to\infty$ proves
\begin{equation}\label{eq:step12-weighted-derivative-limit}
 \|\partial_\xi^j E_q(s)\|_{L^1_p}+
 \sup_U\|\partial_\xi^j E_u(s,U)\|_{L^1_p}\longrightarrow0,
 \qquad j=0,1,2.
\end{equation}

\Bparagraph{b:paragraph:12.6}{Weighted curvature asymptotics.}
The limits of paragraphs~\ref{b:paragraph:12.2} and~\ref{b:paragraph:12.3} also hold in $L^1_p$ for
$0\leq p<\sigma-1$. Indeed, multiplication by the uniformly convergent
bounded coefficients preserves these limits, and the quadratic
remainder in the Gaussian curvature identity satisfies
\[
 s^{-1}\||\nabla_\xi\mathcal Q|^2\|_{L^1_p}
 \leq s^{-1}\|\nabla_\xi\mathcal Q\|_\infty
               \|\nabla_\xi\mathcal Q\|_{L^1_p}\longrightarrow0.
\]
For the wave-curvature correction, multiplication by $\mathsf B\xi$ consumes
one moment order. If $0\leq p<\sigma-2$, then
\[
 \||\xi|\nabla_\xi E_q\|_{L^1_p}
 \leq\|\nabla_\xi E_q\|_{L^1_{p+1}}\longrightarrow0.
\]
 For bounded multipliers $b_s\to b_\infty$ uniformly and $f_s\to f_\infty$ in $L^1_p$, the estimate
\[
\|b_sf_s-b_\infty f_\infty\|_{L^1_p}\leq\|b_s\|_\infty\|f_s-f_\infty\|_{L^1_p}+\|b_s-b_\infty\|_\infty\|f_\infty\|_{L^1_p}
\]
justifies passage to the limit. In particular $\||\xi|\nabla_\xi\mathcal Q\|_{L^1_p}\leq C$ by the derivative bound at exponent $p+1$.  The weighted derivative bounds and the formula in paragraph~\ref{b:paragraph:12.4} therefore give
  \[
 \sup_{U\in J}\|s(R_{UiUj}-R^{\mathrm{pw}}_{UiUj})(s,U,\sqrt{s}\,\xi)-\mathcal P_{ij}\|_{L^1_p}
 \longrightarrow0.
\]
This last weighted assertion has a nonempty stated range when
$\sigma>2$; no such strengthening is needed for the global uniform
limit \eqref{eq:step12-wave-limit}.
\popQED

\begin{remark}
The rescaled convergence in Theorem~\ref{thm:quantitative-stability}(iii) and interpolation yield \[ s^{1-1/p}\|q(s)\|_p\longrightarrow |M_q|\|\Gamma\|_p, \qquad 1\leq p\leq\infty, \] with analogous limits for $u$, uniformly in $U$, and for the differentiated supremum norms. Equations~\eqref{eq:step12-K-limit} and \eqref{eq:step12-wave-limit} show that the Gaussian-curvature rate $s^{-2}$ and the global wave-curvature rate $s^{-1}$ are attained whenever $M_q\neq0$ and $M_q\mathsf B(U)\neq0$ for some $U$ in the interval under consideration,
respectively. Vanishing leading profiles may allow
faster decay.
\end{remark}

\subsection{Refined profile mass}\label{step32:step13}
\label{sec:refined-mass-tidal}

We now refine the preceding asymptotic results by identifying the first correction to the limiting profile mass and the leading curvature correction in a normalized adapted null frame, thereby preparing the analysis of null geodesic focusing in Theorem~\ref{thm:null-focusing}.
\begin{proposition}[First correction to the profile mass]\label{prop:mass-defect}
Assume Theorem~\ref{thm:quantitative-stability} and set
\[
 M_u(s,U)=\int_{\R^2}u(s,U,x)\,\dd x.
\]
Uniformly in $U$,
\begin{equation}\label{eq:mass-defect}
 s^2\partial_s M_u(s,U)\longrightarrow
 \frac{M_q M_u^\infty(U)}{16\pi},
 \qquad
 s(M_u^\infty(U)-M_u(s,U))\longrightarrow
 \frac{M_q M_u^\infty(U)}{16\pi}.
\end{equation}
The time derivative $\partial_s M_u(s,U)$ is understood with respect to the continuously differentiable representative of $M_u(\cdot,U)$ on $(0,\infty)$. In particular, if either mass vanishes, the corresponding
mass defect is $o(s^{-1})$ (uniformly on the set of such $U$).
\end{proposition}
\begin{proof}
Write $d=a_\infty$, and use the mass identity from Theorem B(i):
$\partial_s M_u=\int u\lap a$. Its right-hand side is continuous for
positive times, by the finite-slab strong $L^1$ trace and interior
regularity of $a$ (equivalently one can use the absolutely continuous
mass identity first). Since
\[
 \lap a=-a^2\lap q+2a^3|\nabla_0 q|^2,
\]
Theorem B(ii)--(iii) imply, uniformly in $\xi$,
\[
 s^2\lap a(s,\sqrt s\xi)
 =-a(s,\sqrt s\xi)^2\Delta_\xi\mathcal Q
   +2s^{-1}a(s,\sqrt s\xi)^3|\nabla_\xi\mathcal Q|^2
 \longrightarrow -d^2M_q\Delta_\xi\Gamma.
\]
The rescaled $\mathcal U$ is uniformly bounded in $L^1$ and converges
to $M_u^\infty(U)\Gamma$ in $L^1$, uniformly in $U$.

\noindent The use of these two different norms is deliberate: strong $L^1$ convergence of the profile and uniform convergence of the bounded rescaled coefficient Laplacian imply convergence of the integral of their product, uniformly in $U$.

With the change of variables $x=\sqrt s\xi$, the first limit in \eqref{eq:mass-defect} follows from
\begin{align*}
 s^2\partial_s M_u(s,U)
 &=\int_{\R^2}\mathcal U(s,U,\xi)
                 s^2\lap a(s,\sqrt s\xi)\,\dd\xi\\
 &\longrightarrow -d^2 M_q M_u^\infty(U)
                      \int_{\R^2}\Gamma\Delta_\xi\Gamma\,\dd\xi.
\end{align*}
Integrating by parts in the Gaussian integral gives
$\int|\nabla_\xi\Gamma|^2=1/(16\pi d^2)$. Indeed,
$\nabla_\xi\Gamma=-\xi\Gamma/(2d)$ and
$\int |\xi|^2\Gamma^2=1/(4\pi)$. Consequently,
\[
\int_{\mathbb R^2}|\nabla_\xi\Gamma|^2\,d\xi
=\frac{1}{4d^2}
\int_{\mathbb R^2}|\xi|^2\Gamma^2\,d\xi
=\frac{1}{16\pi d^2}.
\]

Set
\[
C(U):=\frac{M_qM_u^\infty(U)}{16\pi}.
\]
Since
\[
M_u^\infty(U)-M_u(s,U)
=\int_s^\infty\partial_tM_u(t,U)\,dt
\]
and $s\int_s^\infty t^{-2}\,dt=1$, we obtain
\[
\begin{aligned}
&\left|s\bigl(M_u^\infty(U)-M_u(s,U)\bigr)
-C(U)\right|\\
&\quad=
\left|s\int_s^\infty
\frac{t^2\partial_tM_u(t,U)-C(U)}{t^2}\,dt\right|\\
&\quad\leq
\sup_{t\geq s,\,U}
\left|t^2\partial_tM_u(t,U)-C(U)\right|
\longrightarrow 0.
\end{aligned}
\]
The convergence follows from the uniform
asymptotics for $\partial_tM_u$ established above and the integral identity for $M_u^\infty-M_u(s)$ holds by the
integrability of the mass derivative already proved in Theorem B.
\end{proof}

\subsection{Normalized tidal curvature}

\begin{proposition}[Polarization and adapted-frame profile]\label{prop:adapted-curv}
Assume the geometric hypotheses of Theorem~\ref{thm:quantitative-stability}(iv),
and let $\mathsf B(U)=\partial_x^2H_{\mathrm{pw}}$ and $d=a_\infty$.
The coordinate profile in \eqref{eq:step12-wave-limit} simplifies to
\begin{equation}\label{eq:simplified-P}
 \mathcal P(U,\xi)=-\frac{M_q}{8}|\xi|^2\Gamma(\xi)\mathsf B(U).
\end{equation}
In the null frame normalized by
\[
 L=\partial_U+\tfrac12H\partial_V,\qquad
 K=\partial_V,\qquad E_i=e^{-\phi}\partial_i,
\]
write $W_{ij}=R_{LE_iLE_j}$ using the component convention in
Proposition~\ref{prop:reduction}. For the corresponding background
frame $W_{\mathrm{pw}}=-d\mathsf B/2$. Then, uniformly in $\xi$ and on
compact $U$-intervals,
\begin{equation}\label{eq:adapted-wave}
 s(W(s,U,\sqrt s\xi)-W_{\mathrm{pw}}(U))
 \longrightarrow dK_*(\xi)\mathsf B(U),\qquad
 K_*(\xi)=M_q\left(\frac d2-\frac{|\xi|^2}8\right)\Gamma(\xi).
\end{equation}
Here $K_*$ is the Gaussian-curvature profile in
\eqref{eq:step12-K-limit}. The uniform statement holds on the full
$U$-axis if $\mathsf B$ is bounded.
\end{proposition}
\begin{proof}
For every symmetric trace-free two-by-two matrix $\mathsf B$, it holds that
\[
 (\mathsf B\xi)\xi^T+\xi(\mathsf B\xi)^T
       -(\xi^T\mathsf B\xi)I=|\xi|^2\mathsf B.
\]
For $\xi\neq0$, we choose an orthonormal basis whose first basis vector is $\xi/|\xi|$. In this basis, the symmetric trace-free matrix $\mathsf B$ has the form $\left(\begin{smallmatrix}b&e\\e&-b\end{smallmatrix}\right)$. The identity follows by direct matrix multiplication. For $\xi=0$, both sides vanish.
This gives \eqref{eq:simplified-P}. The coordinate curvature components use transverse vectors whose lengths vary with the conformal factor. Passing to unit transverse vectors therefore introduces an additional conformal normalization. Since all curvature components involving $\partial_V$ vanish, the $\partial_V$ component of $L$ does not contribute to $W_{ij}$. Using $E_i=e^{-\phi}\partial_i$, we obtain \[ W_{ij}=e^{-2\phi}R_{UiUj}=aR_{UiUj}. \]
Also $s(a-d)=-d a\mathcal Q\to-d^2 M_q\Gamma$ uniformly. Thus
\[
 s(W-W_{\mathrm{pw}})=a s(R_{UiUj}-R^{\mathrm{pw}}_{UiUj})
                    -\tfrac12 s(a-d)\mathsf B
 \longrightarrow d\mathcal P+\tfrac12d^2 M_q\Gamma\mathsf B.
\]

Inserting the simplified coordinate profile
\[
\mathcal P(U,\xi)
=-\frac{M_q}{8}|\xi|^2\Gamma(\xi)\mathsf B(U),
\]
we obtain
\[
\begin{aligned}
d\mathcal P+\frac12d^2M_q\Gamma\mathsf B
&=-\frac{dM_q}{8}|\xi|^2\Gamma\mathsf B
+\frac12d^2M_q\Gamma\mathsf B\\
&=dM_q\left(\frac d2-\frac{|\xi|^2}{8}\right)
\Gamma(\xi)\mathsf B(U)\\
&=dK_*(\xi)\mathsf B(U),
\end{aligned}
\]
where the last equality follows from the definition
of the Gaussian-curvature profile $K_*$.
This proves \eqref{eq:adapted-wave}.

\end{proof}

\begin{remark}[Geometric interpretation]
The leading correction preserves the eigendirections of the background
wave matrix wherever it is nonzero. Its trace is zero. For $M_q\ne0$
and a nonzero background matrix, the normalized tidal correction
vanishes on $|\xi|=2\sqrt d$ and changes its scalar sign there.
At $\xi=0$ the coordinate correction is zero, but the normalized
correction need not vanish. The leading contribution of the conformal normalization is relevant to null geodesic deviation. The curvature comparison is made with the null vector $K$ fixed, $g(L,K)=-1$ and the transverse frames identified, since the components $R_{LE_iLE_j}$ depend on the null-frame normalization. However, the adapted frame need not be parallel along a null geodesic. The passage to a parallel screen frame and the resulting consequences for conjugate times are established in Theorem~\ref{thm:null-focusing}.
\end{remark}

\section{Geodesic completeness of the evolving Brinkmann metrics}

The geodesic completeness of generalized
plane-fronted waves has been studied extensively,
see, in particular,
\cite{CandelaFloresSanchez2003,
      CandelaRomeroSanchez2013,
      SaemannSteinbauerSvarc2016}.

\noindent For smooth metrics in the class considered here,
the relevant completeness criterion is
\cite[Corollary~3.4(1)]{SaemannSteinbauerSvarc2016},
which relates Lorentzian geodesic completeness
to completeness of the transverse Riemannian
manifold and an at most linear spatial growth
condition on the gradient of the profile function.

The following theorem verifies preservation of these conditions along the flow. We give a direct proof under the stated $C^2$ regularity using the transverse geodesic equation and ODE continuation.

\noindent The argument is independent of the large-time estimates in Theorem~\ref{thm:quantitative-stability}: geodesic completeness under the following hypotheses requires neither smallness of the perturbations nor Gaussian decay.

\begin{theorem}[Geodesic completeness]\label{thm:3-3-completeness}
Fix a flow time $s\geq0$ and let $g(s)$ be a
$C^2$ Lorentzian metric of the form
\eqref{step6:eq:metric}, with
$h_s=\rho(s,x)\delta$, $\rho=e^{2\phi}$,
$a=\rho^{-1}$ and $H=H_{\mathrm{pw}}+u$. Assume that $0<m\leq\rho\leq M<\infty$, that $H_{\mathrm{pw}}$ is quadratic in $x$ with coefficients continuous in $U$, and that \[ \sup_{U\in I} \|\nabla_0u(s,U,\cdot)\|_{L^\infty}<\infty \] for every compact interval $I\subset\mathbb R$. Then $(\mathbb R^4,g(s))$ is geodesically complete.
\end{theorem}
\begin{proof}
Throughout the proof $s$ is fixed, whereas $t$ denotes the affine parameter.
\proofparagraph{Completeness of the transverse metric.}
Since $|X|_{h_s}^2=\rho|X|_0^2$ for every tangent vector $X$, the bounds on $\rho$ yield, by comparing curve lengths and taking infima,
\begin{equation}\label{eq:33-distance}
\sqrt m|x-y|\le d_{h_s}(x,y)\le\sqrt M|x-y|.
\end{equation}
Every $d_{h_s}$-Cauchy sequence is therefore a Euclidean Cauchy sequence and converges in $\mathbb R^2$. The upper bound in \eqref{eq:33-distance} ensures convergence with respect to $d_{h_s}$. Thus $(\R^2,h_s)$ is metrically complete, and the Hopf--Rinow theorem implies geodesic completeness and compactness of closed metric balls.

\proofparagraph{Linear growth of the force.}
For the general quadratic background in the statement, write
\[
 H_{\mathrm{pw}}(U,x)=\tfrac12 x^\top\mathsf B(U)x+b(U)\cdot x+d(U),
 \qquad \mathsf B(U)=\mathsf B(U)^\top.
\]
In general, $\nabla_0 H_{\mathrm{pw}}=\mathsf B(U)x+b(U)$. For the homogeneous quadratic background of Theorem~\ref{thm:quantitative-stability}, we have $b=d=0$ and \[ \mathsf B=2 \begin{pmatrix} A&B\\ B&-A \end{pmatrix}. \] For a compact interval $I$,
\[
 C_I:=\sup_{U\in I}(\|\mathsf B(U)\|_{\mathrm{op}}+|b(U)|)<\infty,
 \qquad |\nabla_0 H_{\mathrm{pw}}(U,x)|\le C_I(1+|x|).
\]

\noindent Since $H=H_{\mathrm{pw}}+u$, the triangle
inequality yields \(|\nabla_0H|_0
\leq |\nabla_0H_{\mathrm{pw}}|_0
     +|\nabla_0u|_0.\)
By the hypothesis of Theorem~\ref{thm:3-3-completeness}, we have \(K_{s,I}:=\sup_{U\in I}
\|\nabla_0u(s,U,\cdot)\|_{L^\infty_x}
<\infty\)
for every fixed $s\geq0$.
Consequently, \(|\nabla_0H(s,U,x)|_0
\leq C_I(1+|x|)+K_{s,I}
\leq C_{s,I}(1+|x|),\)
where $C_{s,I}:=C_I+K_{s,I}$.
The estimate holds for every $U\in I$
and $x\in\mathbb R^2$.

\noindent Since $h_{s,ij}=\rho\delta_{ij}$ and
$h_s^{ij}=a\delta^{ij}$, we have
\[
\operatorname{grad}_{h_s}H=a\nabla_0H.
\]
Therefore,
\[
\begin{aligned}
|\operatorname{grad}_{h_s}H|_{h_s}^2
&=\rho a^2|\nabla_0H|_0^2\\
&=a|\nabla_0H|_0^2.
\end{aligned}
\]
Using $a\leq m^{-1}$ and the preceding
Euclidean gradient estimate, we obtain
\[
|\operatorname{grad}_{h_s}H|_{h_s}
\leq \frac{C_{s,I}}{\sqrt m}(1+|x|).
\]
By the distance comparison \eqref{eq:33-distance}, \(|x|\leq m^{-1/2}d_{h_s}(x,0).\)
Hence
\begin{equation}\label{eq:33-force}
|\operatorname{grad}_{h_s}H|_{h_s}
\leq \widetilde C_{s,I}(1+d_{h_s}(x,0)),
\end{equation}
where \(\widetilde C_{s,I}
:=C_{s,I}\max\{m^{-1/2},m^{-1}\}.\)
This estimate holds for every $U\in I$
and $x\in\mathbb R^2$.
\\
\proofparagraph{Reduction of the geodesic equations.}
 Let $\gamma(t)=(U(t),V(t),x(t))$ be an
affinely parametrized geodesic of $g(s)$,
where the flow time $s$ is fixed.
In coordinates, the geodesic equations are
\[
\ddot\gamma^\alpha
+\Gamma^\alpha_{\beta\mu}
\dot\gamma^\beta\dot\gamma^\mu=0.
\]

\noindent As in Proposition~\ref{prop:reduction}, the relevant Christoffel
symbols of the Brinkmann metric are
\[
\begin{aligned}
\Gamma^U_{\beta\mu}&=0,\\
\Gamma^i_{jk}&=\Gamma^i_{jk}(h_s),\\
\Gamma^i_{UU}&=-\tfrac12 h_s^{ij}\partial_jH,\\
\Gamma^V_{UU}&=-\tfrac12\partial_UH,\\
\Gamma^V_{Ui}&=\Gamma^V_{iU}
=-\tfrac12\partial_iH.
\end{aligned}
\]

Since all Christoffel symbols with upper
index $U$ vanish, the $U$-equation gives
\[
\ddot U=0,
\qquad
U(t)=U_0+\kappa t,
\qquad
\dot U=\kappa.
\]

\noindent For the transverse coordinates, the
geodesic equations reduce to
\[
\ddot x^i
+\Gamma^i_{jk}(h_s)\dot x^j\dot x^k
+\Gamma^i_{UU}\kappa^2=0.
\]
Substituting the expression for
$\Gamma^i_{UU}$ yields
\[
\ddot x^i
+\Gamma^i_{jk}(h_s)\dot x^j\dot x^k
=\tfrac12\kappa^2 h_s^{ij}\partial_jH.
\]

\noindent Using the transverse geodesic equation, where $D_t^{h_s}\dot x$ denotes the covariant derivative of the transverse velocity along $x(t)$ with respect to $h_s$,

\[
(D_t^{h_s}\dot x)^i
=\ddot x^i
+\Gamma^i_{jk}(h_s)\dot x^j\dot x^k,
\]
and
\[
(\operatorname{grad}_{h_s}H)^i
=h_s^{ij}\partial_jH,
\]
we obtain the forced transverse equation
\begin{equation}\label{eq:33-transverse}
D_t^{h_s}\dot x=F(t,x),
\end{equation}
where
\[
F(t,x):=\tfrac12\kappa^2
\operatorname{grad}_{h_s}
H(s,U_0+\kappa t,x).
\]

\noindent Similarly, the $V$-equation reads
\[
\ddot V+\Gamma^V_{UU}\kappa^2
+2\Gamma^V_{Ui}\kappa\dot x^i=0.
\]
Substituting the Christoffel symbols gives
\begin{equation}\label{eq:33-V}
\ddot V
=\tfrac12\kappa^2\partial_UH
+\kappa d_xH(\dot x),
\end{equation}
where $d_xH(\dot x)=\partial_iH\dot x^i$.

\noindent For $t\in[-T,T]$, the coordinate $U(t)$
belongs to the compact interval
\[
I_T:=[U_0-|\kappa|T,U_0+|\kappa|T].
\]
Hence the estimate \eqref{eq:33-force} yields
\[
\begin{aligned}
|F(t,x)|_{h_s}
&=\tfrac12\kappa^2
|\operatorname{grad}_{h_s}H|_{h_s}\\
&\leq \tfrac12\kappa^2 \widetilde C_{s,I_T}
(1+d_{h_s}(x,0))\\
&\leq C_T(1+d_{h_s}(x,0)).
\end{aligned}
\]

Thus the transverse equation has a force
of at most linear growth in the
Riemannian distance. Once we establish its global
solvability,
the coordinate $V$ can be recovered
by integrating \eqref{eq:33-V}.
\\
\proofparagraph{Energy estimate and continuation.}
Local existence does not by itself imply completeness, since position or velocity might become unbounded at a finite affine parameter. The following energy controls both quantities simultaneously and excludes such an obstruction.

Set $r(t)=d_{h_s}(x(t),0)$ and $v(t)=|\dot x(t)|_{h_s}$.
By the reverse triangle inequality and
the definition of the Riemannian distance,
for $t_1\leq t_2$ we have
\[
\begin{aligned}
|r(t_2)-r(t_1)|
&\leq d_{h_s}(x(t_2),x(t_1))\\
&\leq \int_{t_1}^{t_2}
|\dot x(\tau)|_{h_s}\,d\tau\\
&=\int_{t_1}^{t_2}v(\tau)\,d\tau.
\end{aligned}
\]
Since $v$ is continuous, this implies that
$r$ is locally absolutely continuous and
\[
|r'(t)|\leq v(t)
\qquad\text{for a.e. }t.
\]
Metric compatibility and \eqref{eq:33-transverse} yield
\[
(v^2)'=2h_s(F,\dot x),\qquad |(v^2)'|\le2C_T(1+r)v.
\]
Define $E=1+r^2+v^2$. Then almost everywhere
\begin{align*}
|E'|&\le2rv+2C_T(1+r)v\\
&\le r^2+v^2+C_T(1+v^2)+C_T(r^2+v^2)\\
&\le(1+2C_T)E.
\end{align*}
Here we used $2rv\le r^2+v^2$ and $2v\le1+v^2$. Gr\"onwall's inequality in both directions gives
\begin{equation}\label{eq:33-energy}
E(t)\le E(0)e^{(1+2C_T)|t|},\qquad |t|\le T,
\end{equation}
on the interval of existence.
Suppose that the maximal interval of existence
has a finite right endpoint $t_+$ and choose
$T>t_+$. By the preceding estimate and the distance
comparison \eqref{eq:33-distance}, we have \(|x(t)|_0,\ |\dot x(t)|_0
\leq m^{-1/2}K_T\)
for every $t\in[0,t_+)$, where $K_T:=\bigl(E(0)e^{(1+2C_T)T}\bigr)^{1/2}$.

\noindent Consequently, $(x(t),\dot x(t))$ remains
in a compact subset of the tangent bundle
$T\mathbb R^2$.

\noindent By the $C^2$ hypothesis, the metric has locally Lipschitz Christoffel symbols.
Consequently, the transverse equation
defines a locally Lipschitz first-order
system on $T\mathbb R^2$.

Since $(x(t),\dot x(t))$ remains in a compact subset of $T\mathbb R^2$, the ODE continuation theorem ensures that the solution extends beyond any finite maximal endpoint.

The analogous argument excludes a finite
left endpoint. Thus the transverse solution
exists for all $t\in\mathbb R$.
\\
\proofparagraph{Reconstruction of $V$.}
Denote the right-hand side of \eqref{eq:33-V} along the global trajectory by $f(t)$. It is continuous on every compact interval. Therefore
\[
V(t)=V(0)+t\dot V(0)+\int_0^t(t-\tau)f(\tau)\,d\tau.
\]

\noindent Since $U$, $x$ and $\dot x$ are globally
defined and continuous, and $H$ is of
class $C^2$ by assumption, the function
$f$ is continuous on $\mathbb R$.
For every finite $T>0$, compactness gives \(M_T:=\sup_{|\tau|\leq T}|f(\tau)|<\infty.\)
Consequently, for $|t|\leq T$,
\[
\left|\int_0^t(t-\tau)f(\tau)\,d\tau\right|
\leq \frac{1}{2} M_Tt^2<\infty.
\]
Thus $V(t)$ is well-defined for every
$t\in\mathbb R$, and no global growth
bound on $f$ is required.
For $\kappa=0$, the coordinate $U$ is constant, $x$ is a complete $h_s$-geodesic and $V$ is affine in $t$. Hence all geodesics are complete, regardless of their causal character.
\end{proof}

\begin{corollary}[Completeness along the flow]\label{cor:flow-complete}
If the hypotheses of Theorem~\ref{thm:global-brinkmann} hold and the fixed harmonic background is quadratic in $x$ with smooth coefficients in $U$, then $g(s)$ is geodesically complete for every $s\geq0$.
\end{corollary}
\begin{proof}
The uniform positive lower and upper bounds on $\rho$ follow from Proposition~\ref{prop:global-phi}. Theorem~\ref{thm:global-brinkmann}, together with iterated Sobolev embedding, ensures $C^2$ spacetime regularity and boundedness of $\nabla_0u$ for each fixed $s$. Thus the hypotheses of Theorem~\ref{thm:3-3-completeness} are satisfied and the result follows by applying the theorem. In particular, Theorem~\ref{thm:quantitative-stability} is not needed for this implication.
\end{proof}

\section{Null Jacobi fields and conjugate-time asymptotics}
\label{sec:null-focusing}

For a fixed flow parameter $s$, we normalize null geodesics transverse to
the parallel null field $K=\partial_V$ by $\dot U=1$ (equivalently
$g_s(K,\dot\gamma)=-1$). We use $U$ as affine parameter. 

Fix $U_0,V_0,x_0$
and the transverse initial velocity $v_0$, independently of $s$.
Choose the initial $V$-velocity to make the geodesic null for each metric,
including the background. The flow parameter is held fixed along each
geodesic. The standard connection of plane-wave Jacobi propagators to
conjugate points is discussed in \cite[Proposition~6.2]{FloresSanchez2003} and \cite[Sec.~III, Eqs.~(3.3), (3.31)--(3.33) and the discussion following (3.33)]{HarteDrivas2012};
the role of the parallel null tidal matrix is also emphasized in
\cite{BlauEtAl2004}. The following result quantifies the changes of
conjugate times produced by the evolving transverse density.

\begin{theorem}[Mass-dependent displacement of null conjugate times]
\label{thm:null-focusing}
Assume Theorem~\ref{thm:quantitative-stability}(iv).
Write $d=a_\infty$, $A_{\infty}(U)=d\mathsf B(U)/2$, where
$\mathsf B(U)=\partial_x^2H_{\mathrm{pw}}(U)$ is the full transverse Hessian, and
$\mu=M_q/(4\pi)$. Let $J$ solve
\begin{equation}\label{eq:background-jacobi}
 J''=A_{\infty}J,\qquad J(U_0)=0,\qquad J'(U_0)=I,
\end{equation}
where primes are $U$-derivatives. Suppose $T>U_0$ is a conjugate time,
i.e. $\ker J(T)\ne\{0\}$, of multiplicity
$m=\dim\ker J(T)\in\{1,2\}$. Then for all sufficiently large $s$
the normalized $g(s)$-geodesic has exactly $m$ conjugate times
counted with multiplicity in a sufficiently small fixed neighborhood
of $T$. Denote them, in increasing order and with repetitions, by $T_{s,j}$
($1\leq j\leq m$). If $m=1$ and $0\ne b\in\ker J(T)$, put $w=Jb$.
Then
\begin{equation}\label{eq:simple-shift}
 \lim_{s\to\infty}s(T_{s,1}-T)=
 \frac{M_q}{4\pi}\,
 \frac{\int_{U_0}^{T}|w'(U)|^2\,\dd U}{|w'(T)|^2}.
\end{equation}
If $m=2$, the ordered limits $s(T_{s,j}-T)$ are the ordered
eigenvalues of the symmetric matrix
\begin{equation}\label{eq:multiple-shift}
 \mu J'(T)^{-T}
        \left(\int_{U_0}^{T}J'(U)^T J'(U)\,\dd U\right)J'(T)^{-1}.
\end{equation}
Here $J'(T)$ is invertible. Therefore every time in the cluster
is delayed for large $s$ if $M_q>0$, advanced if $M_q<0$,
and shifted by $o(s^{-1})$ if $M_q=0$.
\end{theorem}

\begin{proof}
\proofparagraph{Bounded trajectories and tidal matrix in a parallel screen.}
The transverse geodesic equation, with $s$ fixed, is
\[
 x_s''=\tfrac12a(s,x_s)(\mathsf B(U)x_s+\nabla_0 u(s,U,x_s))
       -\Gamma(h_s)(x_s',x_s').
\]
On a compact $U$-interval $[U_0,T+\delta]$, with $\delta>0$ small,
the background trajectory $(x_\infty,x_\infty')$ is bounded.
The geodesic vector fields and their derivatives in the state variables
converge uniformly on bounded sets to the background vector field,
by Theorem B(ii) and the displayed Christoffel symbols in
Proposition~\ref{prop:reduction}. Gr\"onwall's inequality up to the
first exit from a fixed bounded neighborhood of the background
trajectory prevents exit for large $s$. Thus $(x_s,x_s')$ stays
in a common bounded set on this interval. Existence throughout the interval is also ensured by Corollary~\ref{cor:flow-complete}.
\\

\noindent We distinguish in the following argument two frames. The adapted spatial frame $E_i=e^{-\phi}\partial_i$ is convenient for pointwise curvature calculations. For the Jacobi equation we instead require a parallel orthonormal screen frame, in which covariant differentiation reduces to ordinary differentiation of the screen coefficients without additional connection terms.

Write the null tangent as $N_s=L+x_s'+\tfrac12 h_s(x_s',x_s')K$. Since $g_s(N_s,K)=-1$ and both vectors are null, their span is a nondegenerate two-dimensional Lorentzian subspace. Its orthogonal complement
\[
 \mathcal S_s=\operatorname{span}\{N_s,K\}^{\perp}
\]
is two-dimensional and positive definite, and realizes the screen space along the geodesic.

\noindent Choose an $h_s$-orthonormal frame $e_1,e_2$ parallel for the
transverse Levi-Civita connection along $x_s$, initially
$e_i(U_0)=e^{-\phi(s,x_0)}\partial_i$. The spacetime screen vectors
$\widehat E_i=e_i+h_s(x_s',e_i)K$ are orthonormal and orthogonal to
both $N_s$ and $K$. Their spacetime covariant derivative along $N_s$
has zero $U$ and transverse components, by
$\Gamma^U_{\alpha\beta}=\Gamma^k_{Uj}=\Gamma^k_{V\alpha}=0$
and the transverse parallel transport equation.
The remaining component is a multiple of $K$;
orthogonality to the parallel tangent $N_s$ forces it to vanish.
Thus $\widehat E_i$ is parallel along the normalized null geodesic.

\noindent The additional component in the $K$-direction ensures orthogonality to the null tangent $N_s$ without changing the transverse inner products. The resulting vectors thus provide a parallel orthonormal realization of the two-dimensional screen space along the geodesic.

Let $E_i=e^{-\phi}\partial_i$ be the adapted spatial frame.
Relative to this frame, the parallel transverse basis differs
by an orthogonal matrix $O_s(U)=I+O(s^{-3/2})$ on the compact
interval: 
Indeed, the parallel transport equation in the
adapted screen frame takes the form
\[
O_s'=-\Omega_s O_s,\qquad O_s(U_0)=I,
\]
where the connection matrix satisfies
\[
|\Omega_s|\leq C|x_s'||\nabla_0\phi|
=O(s^{-3/2})
\]
by the uniform first derivative decay of Theorem~B(ii)
and the boundedness of $x_s'$.
Since $O_s$ is orthogonal, integration gives
\[
|O_s(U)-I|
\leq\int_{U_0}^U|\Omega_s(t)|\,dt
=O(s^{-3/2})
\]
uniformly on the compact interval. In particular the frame rotation is of smaller order than the leading $s^{-1}$ tidal correction.

Since the mixed components $R_{Uijk}$ and all components with $V$
vanish, the parallel-screen tidal matrix is
\[
 (R_{N_s\widehat E_iN_s\widehat E_j})_{ij}
 =O_s^T W(s,U,x_s)O_s
       +(R^h(x_s',e_i,x_s',e_j))_{ij},
\]
with the latter denoting transverse covariant curvature components
in the same convention. Its second term is $O(s^{-2})$ by Theorem
B(iv) and boundedness of the trajectory.
With the convention in Proposition~\ref{prop:reduction}, the Jacobi
equation for a variation field $Y$ along the affinely parametrized
geodesic is $\nabla_{N_s}\nabla_{N_s}Y=R(N_s,Y)N_s$.
The metric symmetries give
\[
 g_s(R(N_s,\widehat E_j)N_s,\widehat E_i)
 =-R_{N_s\widehat E_iN_s\widehat E_j}.
\]

Thus the screen equation has the negative tidal
matrix as its potential. Since
$O_s=I+O(s^{-3/2})$ and the transverse curvature
contribution is $O(s^{-2})$, we have
\[
(R_{N_s\widehat E_iN_s\widehat E_j})_{ij}
=W(s,U,x_s)+o(s^{-1}).
\]
By \eqref{eq:adapted-wave},
\[
\begin{aligned}
W(s,U,x_s)
={}&W_{\mathrm{pw}}(U)\\
&+s^{-1}dK_*\left(\frac{x_s}{\sqrt{s}}\right)
\mathsf B(U)+o(s^{-1}).
\end{aligned}
\]

\noindent Although the curvature asymptotics hold on the entire diffusive scale, the geodesic stays in a bounded transverse region on each fixed compact affine interval. Its rescaled transverse position thus satisfies $x_s/\sqrt{s}\to0$ uniformly.

\noindent  By continuity of $K_*$,
\[
K_*\left(\frac{x_s}{\sqrt{s}}\right)
\longrightarrow K_*(0).
\]
Recalling that $\Gamma(0)=(4\pi d)^{-1}$, we obtain
\[
K_*(0)=M_q\frac d2\Gamma(0)
=\frac{M_q}{8\pi}.
\]
Consequently,
\[
dK_*(0)\mathsf B
=\frac{M_q}{4\pi}\frac d2\mathsf B
=\mu A_{\infty}.
\]
Using $W_{\mathrm{pw}}=-A_{\infty}$, we conclude that
\begin{equation}\label{eq:jacobi-potential}
\begin{aligned}
A_s(U)
&:=-(R_{N_s\widehat E_iN_s\widehat E_j})_{ij}\\
&=A_{\infty}(U)-s^{-1}\mu A_{\infty}(U)+o(s^{-1})
\end{aligned}
\end{equation}
uniformly on the interval. Each $A_s$ is symmetric.

This expansion is the bridge from the analytic estimates to null focusing: to leading order, the perturbation acts as a scalar modulation of the reference Jacobi potential. Its first-order coefficient depends on the conserved transverse mass, not on the detailed initial profile or the initial transverse geodesic velocity.

The coefficient in \eqref{eq:jacobi-potential} can also be
checked directly on the bounded trajectories. Theorem B(iii)
and $x_s/\sqrt{s}\to0$ give
\[
 s q(s,x_s)\longrightarrow M_q\Gamma(0),
 \qquad
 s(a(s,x_s)-d)\longrightarrow -d^2M_q\Gamma(0)=-d\mu .
\]
By \eqref{eq:stability-curvature-wave-difference} and
Theorem B(ii), the coordinate wave-curvature difference
along $x_s$ is $O(s^{-3/2})$: the background gradient
is bounded there, the Christoffel symbols are $O(s^{-3/2})$,
and the profile Hessian is $O(s^{-2})$.
Consequently
$W(s,U,x_s)=-a(s,x_s)\mathsf B(U)/2+O(s^{-3/2})$.
The frame rotation and transverse curvature contribute
$o(s^{-1})$, as above, so this gives the same expansion
\eqref{eq:jacobi-potential} directly from the scalar
Gaussian limit and the local derivative rates.
\\

\proofparagraph{Conjugacy and first variation of the propagator.}
Let $J_s''=A_s J_s$ with $J_s(U_0)=0$, $J_s'(U_0)=I$.
These are the two transverse screen components of Jacobi fields
in the parallel frame. To see the full conjugacy criterion,
the parallel vectors $N_s,K,\widehat E_1,\widehat E_2$ form a
basis along the geodesic. Every Jacobi field can therefore be written uniquely as \[ Y=\alpha N_s+\beta K+ \sum_{i=1}^2 j^i\widehat E_i. \] Since all four basis vectors are parallel, covariant differentiation along the geodesic acts only on the scalar coefficient functions. The curvature operator in the Jacobi
equation annihilates $N_s$ and $K$, because $N_s$ is the tangent
and $K$ is parallel. Its image is orthogonal to $N_s,K$, by
curvature symmetries. Hence both null components of a Jacobi
field are affine in $U$ and vanish identically if the field
vanishes at two distinct times. All remaining solutions
vanishing at $U_0$ have screen components $J_s b$. Here $b$ specifies the initial screen derivative. Vanishing again at $T$ is equivalent to $J_s(T)b=0$ for a nonzero $b$, which explains both the determinant criterion and the multiplicity.
Consequently, $U$ is a conjugate time precisely
when $\ker J_s(U)$ is nontrivial, and its
multiplicity equals $\dim\ker J_s(U)$. The same characterization holds for the background with potential $A_\infty$, without requiring a null convergence condition.

Convergence of the propagators alone does not determine the first-order displacement of a conjugate time. We therefore rescale their difference by $s$ and identify the limiting equation.

\noindent Set $D_s:=s(J_s-J)$. Since $J_s''=A_sJ_s$
and $J''=A_{\infty}J$, we have
\[
D_s''=A_sD_s+s(A_s-A_{\infty})J,
\qquad D_s(U_0)=D_s'(U_0)=0.
\]
By \eqref{eq:jacobi-potential},
\[
A_s\to A_{\infty},\qquad
s(A_s-A_{\infty})\to-\mu A_{\infty}
\]
uniformly on the interval. 
Let $Z$ be the solution of
\[
Z''=A_\infty Z-\mu A_\infty J,
\qquad Z(U_0)=Z'(U_0)=0.
\]
Subtracting this equation from the equation for $D_s$
gives
\[
\begin{aligned}
(D_s-Z)''
={}&A_s(D_s-Z)+(A_s-A_\infty)Z\\
&+\bigl(s(A_s-A_\infty)+\mu A_\infty\bigr)J.
\end{aligned}
\]
The last two terms tend uniformly to zero by
\eqref{eq:jacobi-potential}.
Since $D_s-Z$ has zero initial data, Gr\"onwall's
inequality applied to the corresponding first-order
system yields
\[
\|D_s-Z\|_{C^1}\longrightarrow0.
\]

\noindent Recalling that $D_s=s(J_s-J)$, we conclude that
\[
J_s=J+s^{-1}Z+o_{C^1}(s^{-1}).
\]
Here the notation $o_{C^1}(s^{-1})$ means that both the term and its first $U$-derivative decay faster than $s^{-1}$.

\noindent The Wronskian identities, obtained by differentiating and using
symmetry of the potentials, are
\begin{align}
 J^TJ'&=J'^TJ,\label{eq:wronskian}\\
 (J^TZ'-J'^TZ)'&=-\mu J^TA_{\infty}J.\label{eq:variation-wronskian}
\end{align}

\proofparagraph{Simple conjugate time.}
If $m=1$, choose $0\ne b\in\ker J(T)$ and $w=Jb$.
Since $w$ is a nontrivial solution of the Jacobi equation with $w(T)=0$, uniqueness for the initial value problem implies $w'(T)\neq0$.
Combining the Wronskian identity \eqref{eq:wronskian} with $J(T)b=0$, we obtain
\[
w'(T)^TJ(T)
=b^TJ'(T)^TJ(T)
=b^TJ(T)^TJ'(T)=0.
\]
Thus $w'(T)$ is orthogonal to $\operatorname{im}J(T)$.
Since $\ker J(T)=\operatorname{span}\{b\}$, the adjugate satisfies
\[
\operatorname{adj}J(T)=\lambda b\,w'(T)^T,
\qquad \lambda\neq 0.
\]
Using $J'(T)b=w'(T)$, we obtain
\[
(\det J)'(T)
=\operatorname{tr}\bigl(\operatorname{adj}J(T)J'(T)\bigr)
=\lambda |w'(T)|^2\neq 0.
\]
The uniform $C^1$ convergence of the determinants therefore
ensures that $\det J_s$ has a unique simple zero $T_{s,1}$
on a sufficiently small interval about $T$.

\noindent The uniform first-order expansion further yields
\[
s\det J_s(T)
\longrightarrow
\operatorname{tr}\bigl(\operatorname{adj}J(T)Z(T)\bigr)
=\lambda w'(T)^T Z(T)b.
\]
Since $\det J_s(T_{s,1})=0$, the mean value theorem yields
\[
s(T_{s,1}-T)
=-\frac{s\det J_s(T)}{(\det J_s)'(\xi_s)},
\]
where $\xi_s$ lies between $T$ and $T_{s,1}$
(and may be taken to be $T$ if $T_{s,1}=T$).
The numerator is bounded, while the absolute value of the determinant derivative admits a uniform positive lower bound on this interval. Thus
$T_{s,1}-T=O(s^{-1})$ and $\xi_s\to T$.
By the uniform $C^1$ convergence of the determinants,
$(\det J_s)'(\xi_s)\to(\det J)'(T)$, and consequently
\[
s(T_{s,1}-T)\longrightarrow
-\frac{w'(T)^T Z(T)b}{|w'(T)|^2}.
\]
Multiplying \eqref{eq:variation-wronskian} by $b$ on both sides
and integrating from $U_0$ to $T$,
\[
 -w'(T)^T Z(T)b
   =-\mu\int_{U_0}^T w^TA_{\infty}w\,\dd U
   =\mu\int_{U_0}^T |w'|^2\,\dd U.
\]
The last equality uses $w''=A_{\infty}w$ and both endpoint zeros.
This proves \eqref{eq:simple-shift}.
\\

\proofparagraph{Double conjugate time.}
For the general crossing-form framework, see
\cite[Theorem~4.6 and Sec.~5.2]{MercuriPiccioneTausk2002}
and \cite[Theorem~4.8 and Propositions~6.3--6.4]{RobbinSalamon1995}.
If $m=2$, then $J(T)=0$ and $D=J'(T)$ is invertible by
uniqueness. Indeed, if $Db=0$ for some $b\neq0$, then $w=Jb$ satisfies
$w(T)=w'(T)=0$. ODE uniqueness implies $w\equiv0$,
contradicting $w'(U_0)=b\neq0$. 

\noindent Unlike in the simple-conjugacy case, the determinant does not provide a simple-zero argument. Indeed, since $J(T)=0$ and $D=J'(T)$ is invertible, \[ J(U)=(U-T)D+o(|U-T|), \] and hence \[ \det J(U)=(U-T)^2\det D+o((U-T)^2). \] Thus the determinant does not change sign across $T$. To recover the individual crossings, we instead introduce a symmetric matrix whose eigenvalues can be followed separately.

On a sufficiently small closed neighborhood of $T$,
$J'$ and, for all large $s$, $J_s'$ are invertible. Define
\[
C_\infty=J(J')^{-1},\qquad C_s=J_s(J_s')^{-1}.
\]
These matrices are symmetric by their respective Wronskian identities. For example, multiplying $J_s^T J_s'=J_s'^T J_s$ on the left by $(J_s')^{-T}$ and on the right by $(J_s')^{-1}$ gives
\[
 (J_s')^{-T}J_s^T=J_s(J_s')^{-1}=C_s.
\]
The left-hand expression is $C_s^T$. Differentiating $C_s$ gives
\[
 C_s'=I-C_s A_s C_s.
\]
The corresponding identity holds for the background potential $A_\infty$.
Since $C_\infty(T)=0$, uniform convergence of $C_s$ and uniform boundedness of $A_s$ allow us to shrink the neighborhood of $T$ so that \[ C_s'\geq \tfrac12 I,\qquad C_\infty'\geq \tfrac12 I \] in the sense of quadratic forms, for all sufficiently large $s$. Integrating this bound from $T-\delta$ to $T$ and
from $T$ to $T+\delta$ gives
\[
C_\infty(T-\delta)\leq-\tfrac\delta2 I,
\qquad
C_\infty(T+\delta)\geq\tfrac\delta2 I.
\]
By uniform convergence, the endpoint matrices
$C_s(T-\delta)$ and $C_s(T+\delta)$ are respectively negative
and positive definite for sufficiently large $s$.

Let $\lambda_{s,1}(U)\leq\lambda_{s,2}(U)$ be the ordered
eigenvalues of $C_s(U)$. Integrating $C_s'\geq I/2$ and using
the min--max principle gives, for $U_2>U_1$,
\[
\lambda_{s,j}(U_2)\geq
\lambda_{s,j}(U_1)+\frac{U_2-U_1}{2},
\qquad j=1,2.
\]
Together with the definiteness of the endpoint matrices,
this implies that each eigenvalue has exactly one zero,
denoted by $\tau_{s,j}$. Since $J_s'$ is invertible,
$\dim\ker C_s=\dim\ker J_s$. Thus these are precisely the
conjugate times, counting coincident zeros with multiplicity two. Unlike a determinant, which records only the product of the eigenvalues, the symmetric-matrix representation retains the individual crossings even if the two eigenvalues coincide.
The larger eigenvalue crosses zero no later than the smaller
one, so $T_{s,1}=\tau_{s,2}$ and $T_{s,2}=\tau_{s,1}$.

The first variation at $T$ gives
$C_s(T)=s^{-1}Z(T)D^{-1}+o(s^{-1})$.
By the eigenvalue monotonicity estimate,
\[
|\tau_{s,j}-T|\leq 2|\lambda_{s,j}(T)|
\leq 2\|C_s(T)\|_{\mathrm{op}}=O(s^{-1}),
\qquad j=1,2.
\]
Hence both chronologically ordered conjugate times are within
$O(s^{-1})$ of $T$.
For bounded $z$,
\[
 sC_s(T+z/s)=zI+Z(T)D^{-1}+o(1)
\]
uniformly by the derivative formula. Integrating
\eqref{eq:variation-wronskian} and using $J(T)=J(U_0)=0$ gives
\[
 -D^T Z(T)=\mu\int_{U_0}^{T}J'^T J'\,\dd U.
\]
Let $\eta_1\leq\eta_2$ be the eigenvalues of the symmetric
matrix $Z(T)D^{-1}$. On bounded $z$-intervals, the ordered eigenvalues
of $sC_s(T+z/s)$ converge uniformly to $z+\eta_1$ and $z+\eta_2$,
respectively. By strict monotonicity, their zeros converge to
$-\eta_1$ and $-\eta_2$, respectively. The larger eigenvalue
crosses zero no later than the smaller one. Ordering the conjugate times increasingly yields the limits $-\eta_2\leq-\eta_1$, which are the ordered eigenvalues of $-Z(T)D^{-1}$, as asserted in \eqref{eq:multiple-shift}. This also includes equal limits
or simultaneous crossings.
The integral quadratic form is positive definite since
$J'(U_0)=I$. Combining this with the simple-conjugacy case establishes the sign assertions.
\end{proof}

\begin{corollary}[Profile-driven shift for a flat transverse flow]
\label{cor:profile-focusing}
Under the hypotheses of Theorem~\ref{thm:null-focusing}, assume
$q_0\equiv0$ and let $T$ be a simple background conjugate time. With
$0\ne b\in\ker J(T)$ and $w=Jb$ as in
Theorem~\ref{thm:null-focusing}, the displacement coefficient at order $s^{-2}$ is given by
\begin{equation}\label{eq:profile-focus}
 \lim_{s\to\infty}s^2(T_{s,1}-T)
 =-\frac{\Gamma(0)}4
  \frac{\int_{U_0}^{T} M_u^\infty(U)|w(U)|^2\,\dd U}{|w'(T)|^2}.
\end{equation}
Here $M_u^\infty(U)=\int u_0(U,x)\,\dd x$ and
$\Gamma(0)=1/(4\pi d)$.
\end{corollary}
\begin{proof}
By uniqueness of the transverse evolution equation, $q\equiv0$, so $a=d$, the transverse curvature is zero,
the screen basis is constant in the transverse coordinates,
and the profile mass is conserved. The Hessian Gaussian limit in
Theorem B(iii) and boundedness of the trajectory imply, uniformly
on the compact $U$-interval,
\[
 A_s=A_{\infty}+\tfrac d2\partial_x^2u(s,U,x_s)
     =A_{\infty}-s^{-2}\tfrac{\Gamma(0)}4 M_u^\infty(U)I+o(s^{-2}).
\]
To obtain the second-order variation, put $D_{s,2}=s^2(J_s-J)$.
Then
\[
D_{s,2}''=A_sD_{s,2}+s^2(A_s-A_\infty)J,
\qquad D_{s,2}(U_0)=D_{s,2}'(U_0)=0.
\]
By the preceding potential expansion, the forcing converges
uniformly on the compact $U$-interval. Applying Gr\"onwall's inequality to the associated first-order system, as in the proof of the first variation in Theorem~\ref{thm:null-focusing}, yields
\[
J_s=J+s^{-2}Z_2+o_{C^1}(s^{-2}),
\]
where $Z_2$ solves
\[
Z_2''=A_\infty Z_2-\frac{\Gamma(0)}4 M_u^\infty(U)J,
\qquad Z_2(U_0)=Z_2'(U_0)=0.
\]
Applying the simple-zero argument from the proof of Theorem~\ref{thm:null-focusing} at scale $s^2$ then yields
\[
\lim_{s\to\infty}s^2(T_{s,1}-T)
=-\frac{w'(T)^TZ_2(T)b}{|w'(T)|^2}.
\]
Writing $w=Jb$ and $z_2=Z_2b$, symmetry of $A_\infty$ gives
\[
(w^Tz_2'-w'^Tz_2)'
=-\frac{\Gamma(0)}4 M_u^\infty(U)|w|^2.
\]
Integration from $U_0$ to $T$, using the initial conditions
and $w(T)=0$, yields
\[
-w'(T)^TZ_2(T)b
=-\frac{\Gamma(0)}4
\int_{U_0}^T M_u^\infty(U)|w|^2\,\dd U.
\]
This proves \eqref{eq:profile-focus}.
\end{proof}

\begin{remark}[A constant-background test]
If $A_{\infty}=\operatorname{diag}(-\omega^2,\omega^2)$ with $\omega>0$,
then the first positive conjugate interval is $T-U_0=\pi/\omega$.
Taking $w=(\sin(\omega(U-U_0))/\omega,0)^T$ in
\eqref{eq:simple-shift} gives displacement coefficient
$\mu\pi/(2\omega)$, in agreement with replacing $\omega$ by
$\omega\sqrt{1-\mu/s}$ to first order. This example tests
the sign in the general formula. The theorem is conditional
on a reference conjugate point and makes no assertion of a
universal focusing time, a null energy condition, or an invariant
comparison under changing the affine normalization. The case $M_q=0$ with $q_0\not\equiv0$ is not covered by the second-order asymptotics of Corollary~\ref{cor:profile-focusing}. Its analysis may require higher spatial moments and refined asymptotic expansions.
\end{remark}

\appendix
\numberwithin{equation}{section}
\renewcommand{\theHequation}{appendix.\Alph{section}.\arabic{equation}}

\section{Higher-order coefficient regularity}\label{app:coefficient}

\subsection{Closed-slab Schauder induction}\label{app:coeff-induction}
\begin{proof}[Proof of Lemma~\ref{lem:coeffregularity}]
Write $m=k-2\ge2$. We first establish the closed-slab estimate
\[
 \partial_x^\beta\phi\in C_b^{1+\alpha/2,2+\alpha}(Q_T),\qquad |\beta|\le m-2.
\]
For $|\beta|=0$ this is Proposition~\ref{prop:global-phi}. By induction let $1\le j\le m-2$, and assume that the assertion holds through order $j-1$.

\noindent We take $|\beta|=j-1$. For positive times, differentiating the scalar equation gives
\[
  (\partial_s-a\lap)\partial_x^\beta\phi=f_\beta
  :=\sum_{0<\gamma\le\beta}\binom\beta\gamma
       \partial_x^\gamma a\,\lap \partial_x^{\beta-\gamma}\phi,
\]
with $f_0=0$. For a translation $\tau_h$ by $he_i$ and $\delta_h=(\tau_h-I)/h$, the differentiated equation gives
\[
 (\partial_s-(\tau_h a)\lap)\delta_h \partial_x^\beta\phi
 =\delta_h f_\beta+(\delta_h a)\lap \partial_x^\beta\phi.
\]

This follows since $\delta_h(FG)=(\tau_h F)\delta_hG+(\delta_h F)G$. The induction hypothesis supplies parabolic $C_b^{\alpha/2,\alpha}$ bounds for all spatial derivatives of $\phi$ through order $j+1$, and the chain rule supplies the same bounds for the needed derivatives of $a$. In $\delta_h f_\beta$, the coefficient derivative orders are at most $|\gamma|+1\leq j$ and the solution derivative orders at most $|\beta|-|\gamma|+3\leq j+1$. The extra term $(\delta_h a)\Delta_0\partial_x^\beta\phi$ has derivative orders $1$ and $j+1$. The spatial and temporal product estimate $[FG]_\alpha\leq\|F\|_\infty[G]_\alpha+\|G\|_\infty[F]_\alpha$ controls the corresponding H\"older seminorms (with exponent $\alpha/2$ in time). The integral formula $\delta_h g=\int_0^1\partial_i g(x+\theta he_i)\,d\theta$ preserves these bounds. Since $|\beta|=j-1$, the integral representation
of the difference quotient, $\delta_h\partial_x^\beta\phi_0(x)=\int_0^1\partial_x^{\beta+e_i}\phi_0(x+\theta he_i)\,\dd\theta$, and translation invariance of the H\"older norm yield
\[
\begin{aligned}
\|\delta_h \partial_x^\beta\phi_0\|_{C_b^{2+\alpha}}
&\leq
\|\partial_i \partial_x^\beta\phi_0\|_{C_b^{2+\alpha}}\\
&\leq C\|\phi_0\|_{C_b^{j+2+\alpha}}\\
&\leq C\|\phi_0\|_{C_b^{m+\alpha}},
\end{aligned}
\]
where the last inequality follows from $j+2\leq m$.
The bound is uniform in $h$.
The nonzero-trace version of the linear Schauder estimate used in
\eqref{eq:phi-reference-schauder}, now for the translated coefficient
$\tau_h a$, takes the form
\[
  \|p\|_{C_b^{1+\alpha/2,2+\alpha}(Q_{T'})}
  \le C_{T'}\bigl(
       \|(\partial_s-(\tau_h a)\lap)p\|_{C_b^{\alpha/2,\alpha}(Q_{T'})}
       +\|p(0)\|_{C_b^{2+\alpha}}\bigr).
\]
Here $0<T'\le T$ is chosen sufficiently small and the constant is independent
of $h$ because translations preserve the coefficient bounds and ellipticity.
For each fixed $h\neq0$, the induction hypothesis gives \(\delta_h \partial_x^\beta\phi
\in C_b^{1+\alpha/2,2+\alpha}(Q_T).\)
The Schauder estimate bounds the norm on $Q_{T'}$ independently of $h$.
By local compactness and a diagonal subsequence argument, along a subsequence
the difference quotients converge locally in
$C^{1+\alpha'/2,2+\alpha'}$ for every $0<\alpha'<\alpha$, including at $s=0$.

Since
\[
\delta_h \partial_x^\beta\phi
\longrightarrow \partial_x^{\beta+e_i}\phi
\quad\text{in }\mathcal D'((0,T')\times\R^2),
\]
the limit is uniquely identified. Indeed, for a test function $\eta$ compactly supported in the interior, the difference-quotient integration by parts gives $\int (\delta_h\partial_x^\beta\phi)\eta=-\int\partial_x^\beta\phi\,\delta_{-h}\eta$, which converges to $-\int\partial_x^\beta\phi\,\partial_i\eta$.
We pass to the limit in the uniform Hölder bounds and get \(\partial_x^{\beta+e_i}\phi
\in C_b^{1+\alpha/2,2+\alpha}(Q_{T'}),\)
with initial trace $\partial_x^{\beta+e_i}\phi_0$ by local convergence at $s=0$. The smaller exponent is used only for compactness; the original uniform seminorm bounds pass to the limit pointwise.
The regularity on $Q_{T'}$ extends to $Q_T$ by the positive-time bounds of
Proposition~\ref{prop:global-phi} and the differentiated equation on
$[T'/2,T]\times\R^2$. The two time slabs overlap; the global parabolic
H\"older bounds follow by combining their bounds (splitting an interval
across the overlap when necessary). This completes the induction step.
A finite number of induction steps suffices, if necessary we may shorten
the initial slab at each step. For $m=2$ no induction step is needed, since
this is exactly the regularity we have already obtained in the scalar
global existence proposition.

\subsection{Gain of one additional spatial derivative for positive time}\label{app:coeff-time}

The closed-slab Schauder estimates of Section~\ref{app:coeff-induction} imply that $\partial_x^m\phi$ is uniformly parabolically $\alpha$-H\"older continuous. For $v=\partial_x^\beta\phi$ with $|\beta|=m-1$, choose $i$ with $\beta_i\geq1$ and write $v=\partial_i w$, where $w=\partial_x^{\beta-e_i}\phi\in C_b^{1+\alpha/2,2+\alpha}(Q_T)$.

We establish the time H\"older exponent $(1+\alpha)/2$ for $v$ using the centered difference quotient
\[
 C_hw(s,x)=\frac{w(s,x+he_i)-w(s,x-he_i)}{2h}.
\]
Taylor's formula gives, for $r\in[-h,h]$,
\[
 \partial_iw(s,x+re_i)=\partial_iw(s,x)+r\partial_{ii}w(s,x)+E(s,x,r),
\]
where $|E(s,x,r)|\leq [\partial_{ii}w(s)]_\alpha |r|^{1+\alpha}/(1+\alpha)$. Averaging over $[-h,h]$ cancels the odd linear term and yields
\[
 |C_hw-\partial_iw|\leq
 \frac{[\partial_{ii}w]_\alpha}{(1+\alpha)(2+\alpha)}h^{1+\alpha}.
\]
For $d=|t-s|$ the spatial $\alpha$-H\"older continuity of $\partial_s w$ also gives
\begin{align*}
 |C_hw(t,x)-C_hw(s,x)|
 &\leq \frac{1}{2h}\int_{\min(s,t)}^{\max(s,t)}
 |\partial_s w(\tau,x+he_i)-\partial_s w(\tau,x-he_i)|\,\dd\tau\\
 &\leq C d h^{\alpha-1}.
\end{align*}
Combining the two estimates gives
\[
 |v(t,x)-v(s,x)|\leq C(h^{1+\alpha}+d h^{\alpha-1}).
\]
For $0<d\leq1$, choosing $h=\sqrt d$ balances both terms at $d^{(1+\alpha)/2}$. For $d>1$, boundedness of $v$ gives $|v(t,x)-v(s,x)|\leq 2\|v\|_\infty d^{(1+\alpha)/2}$. Thus
\[
 [v]_{C_s^{(1+\alpha)/2}L_x^\infty}\leq C_T.
\]
This applies also when $m=2$, with $w=\phi$. On $s>0$ the differentiated equation is $\partial_s v-a\lap v=f$ with $f$ bounded in $C_b^{\alpha/2,\alpha}$: the largest solution derivative in the formula for $f_\beta$ has order $m$.

\subsection{Backward-cylinder estimates}\label{app:coeff-cylinder}

Fix $x$ and take $s>0$ sufficiently small. Set $R=\sqrt{s}/4$ and consider
\[
 Q_{2R}(s,x)=(s-4R^2,s]\times B_{2R}(x).
\]
Since $s-4R^2=3s/4>0$, this cylinder lies strictly in positive time. Subtract the time-independent affine function
\[
 \ell(y)=v(s,x)+\nabla_0v(s,x)\cdot(y-x).
\]
By the fundamental theorem of calculus,
\begin{align*}
 v(s,y)-\ell(y)
 &=\int_0^1[\nabla_0v(s,x+\theta(y-x))-\nabla_0v(s,x)]\cdot(y-x)\,\dd\theta,\\
 |v(s,y)-\ell(y)|
 &\leq [\nabla_0v(s)]_\alpha |y-x|^{1+\alpha}/(1+\alpha).
\end{align*}
Together with the temporal estimate just established, this yields on $Q_{2R}(s,x)$
\begin{align*}
 |v(t,y)-\ell(y)|
 &\leq |v(t,y)-v(s,y)|+|v(s,y)-\ell(y)|\\
 &\leq C(|t-s|^{(1+\alpha)/2}+|y-x|^{1+\alpha})
 \leq CR^{1+\alpha}.
\end{align*}
Since $\partial_t\ell=\Delta_0\ell=0$, subtraction leaves the forcing unchanged. Set $z(\tau,\eta)=(v-\ell)(s+R^2\tau,x+R\eta)$ on $Q_2=(-4,0]\times B_2$. The chain rule gives
\[
 \partial_\tau z=R^2\partial_t v,\qquad
 \partial_\eta z=R(\partial_yv-\partial_y\ell),\qquad
 \partial_\eta^2z=R^2\partial_y^2v.
\]
Thus $\partial_\tau z-\widetilde a\Delta_\eta z=R^2\widetilde f$, with the tildes denoting the rescaled functions. Ellipticity is unchanged. For a function composed with this scaling the supremum is unchanged or smaller, while the spatial $\alpha$ and temporal $\alpha/2$ seminorms acquire a factor $R^\alpha$. Hence for $R\leq1$ the rescaled coefficient has uniformly bounded $C^{\alpha/2,\alpha}$ norm and $\|R^2\widetilde f\|_{C^{\alpha/2,\alpha}}\leq CR^2$. Smoothness on the positive-time cylinder provides the a priori regularity for the interior Schauder estimate \cite[Theorem~5, (2.112)]{Picard2019} (cf.~\cite[Theorem~4.9]{Lieberman1996}), giving
\[
 |\partial_x^2v(s,x)|=R^{-2}|\partial_\eta^2z(0,0)|
 \leq CR^{-2}(R^{1+\alpha}+R^2)
 \leq C(1+s^{-(1-\alpha)/2}).
\]
For times bounded away from zero the same estimate follows from Proposition~\ref{prop:global-phi}.

\subsection{Coefficient estimate and time integrability}\label{app:coeff-integrability}

Taking $|\beta|=m-1$ controls every derivative of order $m+1$, uniformly in $x$. For each multi-index $\nu$ of order $m+1$, repeated differentiation of $a=e^{-2\phi}$ yields
$\partial_x^\nu a=-2a\partial_x^\nu\phi$ plus a finite sum of products of $a$ and positive-order derivatives of $\phi$ of order at most $m$, with total order $m+1$. These products are bounded by the closed-slab estimates. Consequently
\[
 \|a(s)\|_{W^{m+1,\infty}}\leq C_T(1+s^{-(1-\alpha)/2}).
\]
For $0<\varepsilon<T$,
\[
 \int_\varepsilon^T s^{\alpha-1}\,\dd s
 =\frac{T^\alpha-\varepsilon^\alpha}{\alpha}
 \longrightarrow \frac{T^\alpha}{\alpha}.
\]
Using $(1+b)^2\leq2(1+b^2)$ gives
\[
 \int_0^T\|a(s)\|_{W^{m+1,\infty}}^2\,\dd s
 \leq 2C_T^2(T+T^\alpha/\alpha).
\]
On every compact strip $[\varepsilon,T]$ the equation and the higher spatial bounds control $\partial_s\partial_x^\nu a$ uniformly, hence the map into $W^{m+1,\infty}$ is norm continuous. A countable union of such strips gives strong measurability on $(0,T]$. The closed-slab H\"older bounds give continuity into $W^{m,\infty}$ up to $s=0$. This proves \eqref{step6:eq:coeffhigher} without assuming boundedness of $\partial_x^{m+1}a$ at the initial time.

\begin{remark}
Since $W^{m+1,\infty}$ is not separable, strong measurability of this particular coefficient must be justified. The positive-time norm continuity provides this; together with the integral estimate it yields the asserted Bochner regularity.
\end{remark}

\proofparagraph{Application to the linear derivative gain.}

The pointwise estimate is an upper bound. For the final linear derivative-gain step, set $A=\partial_x^{k-1}a$ and let $G\in C([0,T];X_0)$ be a lower-order factor. The required multiplier estimate is
\begin{align*}
 \|AG\|_{L^2(0,T;X_0)}^2
 &\le\int_0^T\|A(s)\|_\infty^2\|G(s)\|_{X_0}^2\,ds\\
 &\le\sup_{0\le s\le T}\|G(s)\|_{X_0}^2
       \int_0^T\|A(s)\|_\infty^2\,ds.
\end{align*}
In the derivative-gain argument of Appendix~\ref{app:linear-quotients}, Lemma~\ref{lem:parabolic-trace} provides the required boundedness of the lower-order factor in $X_0$. In particular, when $j=k-1\geq2$ and all derivatives fall on $a$, we use $v\in C([0,T];X_j)$ to control $\Delta_0v$. The case $k=2$ uses the boundedness of $\nabla_0a$. Thus square integrability in time of the highest coefficient derivative suffices. Uniform ellipticity by itself does not provide this estimate.
\end{proof}

\section{Linear parabolic theory}\label{app:linear}

\subsection{Parabolic trace and energy identity}\label{app:trace}
\begin{proof}[Proof of Lemma~\ref{lem:parabolic-trace}]
For the general Hilbert-space trace framework see
\cite[Ch.~1]{LionsMagenes}. We give a direct Fourier proof here.
Let $z$ belong to the space on the left of
\eqref{step6:eq:trace}. We cannot yet differentiate $\norm z_{X_j}^2$
directly using the ordinary $X_j$ inner product, since
$\partial_s z$ is only known to belong to $L^2(0,T;X_{j-1})$
and need not belong to $L^2(0,T;X_j)$.

\emph{(a) Fourier truncation.}
Define $P_n$ by $\widehat{P_nf}=\mathbf1_{|\xi|\leq n}\widehat f$ (Fourier
transform only in $x$) and set $z_n=P_nz$. Since $\mu(\xi)=1+|\xi|^2$,
\[
  \norm{P_nf}_{X_j}^2
  =\int_{|\xi|\leq n}\mu^j\norm{\widehat f}_Y^2\dd\xi
  \leq (1+n^2)\norm f_{X_{j-1}}^2.
\]
The multiplier is independent of time, so $\partial_s z_n=P_n\partial_s z$ in the
distributional sense. For fixed $n$, the preceding bound implies
$z_n\in H^1(0,T;X_j)$. The ordinary Hilbert-valued Sobolev embedding
in time therefore gives $z_n\in C([0,T];X_j)$.

\emph{(b) An estimate independent of $n$.}
Differentiating the squared $X_j$ norm of $z_n$ gives, for a.e. $s$,
\begin{align*}
  \frac{\dd}{\dd s}\norm{z_n}_{X_j}^2
  &=2\operatorname{Re}\int_{\R^2} \mu^j
          (\widehat{\partial_s z_n},\widehat z_n)_Y\,\dd\xi,\\
  \left|\frac{\dd}{\dd s}\norm{z_n}_{X_j}^2\right|
  &\leq 2\norm{\partial_s z_n}_{X_{j-1}}\norm{z_n}_{X_{j+1}}.
\end{align*}
Indeed, we factor $\mu^j=\mu^{(j-1)/2}\mu^{(j+1)/2}$ and apply the Cauchy--Schwarz inequality first in $Y$ and then in $\xi$. In this way, we transfer one spatial derivative from the time-derivative factor to the solution factor without introducing a frequency-dependent constant.

Since $z_n\in H^1(0,T;X_j)$, the function
$s\mapsto \norm{z_n(s)}_{X_j}^2$ is absolutely
continuous. Hence, for any $s,t\in[0,T]$, the
fundamental theorem of calculus gives
\[
  \norm{z_n(s)}_{X_j}^2
  -\norm{z_n(t)}_{X_j}^2
  =
  \int_t^s
  \frac{\dd}{\dd\tau}
  \norm{z_n(\tau)}_{X_j}^2\,\dd\tau.
\]
Taking the absolute value of the difference and using
the preceding differential estimate, we obtain
\begin{align*}
  &\left|
    \norm{z_n(s)}_{X_j}^2
    -\norm{z_n(t)}_{X_j}^2
  \right|\\
  &\quad\leq
  2\int_{\min\{s,t\}}^{\max\{s,t\}}
  \norm{\partial_\tau z_n(\tau)}_{X_{j-1}}
  \norm{z_n(\tau)}_{X_{j+1}}\,\dd\tau\\
  &\quad\leq
  2\int_0^T
  \norm{\partial_\tau z_n(\tau)}_{X_{j-1}}
  \norm{z_n(\tau)}_{X_{j+1}}\,\dd\tau\\
  &\quad\leq
  2\norm{\partial_s z_n}_{L^2(0,T;X_{j-1})}
   \norm{z_n}_{L^2(0,T;X_{j+1})},
\end{align*}
where the last inequality follows from the
Cauchy--Schwarz inequality in time. Consequently,
\[
  \norm{z_n(s)}_{X_j}^2
  \leq
  \norm{z_n(t)}_{X_j}^2
  +2\norm{\partial_s z_n}_{L^2(0,T;X_{j-1})}
    \norm{z_n}_{L^2(0,T;X_{j+1})}.
\]
To avoid presupposing a bound on the initial trace, we average this inequality in $t$ over $(0,T)$ and take the supremum in $s$. This gives
\[
  \norm{z_n}_{C([0,T];X_j)}^2
  \leq T^{-1}\norm{z_n}_{L^2(0,T;X_j)}^2+
       2\norm{\partial_s z_n}_{L^2(0,T;X_{j-1})}\norm{z_n}_{L^2(0,T;X_{j+1})}.
\]

\emph{(c) Passage to the limit.}
The same estimate holds for $d=z_n-z_m$. The Fourier tails satisfy
\[
  \norm{z-z_n}_{L^2(0,T;X_{j+1})}^2
  =\int_0^T\int_{|\xi|>n}\mu^{j+1}\norm{\widehat z}_Y^2\dd\xi\dd s
  \longrightarrow0
\]
by integrability and dominated convergence. Similarly,
$\partial_s z_n\to\partial_s z$ in $L^2(0,T;X_{j-1})$. Since
$X_{j+1}\hookrightarrow X_j$, each factor on the right-hand side of
the estimate for $d$ tends to zero as $n,m\to\infty$. Hence
$(z_n)$ is a Cauchy sequence in the Banach space $C([0,T];X_j)$. Its uniform limit
$\widetilde z\in C([0,T];X_j)$ equals $z$ a.e., by uniqueness of the limit in
$L^2(0,T;X_j)$. This representative is unique because two continuous functions that
equal $z$ a.e. must coincide everywhere. We identify $z$ with this
continuous representative.
Passing to the limit also gives
\[
  \norm z_{C([0,T];X_j)}^2\leq T^{-1}\norm z_{L^2(0,T;X_j)}^2+
       2\norm{\partial_s z}_{L^2(0,T;X_{j-1})}\norm z_{L^2(0,T;X_{j+1})}.
\]
In particular, evaluation at $s=0$ is continuous. The same approximation
justifies the integrated energy identity: for all $s,t\in[0,T]$,
\[
  \norm{z(s)}_{X_j}^2-\norm{z(t)}_{X_j}^2
  =2\operatorname{Re}\int_t^s
       \int_{\R^2}\mu^j(\widehat{\partial_s z},\widehat z)_Y\,\dd\xi\dd\tau .
\]
The Fourier pairing on the right is well-defined by the same weighted
Cauchy--Schwarz estimate, and the integrated truncated pairings converge
by the two strong $L^2$ convergences above. In particular, the squared
norm is absolutely continuous, and differentiation of the integrated
identity yields the stated energy identity for a.e. $s$.
\end{proof}

\subsection{Zero-trace solvability -- the a priori estimate}\label{app:linear-estimate}
\begin{proof}[Proof of Lemma~\ref{lem:linear-profile}]
We use Lemma~\ref{lem:parabolic-trace} for time
continuity and energy identities throughout the proof.
Set \(\mathbb E(T)=H^1(0,T;X_0)\cap L^2(0,T;X_2).\)
We equip $\mathbb E(T)$ with the Hilbert intersection norm
\[
  \norm{v}_{\mathbb E(T)}^2
  =\norm{v}_{H^1(0,T;X_0)}^2+\norm{v}_{L^2(0,T;X_2)}^2.
\]
The intersection is complete since both constituent spaces embed
continuously into $L^2(0,T;X_0)$.
By Lemma~\ref{lem:parabolic-trace} with $j=1$,
we have the continuous embedding
\[
\mathbb E(T)\hookrightarrow C([0,T];X_1).
\]
In particular, the trace operator
\[
\operatorname{Tr}_0:\mathbb E(T)\longrightarrow X_1,
\qquad v\longmapsto v(0),
\]
is well-defined and linear. Moreover, the trace estimate yields
\[
\|\operatorname{Tr}_0 v\|_{X_1}
=\|v(0)\|_{X_1}
\leq \sup_{s\in[0,T]}\|v(s)\|_{X_1}
\leq C_T\|v\|_{\mathbb E(T)}.
\]
Thus $\operatorname{Tr}_0$ is bounded and linear.
Consequently, the space
\[
\begin{aligned}
\mathbb E_0(T)&=\{v\in\mathbb E(T):v(0)=0\text{ in }X_1\}\\
&=\ker(\operatorname{Tr}_0)
\end{aligned}
\]
is a closed linear subspace of the Banach space $\mathbb E(T)$
and hence itself a Banach space.

Since $a,B,c$ are bounded, the definition of $P$ and the
continuous inclusions $X_2\hookrightarrow X_1\hookrightarrow X_0$
give a bounded linear map
\[
  P:\mathbb E_0(T)\longrightarrow L^2(0,T;X_0).
\]
We will show that
$P:\mathbb E_0(T)\to L^2(0,T;X_0)$ is a bounded isomorphism, which is the functional-analytic formulation of proving existence, uniqueness and stability of solutions to our linear parabolic PDE.

For any $v\in\mathbb E_0(T)$, write $F=Pv$ and
$G=B\cdot\nabla_xv+cv+F$. Then $\partial_s v=a\lap v+G$.
Test this identity in $X_0$ against $v-\lap v$, which lies in $L^2(0,T;X_0)$.
Since $v\in L^2(0,T;X_2)$, we have
$v-\Delta_0v\in L^2(0,T;X_0)$.
Moreover, $\partial_s v\in L^2(0,T;X_0)$.
Thus, the scalar product
$(\partial_s v,v-\Delta_0v)_{X_0}$
is well-defined for almost every $s\in(0,T)$.

By Lemma~\ref{lem:parabolic-trace} with $j=1$,
the map $s\mapsto\|v(s)\|_{X_1}^2$ is absolutely
continuous, and its energy identity yields
\[
\begin{aligned}
\frac12\frac{\mathrm d}{\mathrm ds}\|v(s)\|_{X_1}^2
&=\operatorname{Re}(\partial_s v,(I-\Delta_0)v)_{X_0}\\
&=\operatorname{Re}(\partial_s v,v-\Delta_0v)_{X_0}
\end{aligned}
\]
for almost every $s\in(0,T)$.

Because $a$ is scalar, positive and independent of $U$, this yields
\[
  \tfrac12\frac{\dd}{\dd s}\norm v_{X_1}^2+
     \int_{\R^2}a\norm{\lap v}_Y^2\dd x
  =\operatorname{Re}(a\lap v,v)_{X_0}
   +\operatorname{Re}(G,v-\lap v)_{X_0}.
\]
The second-order term on the left is at least
$\lambda_0\norm{\lap v}_{X_0}^2$. No derivative of $a$ is needed:
we have not integrated the term $a\lap v$ by parts. With
$M_B=\norm B_\infty$, $M_c=\norm c_\infty$, Cauchy--Schwarz and
Young's inequality give
\begin{align*}
  \norm G_{X_0}^2&\leq 3M_B^2\norm{\nabla_xv}_{X_0}^2
              +3M_c^2\norm v_{X_0}^2+3\norm F_{X_0}^2,\\
  |(a\lap v,v)_{X_0}|&\leq \tfrac{\lambda_0}{4}\norm{\lap v}_{X_0}^2
                   +\tfrac{\Lambda_0^2}{\lambda_0}\norm v_{X_0}^2,\\
  |(G,v)_{X_0}|&\leq \tfrac12\norm G_{X_0}^2+\tfrac12\norm v_{X_0}^2,\\
  |(G,\lap v)_{X_0}|&\leq \tfrac{\lambda_0}{4}\norm{\lap v}_{X_0}^2
                    +\lambda_0^{-1}\norm G_{X_0}^2.
\end{align*}
Absorbing the two terms containing $\lambda_0/4$ into the left-hand
side, and writing $\mathcal E(s)=\norm{v(s)}_{X_1}^2$, we obtain
\[
  \mathcal E'(s)+\lambda_0\norm{\lap v(s)}_{X_0}^2
    \leq C(\mathcal E(s)+\norm{F(s)}_{X_0}^2).
\]
Since $v\in \mathbb E_0(T)$, we have
$\mathcal E(0)=\|v(0)\|_{X_1}^2=0$.
Dropping the nonnegative Laplacian term in the
differential inequality and applying Gr\"onwall's inequality,
we obtain
\[
\mathcal E(s)\leq C\int_0^s e^{C(s-t)}
\|F(t)\|_{X_0}^2\,\mathrm dt.
\]
Consequently, \(\sup_{0\leq s\leq T}\mathcal E(s)
\leq C_T\|F\|_{L^2(0,T;X_0)}^2.\)

Integrating the full differential inequality over $(0,T)$
and using $\mathcal E(0)=0$ yields, for some $\kappa>0$,
\[
\begin{aligned}
\mathcal E(T)+\kappa\int_0^T\|\Delta_0v(s)\|_{X_0}^2\,\mathrm ds
&\leq C\int_0^T \mathcal E(s)\,\mathrm ds\\
&\quad+C\|F\|_{L^2(0,T;X_0)}^2.
\end{aligned}
\]
Since $\mathcal E(T)\geq0$ and
\[
\int_0^T \mathcal E(s)\,\mathrm ds
\leq T\sup_{0\leq s\leq T}\mathcal E(s)
\leq C_T\|F\|_{L^2(0,T;X_0)}^2,
\]
we conclude that
\[
\|\Delta_0v\|_{L^2(0,T;X_0)}^2
\leq C_T\|F\|_{L^2(0,T;X_0)}^2.
\]

\noindent By Plancherel's identity and the expansion
$(1+|\xi|^2)^2=1+2|\xi|^2+|\xi|^4$, we have
\[
\|v\|_{X_2}^2
=\|v\|_{X_0}^2
+2\|\nabla_xv\|_{X_0}^2
+\|\Delta_0v\|_{X_0}^2.
\]
Integrating in time and using the preceding estimates gives
\[
\begin{aligned}
\|v\|_{L^2(0,T;X_2)}^2
&\leq 2T\sup_{0\leq s\leq T}\|v(s)\|_{X_1}^2\\
&\quad+\|\Delta_0v\|_{L^2(0,T;X_0)}^2\\
&\leq C_T\|F\|_{L^2(0,T;X_0)}^2.
\end{aligned}
\]

\noindent Finally, using $\partial_s v=a\Delta_0v+G$,
the boundedness of $a$ and the estimate for $G$, we obtain
\[
\begin{aligned}
\|\partial_s v\|_{L^2(0,T;X_0)}^2
&\leq 2\Lambda_0^2\|\Delta_0v\|_{L^2(0,T;X_0)}^2
+2\|G\|_{L^2(0,T;X_0)}^2\\
&\leq C\bigl(
\|\Delta_0v\|_{L^2(0,T;X_0)}^2
+\|v\|_{L^2(0,T;X_1)}^2
+\|F\|_{L^2(0,T;X_0)}^2
\bigr)\\
&\leq C_T\|F\|_{L^2(0,T;X_0)}^2.
\end{aligned}
\]

\noindent Combining these estimates with the definition
\[
\|v\|_{\mathbb E(T)}^2
=\|v\|_{L^2(0,T;X_0)}^2
+\|\partial_s v\|_{L^2(0,T;X_0)}^2
+\|v\|_{L^2(0,T;X_2)}^2,
\]
taking square roots and recalling that $F=Pv$,
we obtain the desired a priori estimate

\begin{equation}\label{step6:eq:direct}
  \norm v_{\mathbb E(T)}\leq C_T\norm{Pv}_{L^2(0,T;X_0)},
  \qquad v\in\mathbb E_0(T).
\end{equation}
This implies injectivity, and continuous dependence whenever solutions
exist. Indeed, if $Pv=0$, then
\[
\|v\|_{\mathbb E(T)}\leq0,
\]
so $v=0$. It does not yet imply existence for arbitrary $F$.

\subsection{Zero-trace solvability -- existence by continuity}\label{app:linear-continuity}
We connect $P$ to the heat operator by introducing
\[
  P_\theta=\partial_s-[(1-\theta)+\theta a]\lap
            -\theta B\cdot\nabla_x-\theta c,\qquad 0\leq\theta\leq1.
\]
Writing
\[
a_\theta=(1-\theta)+\theta a,\qquad
B_\theta=\theta B,\qquad c_\theta=\theta c,
\]
we have, uniformly for $\theta\in[0,1]$, \(0<\min\{1,\lambda_0\}
\leq a_\theta
\leq\max\{1,\Lambda_0\},\)
and
\[
\|B_\theta\|_\infty\leq\|B\|_\infty,
\qquad
\|c_\theta\|_\infty\leq\|c\|_\infty.
\]
Since the constants in the preceding energy estimates
depend only on $T$, the ellipticity bounds and the
$L^\infty$-bounds of the coefficients, the same argument
applies to every $P_\theta$ with a uniform constant.
Consequently, \eqref{step6:eq:direct} yields
\[
\|v\|_{\mathbb E(T)}
\leq C_T\|P_\theta v\|_{L^2(0,T;X_0)},
\qquad v\in \mathbb E_0(T),
\]
where $C_T$ is independent of $\theta\in[0,1]$.

\noindent For $\theta=0$ the zero-trace heat equation has the Fourier representation
\[
  \widehat v(s,\xi)=\int_0^s
      e^{-(s-t)|\xi|^2}\widehat F(t,\xi)\dd t.
\]

For each fixed $\xi$, extend $\widehat F(\cdot,\xi)$ by zero outside $(0,T)$ and set
\[
 K_\xi(s)=e^{-s|\xi|^2}\mathbf 1_{(0,T)}(s).
\]
Then $\widehat v=K_\xi*\widehat F$ on $(0,T)$, and
\[
 \|K_\xi\|_{L^1(\mathbb R)}\leq T,
 \qquad
 \||\xi|^2K_\xi\|_{L^1(\mathbb R)}
 =1-e^{-T|\xi|^2}\leq1.
\]
Young's convolution inequality in time gives
\begin{align*}
 \|\widehat v(\cdot,\xi)\|_{L^2(0,T;Y)}
 &\leq T\|\widehat F(\cdot,\xi)\|_{L^2(0,T;Y)},\\
 \||\xi|^2\widehat v(\cdot,\xi)\|_{L^2(0,T;Y)}
 &\leq\|\widehat F(\cdot,\xi)\|_{L^2(0,T;Y)}.
\end{align*}
Squaring and integrating over $\xi$, then applying Tonelli's theorem and Plancherel's identity in the transverse variables, yields
\begin{align*}
 \|v\|_{L^2(0,T;X_0)}&\leq T\|F\|_{L^2(0,T;X_0)},\\
 \|\Delta_0v\|_{L^2(0,T;X_0)}&\leq\|F\|_{L^2(0,T;X_0)}.
\end{align*}

\noindent The preceding estimates show that
$v,\Delta_0v\in L^2(0,T;X_0)$.
Using the Fourier-based Sobolev norm estimate
\[
\|v\|_{X_2}^2
\leq 2\left(\|v\|_{X_0}^2
+\|\Delta_0v\|_{X_0}^2\right),
\]
we obtain $v\in L^2(0,T;X_2)$.
Furthermore, the Fourier equation
\[
\partial_s\widehat v
=-|\xi|^2\widehat v+\widehat F
\]
implies, after inverse Fourier transformation, \(\partial_s v=\Delta_0v+F
\in L^2(0,T;X_0)\)
in the weak sense. Consequently, \(v\in H^1(0,T;X_0)\cap L^2(0,T;X_2)=\mathbb E(T).\)

To verify the zero initial trace, we use the Fourier
representation together with Minkowski's inequality,
Plancherel's identity and the bound
$e^{-(s-t)|\xi|^2}\leq1$ for $0\leq t\leq s$.
This gives
\[
\begin{aligned}
\|v(s)\|_{X_0}
&\leq\int_0^s
\|e^{-(s-t)|\xi|^2}\widehat F(t)\|_{L^2_\xi(Y)}
\,\mathrm dt\\
&\leq\int_0^s\|F(t)\|_{X_0}\,\mathrm dt\\
&\leq\sqrt{s}\|F\|_{L^2(0,T;X_0)}
\longrightarrow0
\end{aligned}
\]
as $s\downarrow0$.

Since $v\in \mathbb E(T)$, Lemma~\ref{lem:parabolic-trace}
with $j=1$ implies
$v\in C([0,T];X_1)$.
Thus $v(s)\to v(0)$ in $X_1$ and, by the continuous
embedding $X_1\hookrightarrow X_0$, also in $X_0$.
Uniqueness of the limit in $X_0$ therefore gives
$v(0)=0$ in $X_1$, so that $v\in \mathbb E_0(T)$.

Since $F\in L^2(0,T;X_0)$ was arbitrary, this proves
surjectivity of $P_0$.
Injectivity and boundedness of the inverse follow
from the uniform a priori estimate
\eqref{step6:eq:direct}, namely,
\[
\|P_0^{-1}F\|_{\mathbb E(T)}
\leq C_T\|F\|_{L^2(0,T;X_0)}.
\]
Hence $P_0:\mathbb E_0(T)\to L^2(0,T;X_0)$
is a bounded isomorphism.

For $\theta,\eta\in[0,1]$, we have
\[
P_\theta-P_\eta
=-(\theta-\eta)
\left[(a-1)\Delta_0+B\cdot\nabla_x+c\right].
\]
Since the coefficients are bounded, for every $v\in \mathbb E_0(T)$
we obtain
\[
\begin{aligned}
&\|(P_\theta-P_\eta)v\|_{L^2(0,T;X_0)}\\
&\leq|\theta-\eta|\Bigl(
\|a-1\|_\infty\|\Delta_0v\|_{L^2(0,T;X_0)}
\\
&\qquad+\|B\|_\infty\|\nabla_xv\|_{L^2(0,T;X_0)}
+\|c\|_\infty\|v\|_{L^2(0,T;X_0)}
\Bigr)\\
&\leq L|\theta-\eta|\|v\|_{\mathbb E(T)},
\end{aligned}
\]
where $L\geq0$ is independent of $\theta$ and $\eta$.
Consequently,
\[
\|P_\theta-P_\eta\|_{\mathcal L(\mathbb E_0(T),L^2(0,T;X_0))}
\leq L|\theta-\eta|.
\]

Suppose now that $P_\eta$ is invertible.
We may factorise $P_\theta$ as
\[
P_\theta
=P_\eta\left[I+P_\eta^{-1}(P_\theta-P_\eta)\right],
\]
where $I$ denotes the identity operator on $\mathbb E_0(T)$.

Set
\[
A_{\theta,\eta}
:=P_\eta^{-1}(P_\theta-P_\eta)
\in\mathcal L(\mathbb E_0(T),\mathbb E_0(T)).
\]
By the uniform a priori estimate
\eqref{step6:eq:direct}, we have
\[
\|P_\eta^{-1}\|_{\mathcal L(L^2(0,T;X_0),\mathbb E_0(T))}
\leq C_T.
\]
Hence, by submultiplicativity of the operator norm,
\[
\begin{aligned}
\|A_{\theta,\eta}\|
&\leq\|P_\eta^{-1}\|\|P_\theta-P_\eta\|\\
&\leq C_TL|\theta-\eta|.
\end{aligned}
\]
Since $\mathbb E_0(T)$ is a Banach space, the Neumann series
theorem implies that $I+A_{\theta,\eta}$ is invertible
whenever
\[
C_TL|\theta-\eta|<1.
\]
Its inverse is given by the convergent operator series
\[
(I+A_{\theta,\eta})^{-1}
=\sum_{n=0}^{\infty}(-A_{\theta,\eta})^n.
\]
Thus $P_\theta$ is invertible, with \(P_\theta^{-1}
=(I+A_{\theta,\eta})^{-1}P_\eta^{-1}.\)

The constants $C_T$ and $L$ are independent of $\eta$.
Therefore, invertibility can be transferred from
$P_\eta$ to $P_\theta$ whenever
\[
|\theta-\eta|<\delta,
\qquad
\delta:=\frac{1}{1+C_TL}.
\]

Choose a finite partition
\[
0=\theta_0<\theta_1<\cdots<\theta_N=1
\]
with \(\max_{0\leq i<N}(\theta_{i+1}-\theta_i)<\delta.\)
Since $P_{\theta_0}=P_0$ is invertible, successive
application of the preceding perturbation argument
shows that $P_{\theta_i}$ is invertible for every
$i=1,\ldots,N$.

In particular, $P_{\theta_N}=P_1=P$ is invertible.
Together with the boundedness of $P$ and the a priori
estimate \eqref{step6:eq:direct}, this proves that
\[
P:\mathbb E_0(T)\longrightarrow L^2(0,T;X_0)
\]
is a bounded isomorphism.

\subsection{Lifting the nonzero initial datum}\label{app:linear-lift}
We set $w=e^{-s(1-\lap)}u_0$, so that $w(0)=u_0$ and \[ \widehat w(s,\xi) =e^{-s\mu(\xi)}\widehat u_0(\xi). \] Applying Plancherel's and Tonelli's theorems, we obtain
\begin{align*}
  \int_0^T\norm w_{X_{k+1}}^2\dd s
  &=\int_{\R^2}\mu^k\frac{1-e^{-2T\mu}}{2}\norm{\widehat u_0}_Y^2\dd\xi
  \leq\tfrac12\norm{u_0}_{X_k}^2,\\
  \norm{\partial_s w}_{X_{k-1}}&=\norm w_{X_{k+1}}.
\end{align*}
To establish continuity in $X_k$, fix $s_0\in[0,T]$.
By Plancherel's identity,
\[
\begin{aligned}
\|w(s)-w(s_0)\|_{X_k}^2
=\int_{\mathbb R^2}\mu(\xi)^k
&|e^{-s\mu(\xi)}-e^{-s_0\mu(\xi)}|^2\\
&\times\|\widehat u_0(\xi)\|_Y^2\,\mathrm d\xi.
\end{aligned}
\]
The integrand converges pointwise to zero as $s\to s_0$
and is dominated by
$\mu(\xi)^k\|\widehat u_0(\xi)\|_Y^2$,
since both exponential factors take values in $[0,1]$.
This dominating function is integrable because
$u_0\in X_k$.
The dominated convergence theorem therefore yields
$w\in C([0,T];X_k)$, with $w(0)=u_0$ in $X_k$.

\noindent Moreover, since $e^{-2s\mu(\xi)}\leq1$,
\[
\begin{aligned}
\|w(s)\|_{X_k}^2
&=\int_{\mathbb R^2}\mu(\xi)^k e^{-2s\mu(\xi)}
\|\widehat u_0(\xi)\|_Y^2\,\mathrm d\xi\\
&\leq\|u_0\|_{X_k}^2.
\end{aligned}
\]
Taking square roots and the supremum over $s\in[0,T]$
gives
\[
\|w\|_{C([0,T];X_k)}\leq\|u_0\|_{X_k}.
\]

\noindent We write $u=w+v$, where
\[
  Pv=F:=-Pw,\qquad v(0)=0.
\]
We claim $\norm F_{L^2(0,T;X_{k-1})}\leq C_T\norm{u_0}_{X_k}$.
For every multi-index $\beta$ with $|\beta|\leq k-1$,
the Leibniz product rule gives, for example,
\[
\partial_x^\beta(a\Delta_0w)
=\sum_{\gamma\leq\beta}\binom{\beta}{\gamma}
(\partial_x^\gamma a)\Delta_0\partial_x^{\beta-\gamma}w.
\]
Analogous expansions hold for $B\cdot\nabla_xw$ and $cw$.

\noindent The derivatives falling on $w$ have order at most
$k+1$, $k$, and $k-1$, respectively, and are therefore
controlled in $L^2(0,T;X_0)$ by the previously
established regularity
$w\in L^2(0,T;X_{k+1})$.

\noindent For $|\gamma|\leq k-2$, the coefficient derivatives
are uniformly bounded in space and time. For example,
\[
\begin{aligned}
&\|(\partial_x^\gamma a)\Delta_0\partial_x^{\beta-\gamma}w
\|_{L^2(0,T;X_0)}\\
&\leq\|\partial_x^\gamma a\|_{L^\infty}
\|\Delta_0\partial_x^{\beta-\gamma}w\|_{L^2(0,T;X_0)}\\
&\leq C_T\|w\|_{L^2(0,T;X_{k+1})}\\
&\leq C_T\|u_0\|_{X_k}.
\end{aligned}
\]
The remaining terms, in which all $k-1$ derivatives
fall on a coefficient, require a separate estimate. These terms have the forms $(\partial_x^{k-1} a)\lap w$,
$(\partial_x^{k-1} B)\cdot\nabla_xw$ and $(\partial_x^{k-1} c)w$ (with any
multi-index of that order). For example,
\[
  \norm{(\partial_x^{k-1}a)\lap w}_{L^2(0,T;X_0)}
  \leq \norm{\partial_x^{k-1}a}_{L^2(0,T;L^\infty_x)}\norm{\lap w}_{C([0,T];X_0)}.
\]
The last factor is bounded since $w\in C([0,T];X_k)$ and $k\geq2$.
For the special case $k=2$, $B=c=0$, the only highest-order
coefficient terms are $(\partial_i a)\lap w$. In this case, \eqref{step6:eq:a} yields
\[
  \norm{(\partial_i a)\lap w}_{L^2(0,T;X_0)}
  \leq K_T\norm{\lap w}_{L^2(0,T;X_0)}.
\]
The weak spatial derivatives of $a$ have jointly measurable
representatives (as distributional derivatives of the jointly
measurable coefficient with uniformly bounded weak gradients).
Thus this product is square-integrable as an $X_0$-valued function;
strong measurability of $a$ into $W^{1,\infty}$ is not needed.
The time derivative of $w$ is already controlled in $L^2(0,T;X_{k-1})$,
so the claim follows. Zero-trace solvability gives
$v\in\mathbb E_0(T)$ with $\norm v_{\mathbb E(T)}\leq C_T\norm F_{L^2(0,T;X_0)}$.
At this point $u=w+v$ solves the equation; we still need to gain the
remaining spatial derivatives of $v$.

\subsection{Higher-order regularity by difference quotients}\label{app:linear-quotients}
Write $\tau_h^i f(x)=f(x+he_i)$ and
$\delta_h^if=(\tau_h^if-f)/h$, for $h\ne0$.
Let $P_h$ denote $P$ with all its coefficients translated by $he_i$.
Translations preserve the coefficient bounds, so \eqref{step6:eq:direct}
holds for $P_h$ with the same constant. For a weakly differentiable function
$f$, the integral formula for $\delta_h^if$ yields
$\norm{\delta_h^if}\leq\norm{\partial_i f}$ in the corresponding
translation-invariant spatial Sobolev or $L^\infty$ norm.

\emph{(a) First derivative.}
For each fixed $h\ne0$, $\delta_h^i v\in\mathbb E_0(T)$
since translations are bounded and commute with the time derivative
and trace. The product identity
$\delta_h^i(fg)=(\tau_h^if)\delta_h^ig+(\delta_h^if)g$
gives
\[
  P_h\delta_h^i v=\delta_h^i F+(\delta_h^i a)\lap v
                 +(\delta_h^i B)\cdot\nabla_xv+(\delta_h^i c)v.
\]
Since $k\geq2$ and $F\in L^2(0,T;X_{k-1})$,
the difference quotient estimate gives
\[
\begin{aligned}
\|\delta_h^iF\|_{L^2(0,T;X_0)}
&\leq\|\partial_iF\|_{L^2(0,T;X_0)}\\
&\leq C_T\|u_0\|_{X_k}.
\end{aligned}
\]
If $k\geq3$, the first spatial derivatives of all
coefficients are uniformly bounded. For example,
\[
\begin{aligned}
\|(\delta_h^ia)\Delta_0v\|_{L^2(0,T;X_0)}
&\leq\|\partial_i a\|_{L^\infty}
\|\Delta_0v\|_{L^2(0,T;X_0)}\\
&\leq C_T\|u_0\|_{X_k}.
\end{aligned}
\]
The remaining coefficient terms are estimated analogously.

\noindent If $k=2$, the gradient of $a$ is still uniformly
bounded by \eqref{step6:eq:a}, so the preceding
estimate remains valid without \eqref{step6:eq:coeffhigher} for $a$:
$\|\delta_h^ia(s)\|_\infty\le K_T$ for almost every $s$.
In the special case $B=c=0$ this controls every coefficient term.
In the general $k=2$ case the first derivatives of
$B$ and $c$ belong to $L^2(0,T;L^\infty_x)$.
Using the trace estimate \eqref{step6:eq:trace}
with $j=1$, we obtain
\[
\begin{aligned}
&\|(\delta_h^iB)\cdot\nabla_xv\|_{L^2(0,T;X_0)}\\
&\leq\|\partial_iB\|_{L^2(0,T;L^\infty_x)}
\|\nabla_xv\|_{C([0,T];X_0)}\\
&\leq C_T\|v\|_{C([0,T];X_1)}
\leq C_T\|u_0\|_{X_k}.
\end{aligned}
\]
The term $(\delta_h^ic)v$ is treated similarly.

\noindent Thus, in both cases, the entire right-hand side
is uniformly bounded in $L^2(0,T;X_0)$.
Applying \eqref{step6:eq:direct} to $P_h$ gives
\[
\begin{aligned}
\|\delta_h^iv\|_{\mathbb E(T)}
&\leq C_T\|P_h\delta_h^iv\|_{L^2(0,T;X_0)}\\
&\leq C_T\|u_0\|_{X_k},
\end{aligned}
\]
with a constant independent of $h$.

\noindent Since $\mathbb E(T)$ is a Hilbert space, there exists a
sequence $h_n\to0$ and a weak limit $z\in \mathbb E(T)$
such that
\[
\delta_{h_n}^iv\rightharpoonup z
\quad\text{in }\mathbb E(T).
\]
Distributional convergence of difference quotients
identifies this limit as $z=\partial_iv$.
By weak lower semicontinuity of the norm,
\[
\|\partial_iv\|_{\mathbb E(T)}
\leq\liminf_{n\to\infty}
\|\delta_{h_n}^iv\|_{\mathbb E(T)}
\leq C_T\|u_0\|_{X_k}.
\]
Moreover, each difference quotient has zero trace.
Since the bounded linear trace operator
$\operatorname{Tr}_0:\mathbb E(T)\to X_1$ is weakly
continuous, its weak limit also has zero trace.
Consequently,
\[
\partial_iv\in \mathbb E_0(T),
\qquad
\|\partial_iv\|_{\mathbb E(T)}
\leq C_T\|u_0\|_{X_k}.
\]

\emph{(b) Inductive step.}
Suppose, for $2\leq j\leq k-1$, that $\partial_x^\beta v\in\mathbb E_0(T)$
for every $|\beta|\leq j-1$, with the estimates obtained in the
previous steps. Precisely, these bounds imply
\[
  v\in L^2(0,T;X_{j+1})\cap H^1(0,T;X_{j-1})
  \hookrightarrow C([0,T];X_j)
\]
by \eqref{step6:eq:trace}. For $|\beta|=j-1$, the spatial product
rule gives the identity in distributions
\begin{align*}
  P\partial_x^\beta v &= \partial_x^\beta F+S_\beta,\\
  S_\beta&=\sum_{0<\gamma\leq\beta}\binom{\beta}{\gamma}
       \bigl[(\partial_x^\gamma a)\lap \partial_x^{\beta-\gamma}v\bigr.\\
       &\hspace{35mm}\bigl.+
           (\partial_x^\gamma B)\cdot\nabla_x\partial_x^{\beta-\gamma}v
           +(\partial_x^\gamma c)\partial_x^{\beta-\gamma}v\bigr].
\end{align*}
We apply $\delta_h^i$ to this equation. The resulting equation for
$\delta_h^i\partial_x^\beta v$ has leading operator $P_h$ and forcing
\begin{align*}
  &\delta_h^i\partial_x^\beta F+\delta_h^i S_\beta
       +(\delta_h^i a)\lap \partial_x^\beta v\\
  &\qquad +(\delta_h^i B)\cdot\nabla_x\partial_x^\beta v
        +(\delta_h^i c)\partial_x^\beta v .
\end{align*}
Since $j\leq k-1$, the term
$\delta_h^i\partial_x^\beta F$ is uniformly bounded
in $L^2(0,T;X_0)$. We expand $\delta_h^i S_\beta$ using the quotient product
rule above. All terms have at most $j$ coefficient derivatives and
at most $j+1$ solution derivatives. If $j<k-1$, every coefficient
derivative is uniformly bounded, and the solution derivatives are
controlled by $v\in L^2(0,T;X_{j+1})$.

\noindent At the final step $j=k-1\geq2$, the highest coefficient
derivatives require separate treatment. Indeed, the
difference quotient product rule gives
\[
\begin{aligned}
&\delta_h^i\left[
(\partial_x^\gamma a)\Delta_0\partial_x^{\beta-\gamma}v
\right]\\
&=(\tau_h^i\partial_x^\gamma a)
\delta_h^i\Delta_0\partial_x^{\beta-\gamma}v\\
&\quad+(\delta_h^i\partial_x^\gamma a)
\Delta_0\partial_x^{\beta-\gamma}v.
\end{aligned}
\]
Since $|\beta|=j-1$, a coefficient derivative of
order $j=k-1$ occurs only in the second term,
when $\gamma=\beta$.

\noindent Thus, the only terms involving the highest coefficient
derivatives have the forms
\[
(\delta_h^i\partial_x^\beta a)\Delta_0v,\qquad
(\delta_h^i\partial_x^\beta B)\cdot\nabla_xv,\qquad
(\delta_h^i\partial_x^\beta c)v.
\]

\noindent By the integral representation of difference quotients,
\[
\delta_h^i\partial_x^\beta a(s,x)
=\int_0^1\partial_x^{\beta+e_i}a(s,x+th e_i)\,\mathrm dt,
\]
and translation invariance of the spatial
$L^\infty$-norm, we obtain
\[
\|\delta_h^i\partial_x^\beta a\|_{L^2(0,T;L^\infty_x)}
\leq
\|\partial_x^{\beta+e_i}a\|_{L^2(0,T;L^\infty_x)}.
\]

\noindent On the other hand, the induction hypothesis gives
$v\in C([0,T];X_j)$. Since $j\geq2$, we have
\[
\sup_{0\leq s\leq T}\|\Delta_0v(s)\|_{X_0}
\leq C\|v\|_{C([0,T];X_j)}.
\]
Consequently,
\[
\begin{aligned}
&\|(\delta_h^i\partial_x^\beta a)\Delta_0v
\|_{L^2(0,T;X_0)}\\
&\leq
\|\partial_x^{\beta+e_i}a\|_{L^2(0,T;L^\infty_x)}
\sup_{0\leq s\leq T}\|\Delta_0v(s)\|_{X_0}\\
&\leq C_{T,k}\|v\|_{C([0,T];X_j)}.
\end{aligned}
\]
The corresponding terms involving $B$ and $c$
are controlled analogously, since they contain
only first-order or zeroth-order derivatives of $v$.

All remaining coefficient derivatives have order
at most $k-2$ and are uniformly bounded, while
the corresponding solution derivatives have
order at most $j+1$. These terms are therefore
controlled by $\|v\|_{L^2(0,T;X_{j+1})}$.

Finally, since $|\beta|=j-1$, we have \(\|\delta_h^i\partial_x^\beta F\|_{L^2(0,T;X_0)}
\leq C\|F\|_{L^2(0,T;X_j)}.\)
Combining all estimates, the entire quotient forcing
is bounded in $L^2(0,T;X_0)$ by
\[
C_{T,k}\left(
\|F\|_{L^2(0,T;X_j)}
+\|v\|_{L^2(0,T;X_{j+1})}
+\|v\|_{C([0,T];X_j)}
\right),
\]
with a constant independent of $h$.
This is precisely where the $L^2$-in-time bound on
the highest coefficient derivatives suffices.

As in (a), the quotient has zero trace and
\eqref{step6:eq:direct} bounds it in $\mathbb E(T)$.
By weak compactness, distributional identification of the limit and trace continuity, we obtain $\partial_x^{\beta+e_i}v\in\mathbb E_0(T)$, with its norm controlled by the preceding estimates and $\norm{u_0}_{X_k}$. This closes the induction.
For $k=2$, only (a) is needed. Iterating through $j=k-1$ and adding
the bounds for the lift proves
\begin{equation}\label{step6:eq:gain}
  \norm u_{L^2(0,T;X_{k+1})}+\norm{\partial_s u}_{L^2(0,T;X_{k-1})}
  \leq C_{T,k}\norm{u_0}_{X_k},\qquad u=w+v.
\end{equation}

\subsection{Time regularity, estimate and uniqueness}\label{app:linear-time}
With $j=k$, Lemma~\ref{lem:parabolic-trace} gives
$u\in C([0,T];X_k)$ and its norm bound. The trace of $v$ is zero in $X_1$ and hence also
in $X_k$, by consistency of the continuous
representatives under $X_k\hookrightarrow X_1$.
Thus $u(0)=u_0$ in $X_k$.
The coefficient continuity in $W^{k-2,\infty}$ (for $k=2$, the
$L^\infty$ continuity in \eqref{step6:eq:a} suffices when $B=c=0$)
and the product rule give continuity of the right-hand side
\[
  a\lap u+B\cdot\nabla_xu+cu\in C([0,T];X_{k-2}).
\]
Integrating the equation in $X_{k-2}$ gives
$u\in C^1([0,T];X_{k-2})$, with one-sided derivatives at the endpoints.
Combining \eqref{step6:eq:gain} and
\eqref{step6:eq:trace}, we obtain the claimed
estimate after squaring and absorbing constants. Finally, the
difference of any two solutions in the stated class lies in
$\mathbb E_0(T)$, solves the homogeneous equation, and vanishes by
\eqref{step6:eq:direct}.
\end{proof}

\section*{Acknowledgments}
The author used ChatGPT (OpenAI) as an AI-assisted research and
writing tool during the development and review of mathematical
arguments, the preparation of the exposition, and editorial
revision of the manuscript. The author takes responsibility for
the mathematical content and final presentation.

\end{document}